\documentclass[11pt]{amsart}
\usepackage[T1]{fontenc}
\usepackage{lmodern}
\usepackage[utf8]{inputenc}
\usepackage{amsmath,amssymb,amsthm,mathtools,booktabs,hyperref}
\usepackage{placeins}
\usepackage{tikz}
\usetikzlibrary{arrows.meta,decorations.pathreplacing}
\hypersetup{hidelinks,
  pdftitle={Osculating defects of rational surfaces associated with line arrangements},
  pdfauthor={Aline V. Andrade and Sheucíer Medeiros}}

\usepackage[margin=1in]{geometry}

\newtheorem{theorem}{Theorem}[section]
\newtheorem{lemma}[theorem]{Lemma}
\newtheorem{proposition}[theorem]{Proposition}
\newtheorem{corollary}[theorem]{Corollary}
\newtheorem{conjecture}[theorem]{Conjecture}
\newtheorem{maintheorem}{Theorem}

\theoremstyle{definition}
\newtheorem{definition}[theorem]{Definition}
\newtheorem{example}[theorem]{Example}

\theoremstyle{remark}
\newtheorem{remark}[theorem]{Remark}

\newcommand{\CC}{\mathbb{C}}
\newcommand{\PP}{\mathbb{P}}
\newcommand{\QQ}{\mathbb{Q}}
\newcommand{\spn}{\operatorname{span}}
\newcommand{\rk}{\operatorname{rank}}
\newcommand{\Bl}{\operatorname{Bl}}

\begin{document}

\title[Osculating defects of line arrangements]{Osculating defects of rational surfaces associated with line arrangements}
\author[A. V. Andrade]{Aline V. Andrade}
    \address{ Instituto de Ciências Exatas - Departamento de Matemática, Universidade Federal de Minas Gerais, Av. Antônio Carlos, 6627, 30123-970 Belo Horizonte, MG, Brasil} \email{andradealine@mat.ufmg.br, ORCID 0000-0001-7129-3953}

\author[S. Medeiros]{Sheucíer Medeiros}
    \address{ Instituto de Ciências Exatas - Departamento de Matemática, Universidade Federal de Minas Gerais, Av. Antônio Carlos, 6627, 30123-970 Belo Horizonte, MG, Brasil} \email{sheucier@ufmg.br}
\date{December 31, 2026}

\makeatletter
\@namedef{subjclassname@2020}{2020 Mathematics Subject Classification}
\makeatother

\thanks{The first author was partially supported by CNPq universal grant 408974/2023-0. The second author was financed in part by the Coordenação de Aperfeiçoamento de Pessoal de Nível Superior -- Brasil (CAPES) -- Finance Code 001.}

\begin{abstract}
Let $Z$ be the set of the points dual to $d=2n+1$ distinct lines in the plane, not all concurrent, and let $S_Z$ be the rational surface defined by the curves of degree $d$ through $Z$. In this paper we study the projections of $S_Z$ from a point which have an osculating defect of order $d-1$. They are parametrized by a linear space $\Gamma_Z$, the intersection of the osculating hyperplanes of order $d-1$ of $S_Z$ at its general points. For five lines, no four of them concurrent, $\Gamma_Z$ is a line, and for five general lines we determine the rank of the jets of order four of these surfaces at every point. Then we study how $\Gamma_Z$ depends on $Z$. For $d\ge5$ general points of a smooth conic we prove that $\dim\Gamma_Z$ is $1$ or $3$ if $n$ is even and $2$ or $4$ if $n$ is odd, and the smaller value holds for $d\le61$. Our main result is that, for $d\ge5$, $\dim\Gamma_Z$ is not determined by the intersection lattice of the arrangement, even together with its exponents when it is free. For $d\ge9$ the same holds for arrangements without triple points and with the same logarithmic bundle. For instance, for nine general points of the conic $xz=y^2$ the space $\Gamma_Z$ is a line, and for the nine points $(1:t:t^2)$ with $t^9=1$ it has dimension three. The main tool is an alternating form associated with a ternary form of odd degree. In particular, we obtain counterexamples to a conjecture of Di Gennaro, Ilardi and Vall\`es on the weak Lefschetz property.
\end{abstract}

\maketitle

\section{Introduction}

Let $\mathcal{X}\subset\PP^N$ be a projective variety of dimension $m$ and let $x\in \mathcal{X}$ be a smooth point. The osculating space of order $s$, denoted by $T_x^{(s)}\mathcal{X}$, is the projective linear
space spanned by the derivatives of order at most $s$ of a local homogeneous parametrization of $\mathcal{X}$ at $x$. Its expected dimension is $\min\left\{N,\binom{m+s}{s}-1\right\}$. When the dimension of $T_x^{(s)}\mathcal{X}$ at a general point is smaller than this number, we say that $\mathcal{X}$ satisfies at least one Laplace equation of order $s$. In this case we also say that $\mathcal{X}$ has an osculating defect of order $s$.

Classifying the varieties that satisfy at least one Laplace equation is a long-standing problem in algebraic and differential geometry. A classical example is the surface of Togliatti \cite{Tog}, that is, the closure of the image of the rational map $\PP^2\dashrightarrow\PP^5$ defined by the six cubic monomials other than $x^3,y^3,z^3,xyz$. It satisfies a Laplace equation of order $2$. This surface comes from the three lines $x,y,z$, and in \cite[Theorem~3.1]{Val} Vall\`es generalized this construction to $2n+1$ lines in general position. In this paper we are interested in all the surfaces with an osculating defect which we can obtain in this way from an arrangement of lines.

Let $R=\CC[x,y,z]$ and let $R_j$ be the space of the forms of degree $j$. Let $n\ge1$, $d=2n+1$ and let $\ell_1,\ldots,\ell_d$ be distinct lines in the plane, not all concurrent. We use the same symbols for their defining linear forms. Let $Z=\{P_1,\ldots,P_d\}$ be the set of the dual points of the lines, let $Y$ be the blow-up of the dual plane at $Z$ and let $V\subset R_d$ be the space of the forms of degree $d$ which vanish on $Z$. The system $V$ embeds $Y$ in $\PP^{2n^2+3n+1}$ (see Proposition~\ref{prop:embedding}), and we denote the image by $S_Z$.

The hyperplane sections of $S_Z$ correspond to the curves of degree $d$ through $Z$. For a general point $P$ only one of them has multiplicity $d$ at $P$: the cone $G_P$ over $Z$ with vertex $P$, that is, the union of the $d$ lines joining $P$ to the points of $Z$. Thus the osculating space of order $d-1$ of $S_Z$ at a general point is a hyperplane, and $S_Z$ has no osculating defect of order $d-1$.

Our goal is to understand what happens if we project $S_Z$ from a point. Let $U:=\spn\{\ell_1^d,\ldots,\ell_d^d\}$. A form $f\in R_d\setminus U$ defines by apolarity a point $[f]$ of $\PP^{2n^2+3n+1}=\PP(R_d/U)$ and a hyperplane $V_f$ of $V$, and we denote by $\mathcal{X}_f\subset\PP^{2n^2+3n}$ the projection of $S_Z$ from $[f]$. The surface $\mathcal{X}_f$ has an osculating defect of order $d-1$ if and only if $[f]$ belongs to the osculating hyperplane of $S_Z$ at a general point. Equivalently, $G_P\in V_f$ for a general point $P$.

The multiplicity $d$ at a general point $P$ gives $\binom{d+1}2=\dim V_f$ linear conditions. Thus we do not expect a curve of the system $V_f$ with this multiplicity, and when $G_P\in V_f$ we say that $G_P$ is an {\em unexpected cone} for $V_f$. The unexpected curves were defined by Cook II, Harbourne, Migliore and Nagel in \cite{CHMN}, and we say that a set of points admits an unexpected curve of degree $k$ if the multiplicity $k-1$ at a general point gives fewer independent conditions than expected on the system of all the curves of degree $k$ through the set. By \cite[Theorem~1.2]{HMNT}, in such a system there are no unexpected curves of degree $k$ and multiplicity $k$. In our case the cone is unexpected because of the condition of apolarity to $f$. In \cite{Sz}, Szpond related the unexpected curves of the $B_3$ arrangement to the osculating spaces of a rational surface of degree seven in $\PP^5$ (see also \cite{BMSS}, \cite{DI} and \cite{DIMSS}).

We denote by $\Gamma_Z$ the set of the points $[f]$ for which $\mathcal{X}_f$ has an osculating defect of order $d-1$. It is the intersection of the osculating hyperplanes of order $d-1$ of $S_Z$ at its general points (see Remark~\ref{rem:osc} and also \cite[Proposition~2.7]{INT}). Thus $\Gamma_Z$ is a linear space. If $W\subset R_d$ is the space of the forms which are apolar to all the cones $G_P$, then $U\subset W$ and $\Gamma_Z=\PP(W/U)$. The form $F=\prod_i\ell_i$ always belongs to $W$. If $F\notin U$, then we have $[F]\in\Gamma_Z$. For general lines Vall\`es proved that the osculating hyperplanes of order $d-1$ of $S_Z$ at its general points have a common point, which is $[F]$ (see \cite[Theorem~3.1]{Val}), and $\mathcal{X}_F$ is the projection of $S_Z$ from this point.

Some questions arise naturally. For instance, which are the other surfaces $\mathcal{X}_f$ with $[f]\in\Gamma_Z$? And how does $\Gamma_Z$ depend on $Z$? First we prove that $\Gamma_Z$ is not empty and that its dimension has the parity of $n-1$. Therefore, if $n$ is even, then $\Gamma_Z$ contains a line for every $Z$ (see Theorem~\ref{thm:parity}).

Now let us consider the geometry of the surfaces $\mathcal{X}_f$ with $[f]\in\Gamma_Z$. At a general point of $\mathcal{X}_f$ the osculating space of order $d-1$ is a hyperplane of $\PP^{2n^2+3n}$. Where can its dimension be smaller? For an arbitrary arrangement we compute the kernel of the jets of order $d-1$ of $S_Z$ at every point of $Y$, and by Proposition~\ref{prop:Kq} this can happen only on the exceptional curves and on the lines joining two points of $Z$. For five lines we have the following result.

\begin{maintheorem}\label{thm:A}
Let $\ell_1,\ldots,\ell_5$ be distinct lines, no four of them concurrent. Then $\Gamma_Z$ is a line, and for every $[f]\in\Gamma_Z$ the surface $\mathcal{X}_f\subset\PP^{14}$ is smooth of degree $20$ and satisfies exactly one Laplace equation of order four. Moreover, for five general lines and every $[f]\in\Gamma_Z$:
\begin{enumerate}
\item[(i)] on each exceptional curve of $Y$ the fourth osculating space of $\mathcal{X}_f$ has projective dimension $10$ away from the four directions of the lines joining two dual points, and dimension $9$ at those directions;
\item[(ii)] the fourth jets of $\mathcal{X}_f$ have rank exactly $13$ at no more than $35$ points, with equality for a general $[f]$ and for $[F]$.
\end{enumerate}
\end{maintheorem}

For the proof see Theorems~\ref{thm:five} and~\ref{thm:fivegeneral}. For every $d$ and every $[f]\in\Gamma_Z$, the embedding of $Y$ and the osculating defect of $\mathcal{X}_f$ at a general point were also obtained in \cite[Theorem~7.1 and Proposition~7.3]{INT}. In (ii) the rank of the fourth jets at a point is the dimension of the fourth osculating space at this point plus one. The number $35$ comes from the fifteen intersection points of the lines joining two dual points and at most two more points on each of these ten lines. For $[F]$ these are the two points of the line whose cross-ratio with its three intersection points is a root of $t^2-t+1$ (see Proposition~\ref{prop:strata}(c)). Moreover, for every five lines without triple points the number of the points of rank $13$ for $[F]$ is $35$, $31$ or $27$ (see Corollary~\ref{cor:countF}). For a special arrangement of five lines we give an explicit basis of $W/U$, and we find a class of $\Gamma_Z$ for which the rank is $12$ at one of these intersection points (see Theorem~\ref{thm:n2} and Remark~\ref{rem:rank12}).

Now let us study how $\Gamma_Z$ depends on the position of the points of $Z$. For general lines $\Gamma_Z$ is a point if $n$ is odd and a line if $n$ is even (see \cite[Theorem~4.2]{INT}). For special positions the dimension of $\Gamma_Z$ can be larger. If at least three of the lines are concurrent, then we have a lower bound for $\dim\Gamma_Z$ in terms of the number of concurrent lines (see Propositions~\ref{prop:concurrent} and~\ref{prop:nearpencil}). For general points of a smooth conic, in \cite[Proposition~5.13]{INT} the authors proved that $\dim\Gamma_Z\le n-1$. If the points of $Z$ lie on a smooth conic, then we have the following result.

\begin{maintheorem}\label{thm:B}
Let $d=2n+1\ge5$ and let $Z$ be the set of the points $(1:t_i:t_i^2)$, where $t_1,\ldots,t_d\in\CC$ are distinct. Let $\ell_i=x+t_iy+t_i^2z$ and $\pi(t)=\prod_{i=1}^d(t-t_i)$. Then the form
\[
E=z^d-d\,z\sum_{i=1}^d\frac{\ell_i^{d-1}}{\pi'(t_i)^2}
\]
belongs to $W\setminus(U+\CC F)$, and the line through $[F]$ and $[E]$ is contained in $\Gamma_Z$. Moreover, for general points of the conic $\dim\Gamma_Z\in\{1,3\}$ if $n$ is even and $\dim\Gamma_Z\in\{2,4\}$ if $n$ is odd.
\end{maintheorem}

For the proof see Theorems~\ref{thm:E} and~\ref{thm:upper}. Up to a change of coordinates, every set of $d$ distinct points of a smooth conic is as in the theorem. For five lines without triple points the forms $F$ and $E$ give a basis of $W/U$ (see Corollary~\ref{cor:fiveE}). For general points of the conic the smaller value holds for $d=5$ and $d=7$, and with computer calculations we obtain it for odd $d$ with $9\le d\le61$ (see Proposition~\ref{thm:conic}).

Since we are working with arrangements, it is natural to ask whether $\dim \Gamma_Z$ is determined by the intersection lattice of the arrangement, that is, by the sets of concurrent lines. This question is analogous to the conjecture of Terao, which states that the freeness of an arrangement is determined by its intersection lattice (see \cite[Conjecture~4.138]{OT}). A line meets a smooth conic in at most two points. Thus the arrangements of Theorem~\ref{thm:B} have no triple points, and they have the same intersection lattice as a general arrangement. But if $n\ge3$ is odd, then $\Gamma_Z$ is a point for general lines and it has dimension at least two for the points of a conic. Therefore the answer is negative (see also \cite[Theorem~5.3 and Corollary~6.4]{INT}).

Let $D_0(F)$ be the logarithmic bundle of the arrangement, that is, the kernel of the map $\mathcal O_{\PP^2}^3\to\mathcal O_{\PP^2}(d-1)$ given by the partial derivatives of $F$. An arrangement is free with exponents $(a,b)$ if and only if $D_0(F)\simeq\mathcal O_{\PP^2}(-a)\oplus\mathcal O_{\PP^2}(-b)$ (see \cite[Section~7]{DIV}). That is, the conjecture of Terao states that the intersection lattice determines whether this bundle splits. The bundle is also related to the unexpected curves. Its restriction to a general line gives the splitting type $(a,b)$ of the arrangement, with $a\le b$ (see also \cite{AAS}), and by \cite[Theorem~1.2 and Lemma~3.5]{CHMN} the set $Z$ admits an unexpected curve only if $2a+2<d$. For lines without triple points we have $a=b=n$, and thus there are no unexpected curves in the sense of \cite{CHMN} (see \cite[Proposition~6.7 and Corollary~6.8]{CHMN}).

And if we know both the intersection lattice and the logarithmic bundle, is $\dim\Gamma_Z$ determined? Different arrangements can have the same bundle. The bundle of a free arrangement is determined by its exponents, and for $d$ points of a smooth conic the bundle depends only on the conic and on $d$ (see \cite[Corollary~6.5]{DolgachevKapranov}). The answer is also negative, both for free arrangements with the same exponents and for arrangements without triple points, and we have the following result.

\begin{maintheorem}\label{thm:C}
For every odd $d\ge5$ the intersection lattice together with the logarithmic bundle does not determine $\dim\Gamma_Z$. More precisely:
\begin{enumerate}
\item[(i)] there are two free arrangements of $d$ lines with the same intersection lattice and the same exponents and with different values of $\dim\Gamma_Z$;
\item[(ii)] if $d\ge9$, there are two arrangements of $d$ lines without triple points and with dual points on the same smooth conic, which have isomorphic logarithmic bundles and different values of $\dim\Gamma_Z$.
\end{enumerate}
\end{maintheorem}

For the proof see Corollary~\ref{cor:free} and Proposition~\ref{prop:log-bundle-does-not-determine-W}. In (i) the two arrangements are pencils of $d-1$ lines with a transversal, that is, $d-1$ lines through a point and a line which does not contain it. They are the general pencil and a special one. For $d\ge9$ it is the cyclic pencil, defined by $z(x^{d-1}-y^{d-1})$, and for $d=5$ and $d=7$ it is defined by $zx(x^3+y^3)$ and $zxy(x^4+y^4)$, respectively. In (ii) they are the arrangement dual to $d$ general points of the conic and the cyclic arrangement, whose dual points are $(1:t:t^2)$ with $t^d=1$. In this case, for $d\ge13$ we only need the upper bound of Theorem~\ref{thm:B}, because for the cyclic arrangement we have $\dim\Gamma_Z=n-1\ge5$. For $d=9$ and $d=11$ we use the computer calculations of Proposition~\ref{thm:conic}.

In both cases we have to calculate $\dim W$. In order to do so, we use that $W$ is the radical of an alternating bilinear form on $R_d$ defined by the polynomial $F(X\times P)$, where $X$ and $P$ are two triples of variables (see Section~\ref{sec:known}). It is the form associated with the bilinear map $J_d$ of Pacini and Testa (see \cite{PT}). The same definition makes sense for an arbitrary ternary form of odd degree, and we have the following result.

\begin{maintheorem}\label{thm:D}
Let $d\ge3$ be odd and let $0\le m\le d-2$. If $A$ is the product of $m$ general linear forms and of a general form of degree $d-m$, then the radical of the alternating form defined by $A(X\times P)$ has dimension $m+1$ if $m+1\equiv\binom{d+2}2\pmod2$, and $m+2$ otherwise.
\end{maintheorem}

For the proof see Theorem~\ref{thm:WF}. For $m=d$, that is, for the product of $d$ general linear forms, the same formula holds by \cite[Theorem~4.2]{INT}. For $m=0$ we obtain the kernel of the map $J_d(F,-)$ for a general ternary form $F$ of odd degree $d$: it is $\CC F$ if $d\equiv1\pmod4$, and it has dimension two if $d\equiv3\pmod4$.

Finally, let us relate the space $\Gamma_Z$ to the weak Lefschetz property (WLP). In \cite{MMO}, Mezzetti, Mir\'o-Roig and Ottaviani proved that the failure of the WLP in degree $d-1$ of an Artinian ideal of $R$ generated by at most $d+1$ forms of degree $d$ corresponds to a Laplace equation of order $d-1$ of a projection of the Veronese surface (see also \cite{AAG}). In our case, for $f\notin U$, the surface $\mathcal{X}_f$ has an osculating defect of order $d-1$ if and only if the ideal $(\ell_1^d,\ldots,\ell_d^d,f)$ fails the WLP in degree $d-1$ (see Lemma~\ref{lem:W} and Proposition~\ref{prop:jets}). For $f=F$ see \cite[Proposition~3.2]{DIV}, where Di Gennaro, Ilardi and Vall\`es also stated the following conjecture.

\begin{conjecture}[DIV, {\cite[\S3, Conjecture]{DIV}}]\label{conj:DIV}
Let $\ell_1,\dots,\ell_{2n+1}$ be non-concurrent linear forms on $\mathbb P^2$ and $f$ be a form of degree $2n+1$ on $\mathbb P^2$. Then the ideal $(\ell_1^{2n+1},\dots,\ell_{2n+1}^{2n+1},f)$ fails the WLP in degree $2n$ if and only if $f\in(\ell_1^{2n+1},\dots,\ell_{2n+1}^{2n+1},\prod_{i=1}^{2n+1}\ell_i)$.
\end{conjecture}

If $f\in U$, then $f$ belongs to the second ideal, but the quotient by the first one has the WLP (see \cite[Theorem~2.4]{SS}). Thus we will consider the conjecture only for $f\notin U$. In this case it is equivalent to the equality $W=U+\CC F$, that is, to $\Gamma_Z=\{[F]\}$ when $F\notin U$. By Theorem~\ref{thm:parity} it is false for every $Z$ when $n$ is even, and by Theorem~\ref{thm:B} it is false for $d\ge5$ points of a smooth conic. Another counterexample for $d=5$, due to J.~Martins and R.~M.~Miró-Roig, is given by the lines $x,y,x+y,x-y,z$ and the form $z(x^2+y^2)^2$. In \cite{INT}, Ilardi, Nasrollah Nejad and Tafazolian proved independently that the conjecture is false for every arrangement when $n$ is even and true for a general arrangement when $n$ is odd. They also gave arrangements with the same intersection lattice and different values of $\dim\Gamma_Z$ (see \cite[Theorem~5.3 and Corollary~6.4]{INT}).

We will now give a short overview of the contents of this paper. In Section~\ref{sec:known} we fix the notation and we study the space $W$, the alternating form and the osculating spaces of the surfaces $\mathcal{X}_f$. In Section~\ref{sec:geom} we deal with five lines and we prove Theorem~\ref{thm:A}. In Section~\ref{sec:conic} we prove the lower bounds of Theorem~\ref{thm:B} and determine the dimension for several degrees. In Section~\ref{sec:special} we deal with concurrent lines and with the logarithmic bundle, and we prove Theorem~\ref{thm:C}. For the second part we use the upper bound proved in Section~\ref{sec:upper}. In Section~\ref{sec:WF} we consider the radical of an arbitrary form and we prove Theorem~\ref{thm:D}. Finally, in Section~\ref{sec:upper} we prove the upper bound of Theorem~\ref{thm:B}.

\section{Apolarity, cones and osculating spaces}\label{sec:known}
The purpose of this section is to establish the notation and to collect the algebraic and geometric tools used throughout the paper. Some of the results below were also obtained in \cite{INT}, and others are related to the constructions in \cite{PT}. We include our proofs.

\subsection{Notation}

Let $R=\CC[x,y,z]$, $d=2n+1$, $\ell_1,\dots,\ell_d$ be pairwise distinct lines not all concurrent, $P_i=\ell_i^\vee\in\PP^2$ be the dual point of $\ell_i$, and $Z=\{P_1,\dots,P_d\}$. We use the same symbols for the lines and for their defining linear forms, and we denote by $R_j$ the space of the forms of degree $j$. Set $F:=\prod_{i=1}^d\ell_i$, $U:=\spn\{\ell_1^d,\ldots,\ell_d^d\}$ and $V:=[I_Z]_d=H^0(\mathcal I_Z(d))$. We write $N_d:=\dim R_d=\binom{d+2}2$. For a nonzero linear form $m$ we denote by $m^\vee$ its vector of coefficients, and also the corresponding point of $\PP^2$. To evaluate a form at a point of $\PP^2$ we use a fixed representative of the point, and for $P_i$ this representative is $\ell_i^\vee$.

We say that a point of the plane has {\em multiplicity} $k$ if it belongs to exactly $k$ lines of the arrangement, and for $k=2$ and $k=3$ it is called a {\em double point} and a {\em triple point}, respectively. We say that the arrangement has only double points, or that it has no triple points, if no three of the lines are concurrent, that is, if no three of the points of $Z$ are collinear. We say that two arrangements have the same {\em intersection lattice} if there is a bijection between their lines which preserves the sets of concurrent lines (see \cite{OT}).

We say that a property holds for a {\em general arrangement} of $d$ lines, or for $d$ general points of the plane, if it holds for every $(P_1,\ldots,P_d)$ in a nonempty open subset of $(\PP^2)^d$. Similarly, for a smooth conic $C$ it holds for $d$ general points of $C$ if it holds in a nonempty open subset of $C^d$.

Let us recall the weak Lefschetz property.

\begin{definition}\label{def_wlp}
Let $A=\bigoplus_{i\ge0}A_i$ be a standard graded Artinian $\CC$-algebra. For a linear form $L\in A_1$ and an integer $i\ge0$, let us consider the multiplication map
\[
  \times L:A_i\longrightarrow A_{i+1},\qquad g\longmapsto Lg.
\]
This map has {\em maximal rank} if it is injective or surjective. We say that $A$ has the {\em weak Lefschetz property} (WLP) if there is a linear form $L\in A_1$ such that $\times L:A_i\to A_{i+1}$ has maximal rank for every $i\ge0$. In this case $L$ is a {\em weak Lefschetz element} of $A$.
\end{definition}

For a fixed $i$, maximal rank is an open condition on $L$, and only for finitely many $i$ both $A_i$ and $A_{i+1}$ are nonzero, because $A$ is Artinian. Thus $A$ has the WLP if and only if a general linear form is a weak Lefschetz element. We say that $A$ {\em fails the WLP in degree $i$} if the map $\times L:A_i\to A_{i+1}$ does not have maximal rank for a general linear form $L$. We also say that an Artinian ideal $I\subset R$ has the WLP, or fails the WLP in degree $i$, if this holds for $R/I$.

\subsection{Apolarity and the space \texorpdfstring{$W$}{W}}

For two forms $f$ and $h$ we denote by $f\circ h$ the action of $f$ on $h$ by differentiation, that is,
\[
f\circ h:=f(\partial_x,\partial_y,\partial_z)\,h.
\]
If $f$ and $h$ have the same degree $k$, then $f\circ h$ is a number. For
$f=\sum_{|\alpha|=k}f_\alpha X^\alpha$ and
$h=\sum_{|\alpha|=k}h_\alpha X^\alpha$, we have
\[
f\circ h=\sum_{|\alpha|=k}\alpha!f_\alpha h_\alpha,
\]
where $X=(x,y,z)$. This is a perfect symmetric pairing on $R_k$, the {\em apolar pairing}. We say that $f$ and $h$ are {\em apolar} if $f\circ h=0$, and for a subspace $D\subseteq R_k$ we denote by $D^\perp$ the space of the forms of $R_k$ which are apolar to every form of $D$.

Let us recall some apolarity properties that will be needed in the following sections. For $f,h\in R_d$, $m\in R_1$, $g\in R_{d-1}$
and $M\in M_3(\mathbb{C})$, we have:
\begin{enumerate}
    \item[(A1)] $m^d\circ h=d!\,h(m^\vee)$;

    \item[(A2)] $(mg)\circ f=g\circ(m\circ f)$;

    \item[(A3)] $f(MX)\circ h(X)=f(X)\circ h(M^TX)$.
\end{enumerate}

Property (A1) is checked on monomials, and (A2) follows from the definition.
The powers $m^d$, with $m\in R_1$, span $R_d$. Thus for (A3) it is enough to take $f=m^d$, and by (A1) both sides are equal to $d!\,h(M^Tm^\vee)$. By (A1) we also have $V=U^\perp$ and $V^\perp=U$. The points of $Z$ impose independent conditions on the forms of degree $d$, because for each $i$ there is a product of $d$ linear forms which vanishes at every $P_j$ with $j\ne i$ and not at $P_i$. Thus $\dim U=d$ and $\dim V=N_d-d$.

For each $P\in\mathbb{P}^2$, set
\[
G_P(X):=\prod_{i=1}^{d}\det(X,P,P_i).
\]
For $P\notin Z$ it is the product of the $d$ lines joining $P$ to the points of $Z$, counted with multiplicity, and for $P\in Z$ it is zero. We are interested in the forms which are apolar to all these cones, that is, in the space
\[W:=\{f\in R_d:\ f\circ G_P=0\ \text{for all }P\in\PP^2\}.\]
The cones $G_P$ vanish on $Z$, and by (A1) we have $U\subseteq W$. The apolar pairing identifies $R_d/U$ with $V^*$. For $f\in R_d\setminus U$ we denote by $[f]$ the point of $\PP(R_d/U)=\PP(V^*)$ defined by $f$, and we write $V_f:=f^\perp\cap V$. Let $\Gamma_Z:=\PP(W/U)\subseteq\PP(V^*)$ be the space of the classes $[f]$ of the forms $f\in W\setminus U$. We have $\dim\Gamma_Z=\dim W-d-1$.

What is the relation between $W$ and the WLP? We have the following result (see \cite[Theorem~3.2]{MMO}, and also \cite[Proposition~2.2 and Corollary~2.5]{INT}).

\begin{lemma}\label{lem:W}
Let $f\in R_d\setminus U$, $I=(\ell_1^d,\dots,\ell_d^d,f)$ and $A=R/I$. Let $L$ be a nonzero linear form and let $P=L^\vee$ be its dual point. We denote by a bar the class modulo $L$.
\begin{enumerate}
\item[(a)] $\dim A_{d-1}=\dim A_d$. Thus the multiplication map $\times L:A_{d-1}\to A_d$ has maximal rank if and only if it is injective, or equivalently, if and only if the elements $\bar\ell_1^d,\dots,\bar\ell_d^d,\bar f\in(R/L)_d$ are linearly independent;
\item[(b)] If
$L$ passes through none of the points $\ell_i\cap\ell_j$, then $\bar f\in\spn\{\bar\ell_1^d,\ldots,\bar\ell_d^d\}$ in $(R/L)_d$ if and only if $f\circ G_P=0$;
\item[(c)] $I$ fails the WLP in degree $d-1$ if and only if $f\in W$. In this case, for a general linear form $L$ the kernel of $\times L:A_{d-1}\to A_d$ has dimension one.
\end{enumerate}
\end{lemma}

\begin{proof}
(a) The lines are not all concurrent. Thus $I$ contains the $d$-th powers of three independent linear forms, and $A$ is Artinian. We have $\dim I_d=d+1$, and thus $\dim A_{d-1}=\binom{d+1}2=\dim A_d$. So the map $\times L$ has maximal rank if and only if it is injective, and its kernel is nonzero if and only if some nontrivial combination of the generators is divisible by $L$.

(b) Let $K$ be the space of the forms $h\in R_d$ with $L\circ h=0$. By (A2) we have $K=(LR_{d-1})^\perp$. In coordinates adapted to the direction $P$, the elements of $K$ are binary forms, that is, cones with vertex $P$. We have $G_P(X+tP)=G_P(X)$, and by differentiation we obtain $G_P\in K$. Moreover, $G_P$ vanishes on $Z$. The line $L$ passes through none of the points $\ell_i\cap\ell_j$ if and only if $P$ is on none of the lines joining two points of $Z$. In this case the $d$ lines $PP_i$ are distinct, and every cone in $V\cap K$ vanishes along each of them. So it is divisible by their product, which is $G_P$. Thus we have
\[
(U+LR_{d-1})^\perp=V\cap K=\CC G_P.
\]
Taking orthogonal complements we have $U+LR_{d-1}=G_P^\perp$, which is (b). Under the same hypothesis the restrictions $\bar\ell_i$ are pairwise non-proportional, and therefore their $d$-th powers are linearly independent, by the Vandermonde determinant. In particular, if $g\in R_{d-1}$ and $Lg\in U$, then $g=0$.

(c) By (a) and (b), the WLP fails in degree $d-1$ if and only if $f\circ G_P=0$ for a general point $P$. As $P\mapsto f\circ G_P$ is a homogeneous polynomial of degree $d$ in the coordinates of $P$, this happens if and only if it vanishes identically, that is, if and only if $f\in W$. In this case the $d+1$ restricted generators span a space of dimension $d$, and by (a) the kernel has dimension one.
\end{proof}

By Lemma~\ref{lem:W}(c), the points of $\Gamma_Z$ are the classes of the forms $f\in R_d\setminus U$ for which the ideal $(\ell_1^d,\ldots,\ell_d^d,f)$ fails the WLP in degree $d-1$. Is the class of $F$ one of them? In Corollary~\ref{cor:valles} we will prove that $F\in W$. But we also need $F\notin U$, and for this we have the following lemma.

\begin{lemma}\label{lem:Fnotin}
If all but at most one of the lines contain a double point of the arrangement, then $F\notin U$. In particular this holds if no three lines are concurrent (see also \cite[Remark~5.10]{INT}).
\end{lemma}

\begin{proof}

Assume that $F=\sum c_i\ell_i^d$, and let us restrict this equality to the line $\ell_j$. The left-hand side vanishes. Two restrictions $\ell_i|_{\ell_j}$ and $\ell_k|_{\ell_j}$, with $i,k\ne j$, are proportional if and only if $\ell_i$ and $\ell_k$ meet $\ell_j$ at the same point. On the other hand, the $d$-th powers of at most $d+1$ pairwise non-proportional linear forms in two variables are linearly independent. Thus the sum of the terms attached to each point of $\ell_j$ is zero. At a double point $\ell_i\cap\ell_j$ there is only one such term, and we have $c_i=0$. By symmetry we also have $c_j=0$. By hypothesis all the lines but at most one contain a double point. Therefore $F=0$ or $F=c_1\ell_1^d$ for a single line $\ell_1$, which is a contradiction.
\end{proof}

What happens if $F\in U$? In this case the ideal $(\ell_1^d,\ldots,\ell_d^d,F)$ is generated by the powers $\ell_i^d$, and it does not fail the WLP in degree $d-1$, because $U\cap LR_{d-1}=0$ for a general linear form $L$ by the proof of Lemma~\ref{lem:W}(b). For five distinct lines, not all concurrent, this never happens (see also \cite[Proposition~5.9]{INT}). Indeed, suppose that one of the lines contains no double point. The lines are not all concurrent. Thus the other four lines meet it at two triple points, two of them at each point. Each line of one pair meets the two lines of the other pair at double points, and we can apply Lemma~\ref{lem:Fnotin}.

\begin{example}\label{ex:three}
Let $d=3$ and let us take the lines $x$, $y$ and $z$. The dual points are the three coordinate points, $F=xyz$ and $U=\spn\{x^3,y^3,z^3\}$. By (A1) we have $x^3\circ h=6\,h(1,0,0)$, and similarly for $y^3$ and $z^3$. Thus $V=U^\perp$ is the space of the cubics through the three points, and it is spanned by the seven monomials other than $x^3,y^3,z^3$. For $P=(u:v:w)$ we have
\[
G_P=(yw-zv)(zu-xw)(xv-yu)=x^2z\,v^2w-x^2y\,vw^2+xy^2\,uw^2-y^2z\,u^2w+yz^2\,u^2v-xz^2\,uv^2.
\]
A cubic $f$ is apolar to $G_P$ for every $P$ if and only if the coefficients of $x^2y,x^2z,xy^2,xz^2,y^2z,yz^2$ in $f$ are zero. Thus
\[
W=\spn\{x^3,y^3,z^3,xyz\}=U\oplus\CC F,
\]
and $\Gamma_Z$ is the point $[xyz]$. By Lemma~\ref{lem:W}(c) the ideal $I=(x^3,y^3,z^3,xyz)$ fails the WLP in degree two. For instance, for $L=x+y+z$ we have
\[
L\,(x^2+y^2+z^2-xy-xz-yz)=x^3+y^3+z^3-3xyz\in I.
\]
Thus, for $A=R/I$, the class of $x^2+y^2+z^2-xy-xz-yz$ is a nonzero element of the kernel of $\times L:A_2\to A_3$.
\end{example}

\subsection{The alternating form associated with \texorpdfstring{$F$}{F}}

Now we will give a construction for arbitrary forms of degree $d$,
which specializes to the preceding setting when the form is a
product of the defining linear forms of the arrangement. Let us write $X=(x,y,z)$ and $P=(u,v,w)$, so that $X\times P=(yw-zv,zu-xw,xv-yu)$.

\begin{definition}\label{sec2:alternating-definition}
For $H\in R_d$, consider the bihomogeneous polynomial
\[
\Phi_H(X,P):=H(X\times P)\in R_d\otimes R_d.
\]
The product $f(X)g(P)$ acts by differentiation on the polynomials in the variables $X$ and $P$, and we define the bilinear form
\[
\begin{aligned}
b_H:R_d\times R_d&\longrightarrow\mathbb C,\\
(f,g)&\longmapsto\frac{1}{(d!)^2}\,\bigl(f(X)g(P)\bigr)\circ\Phi_H(X,P).
\end{aligned}
\]
The {\em radical} of $b_H$ is the space
\[
\operatorname{rad}(b_H):=\{f\in R_d:\ b_H(f,g)=0\ \text{for all }g\in R_d\}.
\]
For $F=\prod_i\ell_i$, write $\Phi:=\Phi_F$, so that
$\Phi(X,P)=G_P(X)$.
\end{definition}

For $f\in R_d$ we denote by $f\circ_X\Phi_H$ the action of $f$ on $\Phi_H$ in the variables $X$, which is a form of degree $d$ in $P$. By the symmetry of the apolar pairing we have
\[
f\circ_X\Phi_H(X,P)=H(\partial_X\times P)f(X)=J_d(H,f)(P),
\]
where $J_d$ is the bilinear map of Pacini and Testa (see \cite[eqs.~(1)--(3)]{PT}). Thus $\operatorname{rad}(b_H)=\ker J_d(H,-)$.

We have the following result.

\begin{lemma}\label{lem:Phi}
Let $\ell_1,\ldots,\ell_d$ be the lines fixed above, with $F=\prod_i\ell_i$ and $\Phi=\Phi_F$.
\begin{enumerate}
    \item[(a)] The trilinear form $(H,f,g)\mapsto b_H(f,g)$ is alternating. In particular, for every $H\in R_d$ the bilinear form $b_H$ is alternating and $\Phi_H(P,X)=-\Phi_H(X,P)$.
    \item[(b)] We have $\Phi\in\bigwedge^2 V$.
    \item[(c)] The tensor $\Phi$ induces the linear map $B:V^*\longrightarrow V,\, \lambda\longmapsto(\operatorname{id}\otimes\lambda)\Phi.$
    Let $\operatorname{ev}_P\in V^*$ be the evaluation at the chosen representative of $P$. Then
    \[
    B(\operatorname{ev}_P)=G_P,\qquad
    \operatorname{im}B=\operatorname{span}\{G_P:P\in\mathbb P^2\},
    \qquad \ker B\simeq W/U.
    \]
    Moreover, $\operatorname{rank}B$ is even. We will also write $\operatorname{rank}\Phi$ and $\ker\Phi$ for $\operatorname{rank}B$ and $\ker B$, respectively.

    \item[(d)] We have $W=\operatorname{rad}(b_F)$ and
    \[
    \operatorname{rank}b_F=\operatorname{rank}B,
    \qquad
    \dim W=\dim R_d-\operatorname{rank}B=d+\dim\ker B.
    \]
\end{enumerate}
\end{lemma}

\begin{proof}
(a) This also follows from \cite[Theorem~1.1]{PT} (see also \cite[Lemma~2.4]{INT}). Here we give a direct proof. Let $m_1,m_2,m_3\in R_1$. Applying (A1) in each set of variables gives
\[
\begin{aligned}
b_{m_1^d}(m_2^d,m_3^d)
&=m_1(m_2^\vee\times m_3^\vee)^d\\
&=\det(m_1^\vee,m_2^\vee,m_3^\vee)^d.
\end{aligned}
\]
Since $d$ is odd, this expression changes sign under
any transposition of its three arguments. Since powers of
linear forms span $R_d$ and $b_H(f,g)$ is trilinear, the same
holds for any three forms in $R_d$. Thus $b_H$ is alternating.
The identity $\Phi_H(P,X)=-\Phi_H(X,P)$ also follows directly
from $P\times X=-X\times P$.

\smallskip
(b) Since $\Phi(P_i,P)=0$ for all $i$ and $P$,
we have $\Phi\in V\otimes R_d$. By antisymmetry,
$\Phi\in R_d\otimes V$, and hence $\Phi\in V\otimes V$.
The same antisymmetry gives $\Phi\in\bigwedge^2 V$.

\smallskip
(c) Contraction with the evaluation functional associated with
a homogeneous representative of $P$ gives
$B(\operatorname{ev}_P)=G_P$. Evaluation functionals span
$V^*$, since a form vanishing at every point of $\mathbb P^2$
is zero. Thus we have the description of $\operatorname{im}B$.

The perfect apolar pairing induces a surjection
\[
\rho:R_d\longrightarrow V^*,\qquad
\rho(f)(h)=f\circ h,
\]
with kernel $V^\perp=U$. By the definition of $W$,
\[
f\in W
\quad\Longleftrightarrow\quad
\rho(f)\in\operatorname{Ann}_{V^*}(\operatorname{im}B).
\]
Since the matrix of $B$ in dual bases is alternating,
$\operatorname{Ann}_{V^*}(\operatorname{im}B)=\ker B$.
We therefore obtain the exact sequence
\[
0\longrightarrow U\longrightarrow W
\xrightarrow{\rho}\ker B\longrightarrow 0.
\]
In particular, $\ker B\simeq W/U$, and $B$ has even rank.

\smallskip
(d) The apolar pairing in the variables $P$ is perfect. Thus $f\in\operatorname{rad}(b_F)$ if and only if $f\circ G_P=0$ for all $P\in\PP^2$, that is, if and only if $f\in W$. By (c) we have
\[
\operatorname{rank}b_F
=\dim R_d-\dim W
=\dim V-\dim\ker B
=\operatorname{rank}B,
\]
and the dimension identities follow.
\end{proof}

\begin{remark}\label{rem:weights}
Let $H=x^{a_1}y^{a_2}z^{a_3}$ be a monomial of degree $d$. The first coordinate of $X\times P=(yw-zv,zu-xw,xv-yu)$ does not contain $x$ and $u$, and it has degree one in $y,v$ and in $z,w$. The same holds for the other two coordinates, with the variables permuted. Thus in each monomial $X^\alpha P^\beta$ of $\Phi_H$ we have $\alpha+\beta=(d-a_1,d-a_2,d-a_3)$. In particular, for three monomials $H,f,g$ of degree $d$ we have $b_H(f,g)=0$ unless $Hfg=(xyz)^d$.
\end{remark}

\begin{example}\label{ex:threePhi}
In Example~\ref{ex:three} we have $\Phi(X,P)=G_P(X)$, with the six monomials above. For two monomials $f,g$ of degree three, by Remark~\ref{rem:weights} we can have $b_F(f,g)\ne0$ only if $fg=x^2y^2z^2$. The pair $f=g=xyz$ gives zero, because $b_F$ is alternating. By the expansion of $G_P$ in Example~\ref{ex:three} the form $b_F$ pairs $x^2y$ with $yz^2$, $x^2z$ with $y^2z$ and $xy^2$ with $xz^2$, and all the other pairs of monomials give zero. For instance, $b_F(x^2y,yz^2)=-1/9$ and $b_F(yz^2,x^2y)=1/9$. So the coefficient matrix of $\Phi$ has rank six, and $\operatorname{rad}(b_F)=\spn\{x^3,y^3,z^3,xyz\}=W$, as in Lemma~\ref{lem:Phi}(d).
\end{example}

\begin{corollary}[Odd-degree identity]\label{cor:valles}
For every $H\in R_d$,
\[
H\circ_X\Phi_H(X,P)=0
\quad\text{for all }P\in\mathbb P^2.
\]
In particular, for $F=\prod_i\ell_i$ we have $U+\CC F\subseteq W$ (see also \cite[Theorem~3.1]{Val} and \cite[Proposition~3.2]{DIV}). If $F\notin U$, then $[F]\in\Gamma_Z$, and in this case $\Gamma_Z=\{[F]\}$ if and only if $\dim W=d+1$.
\end{corollary}

\begin{proof}
The form $b_H(f,g)$ is alternating in its three arguments. Thus $b_H(H,g)=0$ for every $g\in R_d$.
By the perfectness of the apolar pairing in the $P$-variables,
the polynomial $H\circ_X\Phi_H(X,P)$ vanishes
identically. With $H=F$ we have $F\in W$, and we have already seen that $U\subseteq W$. The last assertion follows from $\dim U=d$.
\end{proof}

\subsection{The surfaces \texorpdfstring{$\mathcal{X}_f$}{Xf} and their osculating spaces}
Let $S_Z\subset\PP(V^*)$ be the closure of the image of the rational map $\PP^2\dashrightarrow\PP(V^*)$ defined by the linear system $V$ of the curves of degree $d$ through $Z$. For $f\in R_d\setminus U$ let $\mathcal{X}_f$ be the closure of the image of the rational map defined by $V_f$, that is, the projection of $S_Z$ from the point $[f]$. Now we will relate these surfaces to the cones $G_P$.

First we prove that the cones $G_P$ define an embedding of the blow-up of the dual plane at $Z$.

\begin{proposition}\label{prop:embedding}
Let $Y$ be the blow-up of the dual plane at $Z$. The map $P\mapsto[G_P]$ extends to a closed immersion $Y\to\PP(V)$, and it is defined by the subsystem $\operatorname{im}B\subseteq V$. In particular, $V$ embeds $Y$ in $\PP^{2n^2+3n+1}$, and $V_f=f^\perp\cap V$ embeds $Y$ for every $f\in W\setminus U$ (see also \cite[Theorem~7.1]{INT}).
\end{proposition}
\begin{proof}
For $\lambda\in V^*$ the coordinate $\lambda(G_P)$ is a form in $P$, and by the antisymmetry of $\Phi$ we have $\lambda(G_P)=((\lambda\otimes\operatorname{id})\Phi)(P)=-B(\lambda)(P)$. Thus the map is defined by $\operatorname{im}B$. For $P\notin Z$ we have $G_P\ne0$. Let $E_i$ be the exceptional curve over $P_i$. At $P_i+tv$ the first nonzero term of the expansion of $G_P$ is
\[
t\,m_vQ_i,\qquad m_v=\det(X,v,P_i),\quad Q_i=\prod_{j\ne i}\det(X,P_i,P_j),
\]
and after division by $t$ we obtain the value $m_vQ_i$ of the lifted map on $E_i$. So the map is defined on $Y$.

The points of $Z$ are not all collinear. Thus for every $P\notin Z$ the product $G_P$ has at least two distinct lines, and for every $i$ the product $Q_i$ has at least two distinct lines. Therefore we recover the image of the point in the plane as the intersection of the lines of the product. On $E_i$ we divide by $Q_i$ and we recover the direction $v$. Thus the map is injective.

Now we will prove that the differential is injective. We denote by $D_vG$ the derivative of a form $G$ in the direction $v\in\CC^3$. Let $G$ be a product of lines through a point $P$, at least two of them distinct. Then $D_PG=0$, and if $D_vG=0$ with $v$ not proportional to $P$, then $G$ depends on only one variable, that is, it is a power of a linear form. So $D_vG=0$ only if $v$ is proportional to $P$. The same holds for the image $G$ of every point $q$ of $Y$, with $P$ the image of $q$ in the plane.

Let $w$ be a tangent vector at $q$ in the kernel of the differential. Along a curve with tangent vector $w$ we choose representatives $P$ and $G$, and we denote by a dot the derivative at $q$. We have $D_PG=0$ along the curve, thus $D_{\dot P}G+D_P\dot G=0$. The form $\dot G$ is proportional to $G$. Thus $D_P\dot G=0$ and $D_{\dot P}G=0$. Therefore $\dot P$ is proportional to $P$, that is, $w$ is in the kernel of the differential of $Y\to\PP^2$. Thus $w=0$ if $q$ is not on an exceptional curve, and $w$ is tangent to $E_i$ if $q\in E_i$. On $E_i$ the map is $v\mapsto[m_vQ_i]$. It is linear and injective on the classes of $v$ modulo $P_i$, and therefore $w=0$.

The surface $Y$ is projective, and we proved that the map and its differential are injective. Thus $\operatorname{im}B$ defines a closed immersion of $Y$. For $f\in W\setminus U$ we have $\operatorname{im}B\subseteq V_f\subseteq V$ by the definition of $W$, and larger systems separate the same points and tangent vectors.
\end{proof}

Let $D\subseteq V$ be a subspace and let $q$ be a point of $Y$. We consider the forms of $V$ as sections of the corresponding line bundle on $Y$. The {\em rank of the jets of order $s$} of $D$ at $q$ is the codimension in $D$ of the space of the forms of $D$ which vanish to order at least $s+1$ at $q$. If $q$ is the point over $P\notin Z$, these are the forms of $D$ with multiplicity at least $s+1$ at $P$. If $D$ embeds $Y$, then the hyperplanes which contain the osculating space of order $s$ of the image of $Y$ at the image of $q$ correspond to these forms (see \cite[Theorem~5.1]{DIV} and \cite{MMO}). Thus the rank of the jets is the dimension of this osculating space plus one.

\begin{remark}\label{rem:osc}
In $\PP(V^*)$ the osculating hyperplanes of order $d-1$ at general points of the projected Veronese surface $S_Z$ are defined by $G_P$, by the cone calculation in Lemma~\ref{lem:W}. Their common intersection is $\PP(\operatorname{Ann}_{V^*}(\operatorname{im}B))=\PP(\ker B)$, because the cones $G_P$ at the general points span $\operatorname{im}B$. By Lemma~\ref{lem:Phi}(c) it is the space $\Gamma_Z=\PP(W/U)$ (see also \cite[Proposition~2.7]{INT}).
\end{remark}

Now we will relate $\Gamma_Z$ to the osculating spaces of the surfaces $\mathcal{X}_f$.

\begin{proposition}\label{prop:jets}
Let $f\in R_d\setminus U$. The surface $\mathcal{X}_f$ has an osculating defect of order $d-1$ if and only if $[f]\in\Gamma_Z$. In this case $\mathcal{X}_f$ satisfies exactly one Laplace equation of order $d-1$, and its osculating hyperplane of order $d-1$ at a general point is defined by the cone $G_P$ (see \cite[Theorem~3.2]{MMO}, and also \cite[Propositions~2.7 and~7.3]{INT}).
\end{proposition}
\begin{proof}
We have $\dim V_f=N_d-d-1=\binom{d+1}2$. By the proof of Lemma~\ref{lem:W}(b), for a general point $P$ the forms of $V$ with multiplicity $d$ at $P$ are the multiples of $G_P$. Thus the jets of order $d-1$ of $V_f$ at $P$ have maximal rank if and only if $f\circ G_P\ne0$. Suppose that $f\notin W$. Then at a general point these jets have maximal rank, and in particular the jets of order one have rank three. So $\mathcal{X}_f$ is a surface, and the map defined by $V_f$ gives a local parametrization of $\mathcal{X}_f$ at a general point. Thus its osculating space of order $d-1$ at a general point is the whole space. Now suppose that $f\in W$. Then $V_f$ embeds $Y$ by Proposition~\ref{prop:embedding}, and the osculating space of order $d-1$ of $\mathcal{X}_f$ at a general point is the hyperplane defined by $G_P$.
\end{proof}

That is, $[f]\in\Gamma_Z$ if and only if $G_P$ is an unexpected cone for $V_f$, as in the Introduction. By Lemma~\ref{lem:W}(c), this happens if and only if the ideal $(\ell_1^d,\ldots,\ell_d^d,f)$ fails the WLP in degree $d-1$.

\begin{example}\label{ex:togliatti}
In Example~\ref{ex:three} the surface $S_Z\subset\PP^6$ is the blow-up of the plane at three points, embedded by the cubics through them. That is, $S_Z$ is the del Pezzo surface of degree six. The system $V_F$ is spanned by the six monomials other than $x^3,y^3,z^3,xyz$, and $\mathcal{X}_F\subset\PP^5$ is the surface of Togliatti of the Introduction. For a general point $P$ the cone $G_P$ is the union of the three lines joining $P$ to the coordinate points. Up to a scalar, it is the only cubic of $V$ with multiplicity three at $P$, and it belongs to $V_F$. Thus $\mathcal{X}_F$ satisfies exactly one Laplace equation of order two, and $S_Z$ satisfies none.
\end{example}

\subsection{Parity}
By the parity of $\dim V$ we have the following result (see also \cite[Propositions~4.1 and~5.9]{INT}).

\begin{theorem}[Parity]\label{thm:parity}
The space $\Gamma_Z$ is not empty, and we have
\[
\dim\ker\Phi\equiv n\pmod 2\qquad\text{and}\qquad\dim\Gamma_Z=\dim\ker\Phi-1\equiv n-1\pmod 2.
\]
In particular:
\begin{enumerate}
\item[(i)] if $n$ is even, then $\dim W\ge d+2$, and $\Gamma_Z$ contains a line for every arrangement of $d$ distinct lines, not all concurrent;
\item[(ii)] if $n$ is odd, then $\dim W\ge d+1$, and $\Gamma_Z$ is a point if and only if $\rk\Phi=\dim V-1$, the maximal rank of an antisymmetric form on an odd-dimensional space.
\end{enumerate}
\end{theorem}

\begin{proof}
We have $\dim V=\binom{d+2}{2}-d=2n^2+3n+2$ and $\rk B$ is even, thus
\[
\dim W-d=\dim\ker B\equiv n\pmod 2.
\]
Suppose $n$ is even. On the dense open set of ordered arrangements with no three concurrent lines, by Lemma~\ref{lem:Fnotin} and Corollary~\ref{cor:valles} we have a nonzero class $F+U\in W/U$. Thus $\dim W-d$ is positive and even, and therefore $\dim W\ge d+2$ there.

Now we will extend this bound to all the arrangements. The $N_d\times N_d$ coefficient matrix $M$ of $\Phi$ in the monomials of $X$ and $P$ has rank $\rk B$, because the contraction with $\Phi$ factors through $R_d^*\twoheadrightarrow V^*$, followed by $B$ and by $V\hookrightarrow R_d$. The entries of $M$ are polynomials in the coefficients of the lines. Therefore the condition $\rk M\le N_d-d-2$, that is, $\dim W\ge d+2$, is closed. The space of ordered arrangements of distinct lines, not all concurrent, is irreducible, and thus the bound holds in this whole space. Thus we have (i).

For odd $n$, $\dim W-d$ is odd and at least one. Therefore $\Gamma_Z$ is a point if and only if $\dim\ker B=1$, and we have (ii).
\end{proof}
\subsection{General and cyclic arrangements}
By Theorem~\ref{thm:parity} the rank of $\Phi$ is at most $\dim V-1$ if $n$ is odd and at most $\dim V-2$ if $n$ is even. For $d$ general points of the plane this bound is due to Fu and Nie, who studied the space spanned by the cones $G_P$ (see \cite[Theorems~2.3 and~3.1]{FN}). On the basis of computations, Bo Ilic conjectured that for general points the equality holds (see \cite{FN} and \cite[Conjecture~3.2.1]{Cho}). In \cite{INT} the authors proved this conjecture, and they also determined the space $W$ for the cyclic arrangement. Here we recall these two results, which we will use in the next sections.

\begin{theorem}[{\cite[Theorem~4.2 and Corollary~6.4]{INT}}]\label{thm:INT} \hspace{1cm}\\
\begin{enumerate}
\item[(i)] For a general arrangement of $2n+1$ lines, $\rk\Phi=\dim V-1$ if $n$ is odd and $\rk\Phi=\dim V-2$ if $n$ is even. Equivalently, $\dim W=2n+2$ for odd $n$ and $\dim W=2n+3$ for even $n$.
\item[(ii)] Let $n\ge2$, let $\mu_d$ be the group of $d$-th roots of unity, and consider the cyclic arrangement, given by
\[
 \ell_t=t^{-1}x+y+tz\quad(t\in\mu_d).
\]
The dual points are $(1:t:t^2)$, so no three of the lines are concurrent. Let $h_j=(xz)^jy^{d-2j}$ for $1\le j\le n$. With $H=\spn(h_1,\ldots,h_n)$ we have
\[
 W=U\oplus H,\qquad \dim W=3n+1,\qquad \dim\ker\Phi=n.
\]
\end{enumerate}
\end{theorem}
\begin{proof}
For (i) see \cite[Theorem~4.2]{INT}. For (ii) see \cite[Corollary~6.4]{INT}, and also \cite[Example~5.12]{INT} for $d\ge7$.
\end{proof}

\begin{example}\label{ex:cyclic5}
For $d=5$ the cyclic arrangement is
\[
F=\prod_{t^5=1}(t^{-1}x+y+tz)=x^5+y^5+z^5-5xy^3z+5x^2yz^2,
\]
and $H=\spn\{xy^3z,\,x^2yz^2\}$. Thus $\Gamma_Z$ is the line through $[xy^3z]$ and $[x^2yz^2]$. The sum of $t^k$ over the fifth roots of unity is zero unless $5$ divides $k$. Thus
\[
\frac15\sum_{t^5=1}\ell_t^5=x^5+y^5+z^5+20\,xy^3z+30\,x^2yz^2=F+25\,(xy^3z+x^2yz^2).
\]
That is, $F\equiv-25\,(xy^3z+x^2yz^2)$ modulo $U$, and the point $[F]$ of $\Gamma_Z$ is $[xy^3z+x^2yz^2]$.
\end{example}

\section{Five lines: the osculating behaviour of the surfaces \texorpdfstring{$\mathcal{X}_f$}{Xf}}\label{sec:geom}
In this section we deal with five lines. First we prove that $\Gamma_Z$ is a line if no four of them are concurrent. Then we compute the kernel of the jets of order $d-1$ of $V$ at every point of $Y$, for an arbitrary arrangement. Finally we study the osculating spaces of order four of the surfaces $\mathcal{X}_f$ at the special points for five general lines, and we prove Theorem~\ref{thm:A}.

\subsection{The line \texorpdfstring{$\Gamma_Z$}{Gamma Z}}\label{sec:n2}

\begin{theorem}\label{thm:five}
Let $Z$ be the set of the dual points of five distinct lines, no four of them concurrent. Then $\dim W=7$, and $\Gamma_Z$ is a line. Moreover, for every $[f]\in\Gamma_Z$ the surface $\mathcal{X}_f\subset\PP^{14}$ is smooth of degree $20$ and satisfies exactly one Laplace equation of order four.
\end{theorem}
\begin{proof}
By Theorem~\ref{thm:parity}(i) we have $\dim W\ge7$, and by Lemma~\ref{lem:Phi}(d) we have $\dim W=21-\operatorname{rank}\Phi$. Thus we need to prove that $\operatorname{rank}\Phi\ge14$. In order to do so, first we will choose the coordinates, and then we will give a nonzero minor of order $14$ of the matrix of the coefficients of $\Phi$.

First note that $\dim W$ does not depend on the coordinates. Indeed, for an invertible matrix $T$ and a form $f$ let us write $f_T(X):=f(TX)$. By the formula for $b_H$ on the powers of linear forms in the proof of Lemma~\ref{lem:Phi}(a) we have
\[b_{F_T}(f_T,g_T)=(\det T)^d\,b_F(f,g).\]
Thus $f\in\operatorname{rad}(b_F)$ if and only if $f_T\in\operatorname{rad}(b_{F_T})$. That is, the forms $f_T$ with $f\in W$ are the space $W$ of the arrangement of the lines $(\ell_i)_T$. Moreover, $W$ does not change if we multiply $F$ by a nonzero constant.

Now we claim that we can choose four of the five lines with no three of them concurrent. This is clear if the arrangement has no triple points. Suppose that three of the lines meet at a point $p$. No four of the lines are concurrent, so the other two lines do not contain $p$, and their intersection belongs to at most one of the three lines through $p$. We take these two lines and two of the lines through $p$ which do not contain their intersection. Therefore we can suppose that the four lines are $x$, $y$, $z$ and $x+y+z$.

Let $\alpha x+\beta y+\gamma z$ be the fifth line. At least two of its coefficients are nonzero. The permutations of the coordinates preserve the product $xyz(x+y+z)$, and we claim that after one of them, and after the division of the fifth line by the coefficient of $x$, we have
\[
F=xyz(x+y+z)(x+ay+bz)\qquad\text{with}\qquad a^2-a+1\ne0.
\]
We will use this condition on $a$ only at the end of the proof. If one of the coefficients is zero, then we permute the coordinates so that it is the coefficient of $y$, and we have $a=0$. Suppose that $\alpha\beta\gamma\ne0$. If $\beta/\alpha$ is not a root of $t^2-t+1$, then we have the claim with $a=\beta/\alpha$. If $\gamma/\alpha$ is not a root, then we exchange $y$ and $z$ and we have $a=\gamma/\alpha$. If both of them are roots, then their cubes are equal to $-1$, and the cube of $\gamma/\beta$ is $1$. Thus $\gamma/\beta$ is not a root, and we take the coordinates in the order $y,z,x$, with $a=\gamma/\beta$.

Now let us order the monomials of degree $d$, in $X$ and in $P$, so that $x^iy^jz^{d-i-j}$ is in the position $s=\binom{i+j+1}2+i$, with $0\le s<N_d$, and let $M$ be the matrix of the coefficients of $\Phi$ in this order. Here $d=5$ and $N_d=21$. We have $\operatorname{rank}M=\operatorname{rank}\Phi$, and $M$ is alternating by Lemma~\ref{lem:Phi}(a). Let us consider the principal submatrix of $M$ with the rows and columns in the positions $1,\ldots,12,16,17$. In this submatrix the rows in the positions $1,\ldots,5$ have nonzero entries only in the columns $17,16,12,11,10$, and with the columns in this order these entries form a triangular matrix with diagonal $1,-1,-3,2,1$. The matrix $M$ is alternating, so the same holds for the columns in the positions $1,\ldots,5$. Thus the minor is $36$ times the determinant of the submatrix with rows and columns in the positions $6,7,8,9$, which is
\[
\begin{pmatrix}0&N\\-N^t&0\end{pmatrix},\qquad
N=\begin{pmatrix}3&-(a+1)\\-3(a+1)&3a\end{pmatrix},\qquad
\det N=-3(a^2-a+1).
\]
Therefore the minor is $324\,(a^2-a+1)^2\ne0$, and we have $\operatorname{rank}\Phi\ge14$.

Now let $[f]\in\Gamma_Z$, let $Y=\Bl_Z\PP^2$, let $H$ be the pullback of the class of a line and let $E_i$ be the exceptional curve over $P_i$. We have $\dim V_f=15$, and by Proposition~\ref{prop:embedding} the system $V_f$ embeds $Y$ in $\PP^{14}$. The curves of $V_f$ have class $5H-\sum_iE_i$, and $(5H-\sum_iE_i)^2=25-5=20$. Thus $\mathcal{X}_f$ is a smooth surface of degree $20$, and by Proposition~\ref{prop:jets} it satisfies exactly one Laplace equation of order four (see also \cite[Theorem~7.1 and Proposition~7.3]{INT}).
\end{proof}

If four of the five lines are concurrent, then $\dim\Gamma_Z$ is $3$ if their cross-ratio is equianharmonic, that is, if it is a root of $t^2-t+1$, and $1$ otherwise (see \cite[Theorem~5.3]{INT}). Thus we know $\dim\Gamma_Z$ for every arrangement of five distinct lines, not all concurrent.

We will also need the following consequence of the proof of Theorem~\ref{thm:five}.

\begin{corollary}\label{cor:square}
For five general lines we have $W\cap\ell_i^2R_3=\CC\,\ell_i^5$ for $i=1,\ldots,5$.
\end{corollary}
\begin{proof}
Let $F$ and $M$ be as in the proof of Theorem~\ref{thm:five}. The positions $1,\ldots,9$ are those of the monomials divisible by $z^2$, except $z^5$. The rows of $M$ in these positions are linearly independent, because the minor of that proof is not zero. By Lemma~\ref{lem:Phi}(d) a form $\sum_\alpha c_\alpha X^\alpha$ belongs to $W$ if and only if the combination of the rows of $M$ with the coefficients $\alpha!\,c_\alpha$ is zero. Thus no nonzero combination of these nine monomials belongs to $W$. We have $z^5\in U\subseteq W$, and therefore $W\cap z^2R_3=\CC z^5$. Here $z$ is one of the five lines.

The ordered arrangements of five lines with no four of them concurrent are parametrized by an irreducible variety, and $\dim W=7$ for all of them. The space $W\cap\ell_i^2R_3$ contains $\ell_i^5$, and its dimension is upper semicontinuous, because $\dim W$ is constant. Thus for each $i$ the condition $W\cap\ell_i^2R_3=\CC\,\ell_i^5$ is open. It holds for the arrangement above, if we order its lines so that $\ell_i=z$. Therefore the five conditions hold on a nonempty open set of arrangements.
\end{proof}

\subsection{The kernel of the jet map}\label{sec:jetsgeneral}
In this subsection $d=2n+1$ is arbitrary, $Y=\Bl_Z\PP^2$, $E_i$ is the exceptional curve over $P_i$ and $f\in W\setminus U$. For $q\in Y$ let $K_q\subseteq V$ be the kernel of the jets of order $d-1$ at $q$, that is, the space of the sections which vanish to order at least $d$ at $q$. The form $f$ defines by apolarity a nonzero linear functional on $V$, with kernel $V_f$. Thus the rank of the jets of order $d-1$ of $V_f$ at $q$ is
\[
\dim V-1-\dim K_q+\delta_q(f),
\]
where $\delta_q(f)=1$ if this functional is not zero on $K_q$ and $\delta_q(f)=0$ otherwise. That is, $\delta_q(f)=0$ if and only if $f$ is apolar to $K_q$. Now we will compute $K_q$.

\begin{proposition}\label{prop:Kq}
\begin{enumerate}
\item[(a)] Let $q$ be the point over $P\notin Z$, let $s$ be the number of distinct lines $PP_i$ and let $C_P$ be the product of their equations. Then $K_q$ is the space of the products of $C_P$ by the forms of degree $d-s$ in two independent linear forms vanishing at $P$. In particular $\dim K_q=d-s+1$.
\item[(b)] Let $q\in E_i$. Let $a,b,w$ be coordinates with $a,b$ vanishing at $P_i$ and $w(P_i)\ne0$, let $m\in\CC[a,b]_1$ be the line of the direction $q$, and let $S_j=\CC[a,b]_j$ and
\[
T_q=\bigoplus_{h=0}^nw^hm^{h+1}S_{d-2h-1}.
\]
Then $K_q$ is the space of the forms of $T_q$ which vanish at the points $P_j$ with $j\ne i$, and
\[
\dim K_q=(n+1)^2-\sum_{\rho\ne\rho_q}\min(k_\rho,n+1).
\]
Here $\rho$ runs over the lines through $P_i$ which contain other points of $Z$, $k_\rho$ is the number of these points on $\rho$, and $\rho_q$ is the line $m=0$.
\end{enumerate}
\end{proposition}
\begin{proof}
(a) A form of degree $d$ with multiplicity $d$ at $P$ is a cone with vertex $P$. If it vanishes at $P_i$ then it contains the line $PP_i$. Thus it is divisible by $C_P$. Conversely, every product of this kind is a cone with vertex $P$ which vanishes on $Z$.

(b) Let us write a section as $\sum_{j\ge1}w^{d-j}g_j$ with $g_j\in S_j$. In the affine chart $w=1$ and in a blow-up chart $a=t$, $b=tu$, it is represented by $\sum_{j=1}^dt^{j-1}g_j(1,u)$. At $q=(0,u_0)$, the monomial $t^{j-1}(u-u_0)^r$ has order $j-1+r$. Distinct $j$ give distinct powers of $t$, so vanishing to order $d$ requires $r\ge d+1-j$ in each summand. Equivalently, $m^{d-j+1}$ divides $g_j$, where $m=b-u_0a$ in this chart. The other chart gives the same description. With $h=d-j$ this is the space $T_q$, of dimension $\sum_{h=0}^n(d-2h)=(n+1)^2$. The other conditions are the evaluations at the points $P_j$ with $j\ne i$, and we need to compute the rank of these evaluations on $T_q$.

On a line $\rho$ through $P_i$ we can fix the values of $a$ and $b$, and the points of $\rho$ have distinct values of $w$. The restriction of a form of $T_q$ to $\rho$ is a polynomial of degree at most $n$ in $w$, and it is zero if $\rho=\rho_q$. Thus the rank is at most $\sum_{\rho\ne\rho_q}\min(k_\rho,n+1)$.

Now we will prove that this bound is attained. On each line $\rho\ne\rho_q$ we choose $\min(k_\rho,n+1)$ of the points and we prescribe arbitrary values at them. We choose the forms $s_h\in S_{d-2h-1}$ in the summands $w^hm^{h+1}s_h$ in descending order of $h$, from $n$ to $0$. For a line $\rho$ with $k_\rho\le h$, any value of $s_h$ at $\rho$ can be corrected with the coefficients of lower degree in $w$. For a line $\rho$ with $k_\rho\ge h+1$, the coefficient of $w^h$ is determined by the prescribed values and by the coefficients of higher degree, and it gives one condition on $s_h$, because $m$ is not zero on $\rho$. The number of these lines is at most $\lfloor2n/(h+1)\rfloor$, and
\[
\Bigl\lfloor\frac{2n}{h+1}\Bigr\rfloor\le d-2h=\dim S_{d-2h-1}.
\]
Indeed, $(h+1)(d-2h)-2n=1+h(2n-1-2h)\ge0$ for $h<n$, and for $h=n$ both sides are equal to one. So at each step there is a binary form $s_h$ with the required values.
\end{proof}

\begin{figure}[htbp]
\centering
\begin{tikzpicture}[scale=1.02, every node/.style={font=\scriptsize}]
  \begin{scope}
    \clip (-3.55,-3.55) rectangle (3.55,3.55);
    \draw[gray!75, line width=0.5pt] (-10.16502,5.57798) -- (9.92029,-7.55901);
    \draw[gray!75, line width=0.5pt] (-2.53648,10.76415) -- (2.29175,-12.74517);
    \draw[gray!75, line width=0.5pt] (10.78523,4.01193) -- (-11.02995,-5.99296);
    \draw[gray!75, line width=0.5pt] (-7.55057,-10.41504) -- (7.30585,8.43401);
    \draw[gray!75, line width=0.5pt] (1.93679,10.55855) -- (-1.09696,-13.24894);
    \draw[gray!75, line width=0.5pt] (11.95367,1.96731) -- (-11.11383,-4.65770);
    \draw[gray!75, line width=0.5pt] (-5.77825,-11.62054) -- (6.61809,8.93015);
    \draw[gray!75, line width=0.5pt] (12.15520,-4.18128) -- (-11.67485,-1.33021);
    \draw[gray!75, line width=0.5pt] (-5.02748,-13.53776) -- (5.50782,8.02627);
    \draw[gray!75, line width=0.5pt] (-12.11003,-10.28199) -- (5.91003,5.56975);
  \end{scope}
  \draw[gray!35, thin] (-3.55,-3.55) rectangle (3.55,3.55);

  \draw[red!75!black, fill=white, line width=0.7pt] (3.09957,-3.09785) circle (2.1pt);
  \draw[red!75!black, fill=white, line width=0.7pt] (0.80595,-1.59769) circle (2.1pt);
  \draw[red!75!black, fill=white, line width=0.7pt] (0.06972,-1.92576) circle (2.1pt);
  \draw[red!75!black, fill=white, line width=0.7pt] (0.57841,-0.10141) circle (2.1pt);
  \draw[red!75!black, fill=white, line width=0.7pt] (-0.93981,-0.45586) circle (2.1pt);
  \draw[red!75!black, fill=white, line width=0.7pt] (0.92308,-0.51105) circle (2.1pt);
  \draw[red!75!black, fill=white, line width=0.7pt] (-0.64238,-1.65029) circle (2.1pt);
  \draw[red!75!black, fill=white, line width=0.7pt] (-0.34045,0.07138) circle (2.1pt);
  \draw[red!75!black, fill=white, line width=0.7pt] (1.45632,-0.26650) circle (2.1pt);
  \draw[red!75!black, fill=white, line width=0.7pt] (-1.36254,-2.56399) circle (2.1pt);
  \draw[red!75!black, fill=white, line width=0.7pt] (0.71921,1.00354) circle (2.1pt);
  \draw[red!75!black, fill=white, line width=0.7pt] (1.01245,-1.17502) circle (2.1pt);
  \draw[red!75!black, fill=white, line width=0.7pt] (-0.38576,-2.68086) circle (2.1pt);

  \draw[red!75!black, fill=white, line width=0.7pt] (-0.02337,-1.47251) circle (2.1pt);
  \draw[red!75!black, fill=white, line width=0.7pt] (0.50158,-0.70436) circle (2.1pt);

  \fill[black] (-0.12236,-0.99051) circle (2.3pt) node[above left=2pt, fill=white, fill opacity=0.88, text opacity=1, inner sep=1pt] {$P_1$};
  \fill[black] (0.41992,-1.34520) circle (2.3pt) node[below right=2pt, fill=white, fill opacity=0.88, text opacity=1, inner sep=1pt] {$P_2$};
  \fill[black] (0.24017,-2.75575) circle (2.3pt) node[below right=2pt, fill=white, fill opacity=0.88, text opacity=1, inner sep=1pt] {$P_3$};
  \fill[black] (-3.10000,-2.35612) circle (2.3pt) node[above=3pt, fill=white, fill opacity=0.88, text opacity=1, inner sep=1pt] {$P_4$};
  \fill[black] (3.10000,3.09785) circle (2.3pt) node[left=3pt, fill=white, fill opacity=0.88, text opacity=1, inner sep=1pt] {$P_5$};

  \begin{scope}[shift={(0, -4.0)}]
    \fill[black] (-2.6, 0) circle (2.1pt) node[right=4pt, black] {$P_1,\ldots,P_5$};
    \draw[red!75!black, fill=white, line width=0.7pt] (0.4, 0) circle (2.1pt) node[right=4pt, black] {the fifteen crossings};
  \end{scope}
\end{tikzpicture}
\caption{Five points, the ten joining lines and the fifteen crossings, three on each line.}
\label{fig:crossings}
\end{figure}
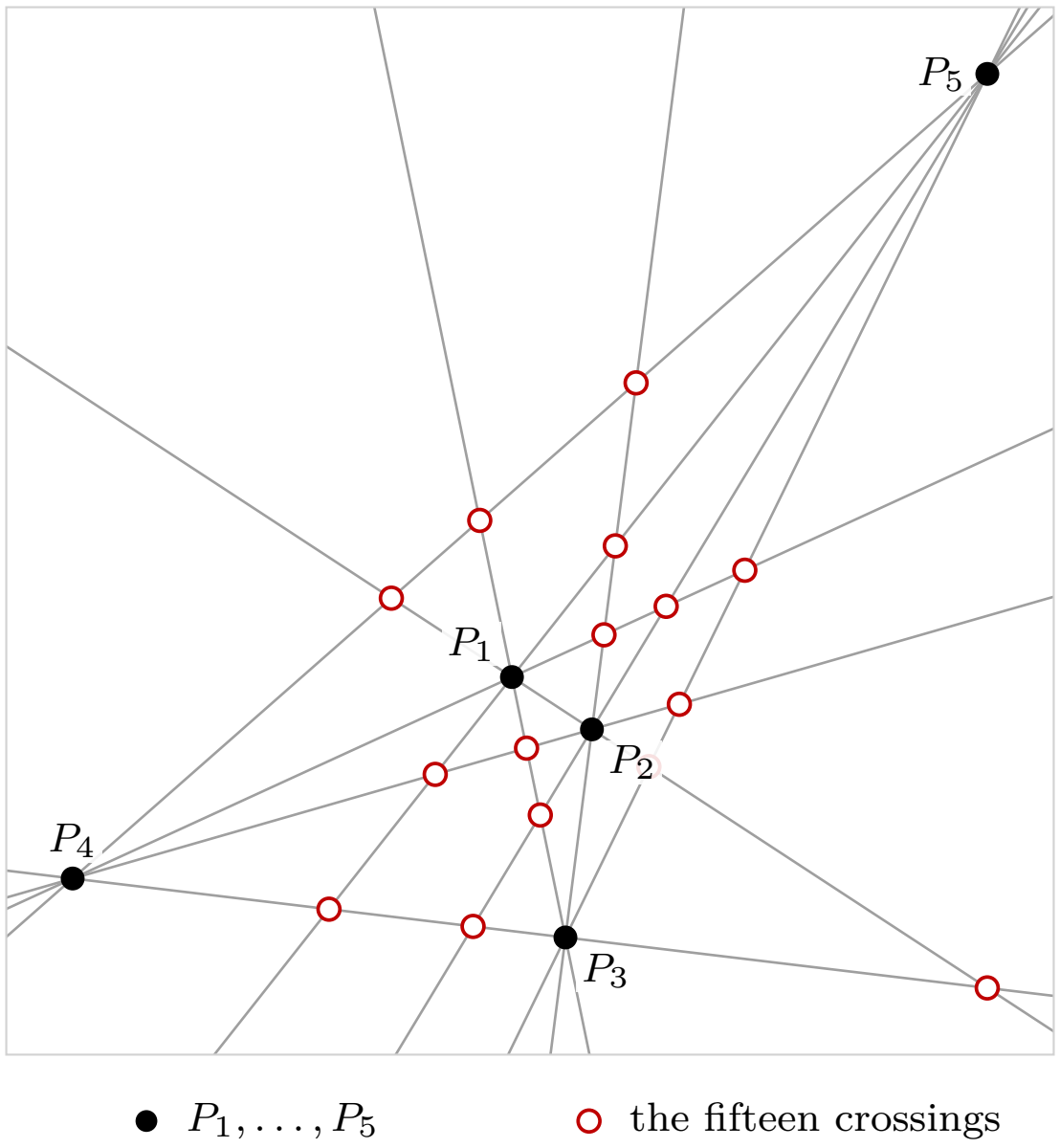

Now let $d=5$ and suppose that no three points of $Z$ are collinear. We call the lines joining two points of $Z$ {\em joining lines}, and the points outside $Z$ where two of them meet {\em crossings} (see Figure~\ref{fig:crossings}). A point outside $Z$ belongs to at most two joining lines. Four points of $Z$ give three crossings, and thus there are $3\binom54=15$ crossings. We have $\dim V=16$. Thus by Proposition~\ref{prop:Kq} we have the following table of the ranks of the fourth jets of $V_f$ at a point $q$ of $Y$.
\[
\begin{array}{l|c|c}
\text{position of }q&\dim K_q&\text{rank}\\ \hline
\text{outside the joining lines and the exceptional curves}&1&14\\
\text{on exactly one joining line, outside }Z&2&13+\delta_q(f)\\
\text{at a crossing}&3&12+\delta_q(f)\\
\text{on }E_i\text{, outside the directions of the joining lines}&5&10+\delta_q(f)\\
\text{on }E_i\text{, at the direction of a joining line}&6&9+\delta_q(f)
\end{array}
\]
In the first row we have $K_q=\CC G_P$ and $f\in W$. Thus $\delta_q(f)=0$. In the last two rows the sum of Proposition~\ref{prop:Kq}(b) has four terms equal to one, or three of them if $m=0$ is a joining line. Thus we need to know when $f$ is apolar to $K_q$ in the other four cases.

\subsection{The exceptional curves and the joining lines}\label{sec:fivegen}
In this subsection $d=5$ and no three points of $Z$ are collinear. For the surface of Togliatti, that is, for $d=3$, Lanteri and Mallavibarrena proved that the second osculating space is a hyperplane except at six points, where it is a plane (see \cite[Proposition~4.3]{LM}). Here we deal with the points of the exceptional curves, of the joining lines and of their crossings. Recall that the rank of the fourth jets of $V_f$ at a point of $Y$ is the dimension of the fourth osculating space of $\mathcal{X}_f$ at its image plus one.

Let $f\in W\setminus U$ and let $P\notin\bigcup_{i<j}\overline{P_iP_j}$. By the first row of the table of Subsection~\ref{sec:jetsgeneral} the fourth osculating space of $\mathcal{X}_f$ at the image of $P$ is the hyperplane defined by the cone $G_P$, which does not depend on $f$. The five linear factors of $G_P$ define distinct lines $\overline{PP_i}$, each containing exactly one point of $Z$. Therefore the divisor defined by $G_P$ on $Y$ is $\sum_{i=1}^5\widetilde{\overline{PP_i}}$, where $\widetilde{\overline{PP_i}}$ denotes the strict transform of $\overline{PP_i}$. Each component has class $H-E_i$.

First we deal with the exceptional curves. Let us fix $i$. We choose the coordinates so that $\ell_i=x$. That is, for an invertible matrix $N$ we replace every form $f(X)$ in the variables of the lines by $f(NX)$ and every form $h(X)$ on the dual plane by $h((N^T)^{-1}X)$. By (A3) we have $f(NX)\circ h((N^T)^{-1}X)=f\circ h$. Thus the spaces $U$, $V$, $W$ and $K_q$ become the corresponding spaces of the arrangement in the new coordinates, and we keep the same symbols. Now $P_i=(1:0:0)$. Let us write $P_j=(x_j:y_j:z_j)$ for $j\ne i$. That is, $\ell_j=x_jx+l_j$ with $l_j=y_jy+z_jz$. Let
\[
\Delta(y,z):=\prod_{j\ne i}l_j(z,-y).
\]
The roots of the binary quartic $\Delta$ are the four directions $(y_j:z_j)$, and they are distinct, because no three points of $Z$ are collinear. We denote by $\Delta_y$ and $\Delta_z$ the partial derivatives of $\Delta$.

\begin{lemma}\label{lem:local}
In these coordinates let $f\in W$. Then the following hold.
\begin{enumerate}
\item[(a)] There is a form $u\in U$ such that $f-u=xS+x^2g$, with $S\in\CC[y,z]_4$ and $g\in R_3$.
\item[(b)] The form $S$ is apolar to $y\Delta_z$, $z\Delta_y$ and $y\Delta_y-z\Delta_z$.
\item[(c)] If $S\ne0$, then $S$ is not divisible by the cube of a linear form.
\end{enumerate}
\end{lemma}
\begin{proof}
Let $P=(1:\lambda:\mu)$ and $L=\mu y-\lambda z$. We have $X\times P=(L,\,z-\mu x,\,\lambda x-y)$, and for $j\ne i$ we have
\[
l_j(z-\mu x,\lambda x-y)=l_j(z,-y)-x\,\Bigl(\lambda\frac{\partial}{\partial y}+\mu\frac{\partial}{\partial z}\Bigr)l_j(z,-y).
\]
We have $G_P=F(X\times P)$ and $F=x\prod_{j\ne i}(x_jx+l_j)$. Thus in $G_P$ the terms of degree at most two in $\lambda,\mu$ are
\[
L\,\Delta+L^2Q-x\,L\,(\lambda \Delta_y+\mu \Delta_z),
\]
where $Q$ is a binary cubic in $y,z$.

(a) The form $f$ is apolar to $G_P$ for every $P$. The term of degree one is $L\,\Delta=\mu\,y\Delta-\lambda\,z\Delta$, which does not contain $x$. Thus the binary quintic $f(0,y,z)$ is apolar to $y\Delta$ and to $z\Delta$. The binary quintics which are apolar to these two forms are a space of dimension four. It contains the forms $l_j^5$ with $j\ne i$, because by (A1) we have $l_j^5\circ h=5!\,h(y_j,z_j)$ for every binary quintic $h$, and $\Delta(y_j,z_j)=0$. These four forms are linearly independent. Thus $f(0,y,z)=\sum_{j\ne i}c_jl_j^5$, and we take $u=\sum_{j\ne i}c_j\ell_j^5$.

(b) We have $f-u\in W$. The terms of degree two in $\lambda,\mu$ have degree at most one in $x$. Thus they are apolar to $x^2g$. The form $xS$ is apolar to $L^2Q$, and $(xS)\circ(x\,L\,h)=S\circ(L\,h)$ for every binary cubic $h$. Thus $S$ is apolar to
\[
L\,(\lambda \Delta_y+\mu \Delta_z)=-\lambda^2\,z\Delta_y+\mu^2\,y\Delta_z+\lambda\mu\,(y\Delta_y-z\Delta_z)
\]
for every $\lambda,\mu$, and we have (b).

(c) The three forms of (b) span the space of the forms $(a_{11}y+a_{12}z)\Delta_y+(a_{21}y+a_{22}z)\Delta_z$ with $a_{11}+a_{22}=0$, and the linear changes of the coordinates $y,z$ preserve this description. Suppose that $S\ne0$ is divisible by the cube of a linear form. Then after such a change we have $S=y^4$ or $S=y^3z$. Let $\Delta=\sum_kc_ky^kz^{4-k}$. The coefficients of $y^4$ in $y\Delta_z$ and in $y\Delta_y-z\Delta_z$ are $c_3$ and $4c_4$, and the coefficients of $y^3z$ in $z\Delta_y$ and in $y\Delta_y-z\Delta_z$ are $4c_4$ and $2c_3$. In both cases we obtain $c_3=c_4=0$ by (b). That is, $z^2$ divides $\Delta$. But $\Delta$ has four distinct roots.
\end{proof}

\begin{proposition}\label{prop:exc}
Suppose that no three points of $Z$ are collinear and that $W\cap\ell_i^2R_3=\CC\,\ell_i^5$. Then no form $f\in W\setminus U$ is apolar to $K_q$ for $q\in E_i$. Thus the fourth jets of $V_f$ have rank $11$ at the points of $E_i$ outside the four directions of the joining lines, and rank $10$ at those directions.
\end{proposition}
\begin{proof}
We use the coordinates and the notation of Lemma~\ref{lem:local}. If $S=0$, then $f-u\in W\cap x^2R_3=\CC x^5\subseteq U$, and $f\in U$. Thus $S\ne0$. Let $m\in\CC[y,z]_1$ be the line of the direction $q$. For a binary quadric $h$ in $y,z$ there is a unique binary cubic $c_h$ such that $c_h(y_j,z_j)=x_jh(y_j,z_j)$ for every $j\ne i$, because the four directions $(y_j:z_j)$ are distinct. Let $g_h:=m^2(xh-c_h)$. In the notation of Proposition~\ref{prop:Kq}(b), with $w=x$, $a=y$ and $b=z$, the form $g_h$ belongs to $T_q$, and it vanishes at the points $P_j$ with $j\ne i$. Thus $g_h\in K_q$. We have $u\circ g_h=0$, because $g_h\in V$, and therefore
\[
f\circ g_h=(xS+x^2g)\circ(x\,m^2h-m^2c_h)=S\circ(m^2h).
\]
Suppose that $f$ is apolar to $K_q$. Then $S$ is apolar to $m^2h$ for every $h$, and by (A2) we have $m^2\circ S=0$. After a linear change of the coordinates $y,z$ we can suppose that $m\circ S$ is the derivative of $S$ with respect to $y$. Then $S=z^3(\alpha y+\beta z)$, which contradicts Lemma~\ref{lem:local}(c). Thus $\delta_q(f)=1$, and we have the two ranks by the table of Subsection~\ref{sec:jetsgeneral}.
\end{proof}

Now we deal with the joining lines and with their crossings. For $i\ne j$ let $L_{ij}:=\det(X,P_i,P_j)$ be the equation of the line $\overline{P_iP_j}$. Let us fix a point $Q\in Z$ outside this line, and for $P=sP_i+tP_j$ let
\[
H_P:=L_{ij}\,\det(X,P,Q)\prod_{k\ne i,j}\det(X,P,P_k).
\]

\begin{proposition}\label{prop:strata}
Suppose that no three points of $Z$ are collinear, and let $f\in W$.
\begin{enumerate}
\item[(a)] We have $f\circ H_P=st\,A_f(s,t)$, where $A_f$ is a binary form of degree two, and $A_f=0$ if $f\in U$. If $P$ is outside $Z$ and it is not a crossing, then $K_P$ is spanned by $G_P$ and $H_P$. Thus for $f\notin U$ the fourth jets of $V_f$ have rank $13$ at $P$ if $A_f(s,t)=0$, and rank $14$ otherwise.
\item[(b)] Let $P$ be the crossing of the lines $\overline{P_iP_j}$ and $\overline{P_kP_l}$, and let $D:=\det(X,P,P_r)$, where $r$ is the fifth index. Then $K_P$ is spanned by $L_{ij}^3L_{kl}D$, $L_{ij}^2L_{kl}^2D$ and $L_{ij}L_{kl}^3D$, and $G_P$ is proportional to the second one. Thus for $f\notin U$ the fourth jets of $V_f$ have rank $12$ at $P$ if $f$ is apolar to $L_{ij}^3L_{kl}D$ and to $L_{ij}L_{kl}^3D$, and rank $13$ otherwise.
\item[(c)] Let $\xi,\eta$ be linear forms in $(s,t)$ such that the three crossings of the line $\overline{P_iP_j}$ are the zeros of $\xi$, $\eta$ and $\xi-\eta$. Then $A_F$ is a nonzero multiple of $\xi^2-\xi\eta+\eta^2$. Thus $A_F$ has two distinct zeros, different from the three crossings, and the fourth jets of $V_F$ have rank $13$ at the fifteen crossings.
\end{enumerate}
\end{proposition}
\begin{proof}
(a) The coefficients of $H_P$ are forms of degree four in $(s,t)$, and the same holds for $f\circ H_P$. We have $\det(X,P_i+\varepsilon Q,P_i)=\varepsilon\det(X,Q,P_i)$. Thus the coefficient of $\varepsilon$ in $G_{P_i+\varepsilon Q}$ is $-H_{P_i}$, and $f$ is apolar to all the cones. So $f\circ H_P$ vanishes at $t=0$, and in the same way it vanishes at $s=0$. If $f\in U$, then $f$ is apolar to $H_P\in V$. Now let $P$ be outside $Z$ and the crossings. The lines $\overline{PP_m}$ are four distinct lines, and the product of their equations is $C_P=L_{ij}\prod_{k\ne i,j}\det(X,P,P_k)$. By Proposition~\ref{prop:Kq}(a) the space $K_P$ is spanned by $C_PL_{ij}$, which is proportional to $G_P$, and by $C_P\det(X,P,Q)=H_P$. The form $f$ is apolar to $G_P$. Thus $\delta_P(f)=0$ if and only if $A_f(s,t)=0$, and we have the ranks by the table of Subsection~\ref{sec:jetsgeneral}.

(b) The lines $\overline{PP_m}$ are the two joining lines and the line $D=0$. Thus by Proposition~\ref{prop:Kq}(a) the space $K_P$ is the space of the products of $L_{ij}L_{kl}D$ by the forms of degree two in $L_{ij}$ and $L_{kl}$, and $G_P$ is proportional to $L_{ij}^2L_{kl}^2D$. The form $f$ is apolar to $G_P$, and we have the ranks by the same table.

(c) We can suppose that $i=1$ and $j=2$, with the coordinates chosen so that $P_1=(1:0:0)$, $P_2=(0:1:0)$, $P_3=(0:0:1)$, $P_4=(a:b:1)$ and $P_5=(a':b':1)$. Then $F=xyz\,(ax+by+z)(a'x+b'y+z)$. Let $P=(s:t:0)$, $Q=P_3$, $m=tx-sy$, $\xi=bs-at$ and $\eta=b's-a't$. We have $L_{12}=z$, $\det(X,P,P_3)=m$, $\det(X,P,P_4)=m+\xi z$ and $\det(X,P,P_5)=m+\eta z$. Thus
\[
H_P=z\,m^2(m+\xi z)(m+\eta z)=z\,m^4+(\xi+\eta)\,z^2m^3+\xi\eta\,z^3m^2.
\]
On the other hand, with $A=ax+by$ and $A'=a'x+b'y$ we have $F=xy\,\bigl(AA'z+(A+A')z^2+z^3\bigr)$. For a form $g$ of degree $k$ in $x,y$ we have $g\circ m^k=k!\,g(t,-s)$ by (A1), and $A(t,-s)=-\xi$, $A'(t,-s)=-\eta$. Therefore
\[
F\circ H_P=-24\,st\,\xi\eta+12\,st\,(\xi+\eta)^2-12\,st\,\xi\eta=12\,st\,(\xi^2-\xi\eta+\eta^2).
\]
The lines $\overline{P_3P_4}$, $\overline{P_3P_5}$ and $\overline{P_4P_5}$ meet the line $\overline{P_1P_2}$ at the points $(a:b:0)$, $(a':b':0)$ and $(a-a':b-b':0)$. These points are the zeros of $\xi$, $\eta$ and $\xi-\eta$. The forms $\xi$ and $\eta$ are linearly independent, because $P_3$, $P_4$ and $P_5$ are not collinear. So $\xi^2-\xi\eta+\eta^2$ has two distinct zeros, and it does not vanish if $\xi=0$, $\eta=0$ or $\xi=\eta$. Finally, at a crossing $P$ we have $H_P\in K_P$ and $F\circ H_P\ne0$. Thus $\delta_P(F)=1$, and the rank is $13$ by the table of Subsection~\ref{sec:jetsgeneral}.
\end{proof}

We call $A_f$ the {\em residual quadric} of $f$ on the line $\overline{P_iP_j}$. It depends only on the class of $f$ in $W/U$, and it changes by a nonzero constant factor if we change the point $Q$. Indeed, for $Q'=\alpha P_i+\beta P_j+\gamma Q$ we have $\det(X,P,Q')=\gamma\det(X,P,Q)+(\beta s-\alpha t)L_{ij}$. So $H_P$ changes into $\gamma H_P$ plus a form which is a multiple of $G_P$ for $st\ne0$, and $f$ is apolar to $G_P$. In Proposition~\ref{prop:strata}(c) the form $\xi^2-\xi\eta+\eta^2$ is, up to a constant, the Hessian of the binary cubic $\xi\eta(\xi-\eta)$. That is, the two zeros of $A_F$ are the two points of the line which have equianharmonic cross-ratio with the three crossings. For the class $[F]$ we have the following consequence.

\begin{corollary}\label{cor:countF}
Suppose that no three points of $Z$ are collinear, and let $\theta(Z)$ be the number of indices $i$ such that the four lines $\overline{P_iP_j}$, with $j\ne i$, have equianharmonic cross-ratio. Then $\theta(Z)\le2$, and the fourth jets of $V_F$ have rank exactly $13$ at $35-4\,\theta(Z)$ points of $Y$. That is, at $35$, $31$ or $27$ points.
\end{corollary}
\begin{proof}
By Proposition~\ref{prop:strata}(c) the rank is $13$ at the fifteen crossings. By the table of Subsection~\ref{sec:jetsgeneral} it is at most $11$ on the exceptional curves, and it is $14$ outside the exceptional curves and the joining lines. By Proposition~\ref{prop:strata}(a), at the other points of a joining line the rank is $13$ if and only if $A_F$ vanishes. On each joining line $A_F$ has two distinct zeros, different from the crossings. Thus we need to count the zeros of $A_F$ at the points of $Z$.

In the coordinates of the proof of Proposition~\ref{prop:strata}(c) we have $A_F(1,0)=12\,(b^2-bb'+b'^2)$. The lines joining $P_1$ to the other four points are $z$, $y$, $y-bz$ and $y-b'z$, and they have equianharmonic cross-ratio if and only if $b/b'$ is a root of $t^2-t+1$. That is, $P_1$ is a zero of $A_F$ on the line $\overline{P_1P_2}$ if and only if the four lines through $P_1$ have equianharmonic cross-ratio. This condition does not depend on the choice of $P_2$ among the other four points. Therefore each $P_i$ is a zero of $A_F$ on the four joining lines through it, or on none of them. Thus $A_F$ has $4\,\theta(Z)$ zeros at the points of $Z$, and we have $15+10\cdot2-4\,\theta(Z)$ points of rank $13$.

Now we will prove that $\theta(Z)\le2$. The five points lie on a smooth conic $C$, and the projection from $P_i$ identifies $C$ with the pencil of the lines through $P_i$. Thus $\theta(Z)$ is the number of subsets of four points of $Z$ with equianharmonic cross-ratio on $C$. Suppose that there are two of them. They have three common points. Let us take a coordinate of $C$ where these points are $0$, $1$ and $\infty$. Then the other two points of $Z$ are the roots $r,r'$ of $t^2-t+1$. The cross-ratio of $0,\infty,r,r'$ is $r/r'$, a primitive cube root of unity. So it is not a root of $t^2-t+1$. The same holds for the subsets $\{0,1,r,r'\}$ and $\{1,\infty,r,r'\}$, because the changes of coordinate which permute $0$, $1$ and $\infty$ preserve $\{r,r'\}$. Thus $\theta(Z)\le2$.
\end{proof}

The three values occur. Indeed, let us take five points of the conic $xz=y^2$ with the parameters $\infty,0,1,t_4,t_5$, and let $r$ be a root of $t^2-t+1$. We can check that $\theta(Z)=0$ for $(t_4,t_5)=(2,3)$, $\theta(Z)=1$ for $(t_4,t_5)=(r,2)$ and $\theta(Z)=2$ for $(t_4,t_5)=(r,1-r)$.

Let $f_1,f_2\in W$ be two forms whose classes are a basis of $W/U$ (see Theorem~\ref{thm:five}), and let $A_1$ and $A_2$ be their residual quadrics. Suppose that $A_1$ and $A_2$ have no common zero. Then
\[
\psi_{ij}:\overline{P_iP_j}\longrightarrow\Gamma_Z,\qquad P\longmapsto[-A_2(P)\,f_1+A_1(P)\,f_2],
\]
is a morphism of degree two between two projective lines. The class $\psi_{ij}(P)$ is the only class $[f]\in\Gamma_Z$ with $A_f(P)=0$. Thus $\psi_{ij}$ does not depend on the choice of $f_1$ and $f_2$. By Proposition~\ref{prop:strata}(a), at a point $P$ of the line, outside $Z$ and the crossings, the rank is $13$ for the class $\psi_{ij}(P)$ and $14$ for the other classes of $\Gamma_Z$.

\subsection{An explicit arrangement and the proof of Theorem~\ref{thm:A}}\label{sec:explicit}
Now we will give an arrangement of five lines for which we can compute $W$ by hand, and we will use it in the proof of Theorem~\ref{thm:A}. Let $\omega$ be a primitive cube root of unity and let
$$\ell_1=x,\quad \ell_2=z,\quad \ell_3=x+y+z,\quad \ell_4=\omega^2x+y+\omega z,\quad \ell_5=\omega x+y+\omega^2z.$$
The dual points are $P_1=(1:0:0)$, $P_2=(0:0:1)$, $P_3=(1:1:1)$, $P_4=(\omega^2:1:\omega)$ and $P_5=(\omega:1:\omega^2)$. They belong to the smooth conic $xz=y^2$. Thus no three of them are collinear, and
\[
F=xz(x^3+y^3+z^3-3xyz)=x^4z+xz^4+xy^3z-3x^2yz^2.
\]

\begin{theorem}\label{thm:n2}
For this arrangement let $e=x^2yz^2$. Then $e\notin U+\CC F$, and
\[
W=U\oplus\operatorname{span}\{F,e\}.
\]
That is, $\Gamma_Z$ is the line through $[F]$ and $[e]$. In particular, the ideal $(\ell_1^5,\ldots,\ell_5^5,e)$ is Artinian and fails the WLP in degree four. Moreover, at the crossing $P=(1:0:-1)$ of the lines $\overline{P_1P_2}$ and $\overline{P_4P_5}$ no form of $W\setminus U$ is apolar to $K_P$.
\end{theorem}
\begin{proof}
First we prove that $e\in W$. By Remark~\ref{rem:weights}, for three monomials $H,f,g$ of degree five we have $b_H(f,g)=0$ unless $Hfg=(xyz)^5$. Now let $g$ be a monomial. We have $b_{x^4z}(e,g)=b_{xz^4}(e,g)=0$, because $x^4z\,e$ is divisible by $x^6$ and $xz^4e$ is divisible by $z^6$. We have $xy^3z\,e\,g=(xyz)^5$ only for $g=e$, and $b_{xy^3z}(e,e)=0$, because this form is alternating by Lemma~\ref{lem:Phi}(a). We also have $b_e(e,g)=0$, because $b_H(f,g)$ is alternating in its three arguments. Thus $b_F(e,g)=0$ for every $g$, and $e\in\operatorname{rad}(b_F)=W$ by Lemma~\ref{lem:Phi}(d).

Now let $P=(1:0:-1)$. The lines $\overline{P_1P_2}$, $\overline{P_4P_5}$ and $\overline{PP_3}$ have equations $y$, $L=x+y+z$ and $M=x-2y+z$. By Proposition~\ref{prop:strata}(b) the space $K_P$ is spanned by $y^3LM$, $y^2L^2M$ and $yL^3M$. In $y^3LM$ the only monomial of $F$ is $xy^3z$, with coefficient $2$. In $yL^3M$ the monomials of $F$ are $xy^3z$ and $x^2yz^2$, with coefficients $-6$ and $6$. Thus
\[
F\circ(y^3LM)=12,\qquad F\circ(yL^3M)=-108,\qquad e\circ(y^3LM)=0,\qquad e\circ(yL^3M)=24.
\]
The matrix of these four numbers is nonsingular. So $F$ and $e$ define linearly independent functionals on $K_P$. The forms of $U$ are apolar to $K_P\subseteq V$. Thus $F$ and $e$ are linearly independent modulo $U$, and no form of $U\oplus\operatorname{span}\{F,e\}$ outside $U$ is apolar to $K_P$. We have $F\in W$ by Corollary~\ref{cor:valles} and $\dim W=7$ by Theorem~\ref{thm:five}. Therefore $W=U\oplus\operatorname{span}\{F,e\}$. Finally, the ideal contains $x^5$, $z^5$ and $(x+y+z)^5$. Thus it is Artinian, and it fails the WLP in degree four by Lemma~\ref{lem:W}(c).
\end{proof}

We will also need the residual quadrics on one of the joining lines.

\begin{proposition}\label{prop:line45}
For the arrangement of Theorem~\ref{thm:n2}, on the line $\overline{P_4P_5}$ with $Q=P_1$ the residual quadrics of $F$ and $e$ are
\[
A_F=108\,(2\omega+1)\,(s+2t)(2s+t)\qquad\text{and}\qquad A_e=-36\,(2\omega+1)\,(s+t)^2.
\]
They have no common zero. The two zeros of $A_F$ are distinct, and they are different from the points of $Z$ and from the three crossings of this line.
\end{proposition}
\begin{proof}
We have $P=sP_4+tP_5$ and $H_P=L_{45}\det(X,P,P_1)^2\det(X,P,P_2)\det(X,P,P_3)$, and if $c_{ijk}$ is the coefficient of $x^iy^jz^k$ in $H_P$, then
\[
F\circ H_P=24\,(c_{401}+c_{104})+6\,c_{131}-12\,c_{212}\qquad\text{and}\qquad e\circ H_P=4\,c_{212}.
\]
We obtain the two formulas by a direct computation. The lines $\overline{P_1P_2}$, $\overline{P_1P_3}$ and $\overline{P_2P_3}$ have equations $y$, $y-z$ and $x-y$. Thus the three crossings are the points with $(s:t)$ equal to $(1:-1)$, $(\omega^2:1)$ and $(\omega:1)$, and $A_F$ is not zero at them.
\end{proof}

\begin{theorem}\label{thm:fivegeneral}
Let $Z$ be the set of the dual points of five general lines. Then for every $[f]\in\Gamma_Z$ the following hold.
\begin{enumerate}
\item[(a)] The fourth jet map of $V_f$ has rank $11$ on each $E_i$ away from the four directions of the lines $\overline{P_iP_j}$, with $j\ne i$, and rank $10$ at those directions. That is, the fourth osculating space of $\mathcal{X}_f$ has dimension $10$ and $9$, respectively.
\item[(b)] The rank is $14$ outside the exceptional curves and the joining lines, and it is $13$ at the fifteen crossings.
\item[(c)] For each joining line the map $\psi_{ij}$ is a morphism of degree two. At a point $P$ of the line, outside $Z$ and the crossings, the rank is $13$ if $\psi_{ij}(P)=[f]$ and $14$ otherwise.
\end{enumerate}
In particular the rank is exactly $13$ at no more than $35$ points of $Y$, and the equality holds for a general $[f]$ and for $[F]$.
\end{theorem}
\begin{proof}
The ordered arrangements of five lines with no three of them concurrent are parametrized by an irreducible variety. By Theorem~\ref{thm:five} the matrix of the coefficients of $\Phi$ has rank $14$ for all of them. Thus in a neighbourhood of a given arrangement we can choose two forms $f_1,f_2\in W$ whose coefficients are regular functions of the arrangement and whose classes are a basis of $W/U$. Let us consider the following conditions on the arrangement.
\begin{enumerate}
\item[(1)] We have $W\cap\ell_i^2R_3=\CC\,\ell_i^5$ for $i=1,\ldots,5$.
\item[(2)] On each joining line the residual quadrics of $f_1$ and $f_2$ have no common zero, and the residual quadric of $F$ does not vanish at the two points of $Z$ on the line.
\item[(3)] At each crossing $P$ no form of $W\setminus U$ is apolar to $K_P$.
\end{enumerate}
These conditions do not depend on the choice of $f_1$ and $f_2$, and each of them is open. Indeed, (1) is open by the proof of Corollary~\ref{cor:square}. For condition (2) we need that the resultant of the two residual quadrics and the values of $A_F$ at the two points of $Z$ on the line are not zero. For condition (3) we need that $f_1$ and $f_2$ define linearly independent functionals on the forms $L_{ij}^3L_{kl}D$ and $L_{ij}L_{kl}^3D$ of Proposition~\ref{prop:strata}(b). Condition (1) holds on a nonempty open set by Corollary~\ref{cor:square}. For the arrangement of Theorem~\ref{thm:n2}, condition (2) holds on the line $\overline{P_4P_5}$ by Proposition~\ref{prop:line45}, and condition (3) holds at the crossing $(1:0:-1)$. The permutations of the five points act on the ordered arrangements, and $W$ and $F$ do not depend on the order of the lines. With a permutation we can send this line to any other joining line, and this crossing to any other one. Thus for each joining line and for each crossing the corresponding condition holds on a nonempty open set of arrangements, and all these sets have a nonempty intersection. From now on we consider an arrangement for which (1), (2) and (3) hold.

We have (a) by Proposition~\ref{prop:exc}, and (b) by the first row of the table of Subsection~\ref{sec:jetsgeneral} and by Proposition~\ref{prop:strata}(b). By (2) the map $\psi_{ij}$ is a morphism of degree two, and we have (c) by Proposition~\ref{prop:strata}(a).

Now let $[f]\in\Gamma_Z$. By (a), (b) and (c) the points where the rank is exactly $13$ are the fifteen crossings and, on each of the ten joining lines, the zeros of the residual quadric $A_f$ outside $Z$ and the crossings. Thus there are at most $15+10\cdot2=35$ such points. The equality holds if and only if on each joining line $A_f$ has two distinct zeros, different from the points of $Z$ and from the crossings. This is an open condition on $[f]\in\Gamma_Z$. By Lemma~\ref{lem:Fnotin} we have $F\notin U$, and the condition holds for $[F]$ by (2) and by Proposition~\ref{prop:strata}(c). Therefore it holds for a general $[f]$.
\end{proof}

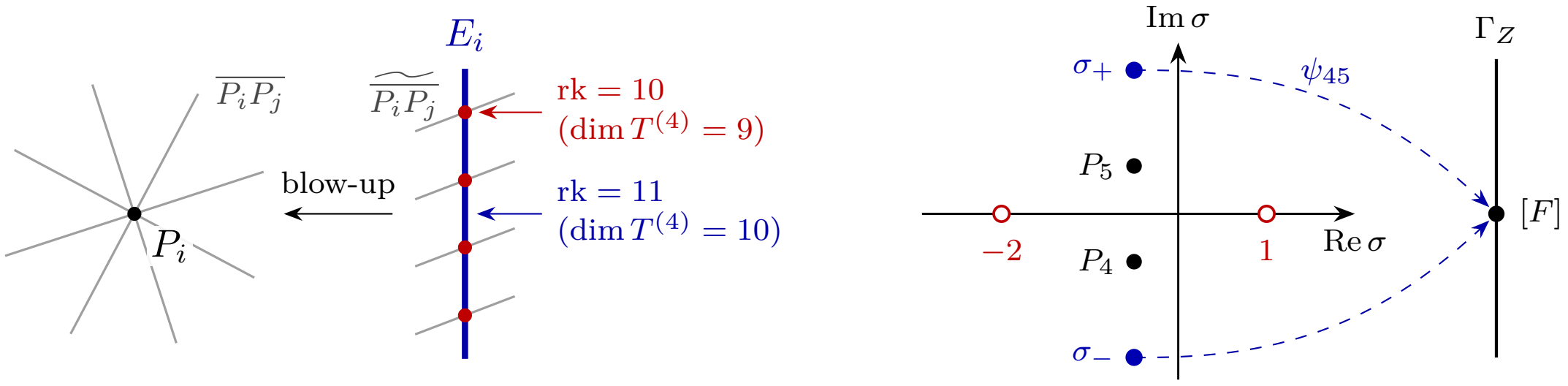
\begin{figure}[htbp]
\centering
\begin{tikzpicture}[>=Stealth, every node/.style={font=\small}]
\begin{scope}[shift={(0,0)}, scale=0.82]
  \foreach \a in {18, 62, 108, 152}{
    \draw[gray!75, line width=0.6pt] (\a:1.5) -- ({\a+180}:1.5);
  }
  \fill (0,0) circle (2.2pt);
  \node[fill=white, fill opacity=0.9, text opacity=1, inner sep=1pt, below right=3pt] at (0,0) {$P_i$};
  \node[gray!55!black, font=\scriptsize] at (1.28, 1.32) {$\overline{P_iP_j}$};

  \draw[<-] (1.65,0) -- (2.85,0) node[midway, above, font=\scriptsize] {blow-up};

  \draw[blue!65!black, line width=1.6pt] (3.65,-1.6) -- (3.65,1.6) node[above] {$E_i$};
  \foreach \y in {-1.12, -0.37, 0.37, 1.12}{
    \draw[gray!75, line width=0.6pt] (3.1,{\y-0.21}) -- (4.2,{\y+0.21});
    \fill[red!75!black] (3.65,\y) circle (2.2pt);
  }
  \node[gray!55!black, font=\scriptsize] at (2.98, 1.30) {$\widetilde{\overline{P_iP_j}}$};

  \draw[red!75!black, thin, ->] (4.5, 1.12) -- (3.8, 1.12);
  \node[red!75!black, right, align=left, font=\scriptsize] at (4.5, 1.12) {$\mathrm{rk}=10$\\($\dim T^{(4)}=9$)};

  \draw[blue!65!black, thin, ->] (4.5, 0.0) -- (3.78, 0.0);
  \node[blue!65!black, right, align=left, font=\scriptsize] at (4.5, 0.0) {$\mathrm{rk}=11$\\($\dim T^{(4)}=10$)};
\end{scope}
\node[font=\footnotesize] at (2.3,-2.25) {(a) Fourth-jet ranks along $E_i$};

\begin{scope}[shift={(9.45,0)}, x=0.8cm, y=0.5cm]
  \draw[->, line width=0.55pt] (-2.9,0) -- (2.0,0) node[below, font=\scriptsize] {$\operatorname{Re}\sigma$};
  \draw[->, line width=0.55pt] (0,-3.0) -- (0,3.1) node[above, font=\scriptsize] {$\operatorname{Im}\sigma$};
  \foreach \t/\lbl in {-2/-2, 1/1}{
    \draw[red!75!black, fill=white, line width=0.7pt] (\t,0) circle (2pt);
    \node[red!75!black, below=3pt, font=\scriptsize] at (\t,0) {$\lbl$};
  }
  \fill (-0.5,-0.866) circle (2pt) node[left=1pt, font=\scriptsize] {$P_4$};
  \fill (-0.5,0.866) circle (2pt) node[left=1pt, font=\scriptsize] {$P_5$};
  \coordinate (Tp) at (-0.5,2.598);
  \coordinate (Tm) at (-0.5,-2.598);
  \fill[blue!70!black] (Tp) circle (2.2pt) node[left=1pt, font=\scriptsize] {$\sigma_+$};
  \fill[blue!70!black] (Tm) circle (2.2pt) node[left=1pt, font=\scriptsize] {$\sigma_-$};
  \draw[line width=0.8pt] (3.6,-2.6) -- (3.6,2.8) node[above, font=\scriptsize] {$\Gamma_Z$};
  \fill (3.6,0) circle (2.1pt) node[right=2pt, font=\scriptsize] {$[F]$};
  \draw[->, dashed, blue!65!black] (Tp) to[bend left=22] node[midway, above, font=\scriptsize] {$\psi_{45}$} (3.52,0.12);
  \draw[->, dashed, blue!65!black] (Tm) to[bend right=22] (3.52,-0.12);
\end{scope}
\node[font=\footnotesize] at (9.9,-2.25) {(b) Fibre of $\psi_{45}$ over $[F]$};
\end{tikzpicture}
\caption{(a) The ranks of the fourth jets on $E_i$ for five general lines. (b) The fibre of $\psi_{45}$ over $[F]$ in Example~\ref{ex:fibre}.}
\label{fig:fibre}
\end{figure}

The ranks of Theorem~\ref{thm:fivegeneral}(a) on an exceptional curve are shown in Figure~\ref{fig:fibre}(a).

\begin{example}\label{ex:fibre}
Let us take a look at the line $\overline{P_4P_5}$ of the arrangement of Theorem~\ref{thm:n2}, with $\omega=e^{2\pi i/3}$. Its points are $(\sigma:1:-\sigma-1)$, and the points $P_4$ and $P_5$ are $\sigma=\omega^2$ and $\sigma=\omega$. For $P=sP_4+tP_5$ we have $\sigma=(s\omega^2+t\omega)/(s+t)$. The three crossings of this line are $\sigma=-2$, $\sigma=1$ and the point at infinity. By Proposition~\ref{prop:line45} the fibre of $\psi_{45}$ over $[F]$ consists of the two points $\sigma_\pm=(-1\pm3i\sqrt3)/2$. They are the zeros of $\sigma^2+\sigma+7$, that is, of the form of Proposition~\ref{prop:strata}(c) with $\xi=\sigma+2$ and $\eta=3$. By Proposition~\ref{prop:strata}(a) at these two points the fourth jets of $V_F$ have rank $13$ (see Figure~\ref{fig:fibre}(b)).
\end{example}

\begin{remark}\label{rem:rank12}
The arrangement of Theorem~\ref{thm:n2} does not satisfy all the conditions of the proof of Theorem~\ref{thm:fivegeneral}. Indeed, we have $e\in W\cap x^2R_3$. Thus (1) does not hold for the line $x$. Moreover, let $P=(\omega:1:\omega)$ be the crossing of the lines $\overline{P_1P_4}$ and $\overline{P_2P_5}$, whose equations are $z-\omega y$ and $x-\omega y$. The line $\overline{PP_3}$ has equation $x-z$. The exchange of $x$ and $z$ preserves $F$ and $e$, exchanges the two joining lines and changes the sign of $x-z$. Thus it exchanges the forms $L_{14}^3L_{25}D$ and $L_{14}L_{25}^3D$ of Proposition~\ref{prop:strata}(b), up to the sign, and each of $F$ and $e$ takes opposite values on them. So there is a class of $\Gamma_Z$ which is apolar to $K_P$, and for it the rank at $P$ is $12$. For $h=(z-\omega y)^3(x-\omega y)(x-z)$, which is proportional to $L_{14}^3L_{25}D$, we have $F\circ h=36(\omega-1)$ and $e\circ h=-12\omega$, and $(1-\omega)^2=-3\omega$. Thus it is the class of $(1-\omega)F+9e$. Moreover, on the conic $xz=y^2$ the five points have the parameters $0$, $\infty$, $1$, $\omega$ and $\omega^2$. So $\theta(Z)=2$, and by Corollary~\ref{cor:countF} for the class $[F]$ the rank is $13$ at $27$ points.
\end{remark}

\section{Points on a smooth conic}\label{sec:conic}

In this section, we study arrangements whose dual points lie on a smooth conic. We construct an explicit element of $W\setminus(U+\mathbb C F)$, determine the dimension of $W$ for general configurations in several degrees, and give bounds valid in every odd degree.

Let $d=2n+1\geq 5$. Since all smooth conics are projectively equivalent, we can assume that the conic $C$ in the dual plane is parametrized by $t\longmapsto (1:t:t^2)$. After a suitable choice of the parameter, none of the points of the configuration is the point at infinity. Thus the corresponding arrangement is defined by
\[
F=\prod_{i=1}^d\ell_i,
\qquad
\ell_i=\ell_{t_i}=x+t_i y+t_i^2z,
\]
where $t_1,\ldots,t_d\in\mathbb C$ are pairwise distinct. Since a line meets a smooth conic in at most two distinct points, the arrangement has no triple points. The cyclic arrangement of Theorem~\ref{thm:INT}(ii) is of this type, and for it we have $\dim W-d=n$. The arrangement of Theorem~\ref{thm:n2} is also of this type, up to a change of coordinates. For general points of $C$, in \cite[Proposition~5.13]{INT} the authors proved that $\epsilon_d\le\dim W-d\le n$, where $\epsilon_d=1$ if $n$ is odd and $\epsilon_d=2$ if $n$ is even. These bounds do not determine the value for general points of $C$ when $d\ge7$ is odd.

\subsection{An explicit class on a smooth conic}

We first construct an explicit element of $W\setminus(U+\mathbb C F)$. Let $\pi(t)$ be the monic polynomial whose roots are the parameters $t_1,\ldots,t_d$ of the dual points of the arrangement, i.e., $\pi(t)=\prod_{i=1}^d(t-t_i)$. Let $\delta_i=\pi'(t_i)$, and let us consider the form
\begin{equation}
\label{eq:conic-extra-form}
E=z^d-d\,z\sum_{i=1}^d\frac{\ell_i^{d-1}}{\delta_i^2}.
\end{equation}

\begin{theorem}\label{thm:E}
Let $d=2n+1\ge5$ and let $t_1,\ldots,t_d$ be distinct. Then $E\in W\setminus(U+\CC F)$. In particular, for every arrangement of $d$ lines whose dual points lie on a smooth conic we have
\[
\dim W-d\geq
\begin{cases}
2,&\text{if }n\text{ is even},\\
3,&\text{if }n\text{ is odd}.
\end{cases}
\]
\end{theorem}
\begin{proof}
First we will prove that $E\in W$. Write $p(t)=(1,t,t^2)$, so that $p(t_i)$ is the coefficient vector of $\ell_i$ and represents the dual point $P_i$. Let $s,t\in\mathbb C$ and let $P=(u:v:w)$ be a general point of $\mathbb P^2$. We set
\[
h(s,t)=w-v(s+t)+ust,
\qquad
q(t)=h(t,t)=ut^2-2vt+w,
\qquad
H(t)=\prod_{j=1}^d h(t_j,t).
\]
We can assume that $u\ne0$ and that $q$ has two distinct roots $\alpha,\beta$, different from the $t_i$, because $P$ is general. We have $\det(p(s),p(t),P)=(t-s)h(s,t)$.

Let $G_z=\partial G_P/\partial z$. At the point $P_i$ only the derivative of the factor $\det(X,P,P_i)$ of $G_P$ contributes, and this derivative is $ut_i-v=q'(t_i)/2$. The product of the other factors is $\delta_iH(t_i)/q(t_i)$. Consequently,
\[
G_z(P_i)=\delta_i\,\frac{q'(t_i)}{2q(t_i)}\,H(t_i).
\]
At the point $(0,0,1)$ the factor $\det(X,P,P_j)$ of $G_P$ is $ut_j-v$. Let $A=\prod_{j=1}^d(ut_j-v)$. Then by (A1) and (A2) we have
\[
z^d\circ G_P=d!\,A,\qquad(z\,\ell_i^{d-1})\circ G_P=(d-1)!\,G_z(P_i).
\]
Thus
\[
\frac{E\circ G_P}{d!}=A-\frac12\sum_{i=1}^d\frac{q'(t_i)}{q(t_i)}\,\frac{H(t_i)}{\delta_i}.
\]
The polynomial $H$ has degree at most $d$, and the coefficient of $t^d$ is $A$. The polynomial $\pi$ is monic of degree $d$, with simple roots. So we have
\[
\frac{H(t)}{\pi(t)}=A+\sum_{i=1}^d\frac{H(t_i)}{\delta_i\,(t-t_i)}.
\]
We have $h(t_j,\alpha)=(v-u\alpha)(\alpha-t_j)$, and therefore $H(\alpha)/\pi(\alpha)=(v-u\alpha)^d$. Similarly, $H(\beta)/\pi(\beta)=(v-u\beta)^d$. We have $\alpha+\beta=2v/u$, that is, $v-u\alpha=-(v-u\beta)$, and $d$ is odd. So the sum of these two values is zero. On the other hand, by $q(t)=u(t-\alpha)(t-\beta)$ we have
\[
\frac1{t_i-\alpha}+\frac1{t_i-\beta}=\frac{q'(t_i)}{q(t_i)}.
\]
We evaluate $H/\pi$ at $\alpha$ and at $\beta$ and add the two values. Then
\[
0=2A-\sum_{i=1}^d\frac{q'(t_i)}{q(t_i)}\,\frac{H(t_i)}{\delta_i},
\]
that is, $E\circ G_P=0$. This is a polynomial identity in $P$. Thus it holds for every $P$, and $E\in W$.

Now we will prove that $E\notin U+\CC F$. Let $\sigma_i=\pi''(t_i)/(2\pi'(t_i))$. At $t_i$ we have $\pi(t)=\delta_i(t-t_i)(1+\sigma_i(t-t_i)+O((t-t_i)^2))$. Thus for every polynomial $\rho(t)$ the residue of the differential $\rho(t)\,dt/\pi(t)^2$ at $t_i$ is $(\rho'(t_i)-2\sigma_i\rho(t_i))/\delta_i^2$. If $\rho$ has degree $2d-1$, then the residue at infinity is minus the leading coefficient of $\rho$. Let us set $x=ab$, $y=-(a+b)$ and $z=1$, and let $a_i=a-t_i$ and $b_i=b-t_i$. Then $\ell_i=a_ib_i$. For $\rho(t)=(a-t)^{d-1}(b-t)^d$ the leading coefficient is $-1$, and by the residue theorem on $\PP^1$ we obtain
\[
\sum_{i=1}^d\frac{(d-1)\,a_i^{d-2}b_i^d+d\,(a_ib_i)^{d-1}+2\sigma_i\,a_i^{d-1}b_i^d}{\delta_i^2}=1.
\]
Thus
\[
E(ab,-a-b,1)=1-d\sum_{i=1}^d\frac{(a_ib_i)^{d-1}}{\delta_i^2}=2\sum_{i=1}^d\frac{a_i^{d-2}b_i^d}{\delta_i^2}\bigl(n+\sigma_ia_i\bigr).
\]
Assume that $E=c_0F+\sum_ic_i\ell_i^d$. At $a=t_k$ the forms $F$ and $\ell_k$ vanish, and we have
\[
\sum_{i\ne k}c_i(t_k-t_i)^d(b-t_i)^d=2\sum_{i\ne k}\frac{(t_k-t_i)^{d-2}}{\delta_i^2}\bigl(n+\sigma_i(t_k-t_i)\bigr)(b-t_i)^d.
\]
The $d-1$ polynomials $(b-t_i)^d$, with $i\ne k$, are linearly independent. Thus for every $i$ and every $k\ne i$ we have
\[
c_i\delta_i^2(t_k-t_i)^2-2\sigma_i(t_k-t_i)-2n=0.
\]
For a fixed $i$ this is a nonzero polynomial of degree at most two in $t_k-t_i$ with $d-1\ge4$ distinct roots, which is a contradiction.

Finally, every arrangement with dual points on a smooth conic is projectively equivalent to one of the arrangements above. We have $F\notin U$ by Lemma~\ref{lem:Fnotin}, thus $\dim W\ge d+2$, and $\dim W-d\equiv n\pmod2$ by Theorem~\ref{thm:parity}. So $\dim W-d\ge3$ if $n$ is odd.
\end{proof}

\begin{remark}\label{rem:Eparity}
For $n$ even, the lower bound of
Theorem~\ref{thm:E} already follows from Theorem~\ref{thm:parity}(i); the new information is the explicit form $E$. For $n$ odd, $\Gamma_Z$ is a point for the general arrangement by Theorem~\ref{thm:INT}(i), and it has dimension at least two for every arrangement of $d\ge5$ distinct lines whose dual points lie on a smooth conic.
\end{remark}

For five lines we have the following consequence.

\begin{corollary}\label{cor:fiveE}
Let $d=5$ and suppose that no three of the lines are concurrent. Then the dual points lie on a smooth conic, and in the coordinates above we have
\[
W=U\oplus\operatorname{span}\{F,E\}.
\]
That is, $\Gamma_Z$ is the line through $[F]$ and $[E]$.
\end{corollary}
\begin{proof}
Five points of the plane, no three of them collinear, lie on a smooth conic. We have $\dim W=7$ by Theorem~\ref{thm:five}, and $E\in W\setminus(U+\CC F)$ by Theorem~\ref{thm:E}.
\end{proof}

\begin{example}\label{ex:E5}
Let us take the five cyclic lines $\ell_t=x+ty+t^2z$, with $t^5=1$, as in Example~\ref{ex:cyclic5}. We have $\pi(t)=t^5-1$ and $\delta_i^2=25\,t_i^3$. As in Example~\ref{ex:cyclic5}, we obtain
\[
\sum_{t^5=1}\frac{\ell_t^4}{25\,t^3}=\frac15\,(4xy^3+12x^2yz+z^4)\qquad\text{and}\qquad E=-4\,(xy^3z+3x^2yz^2).
\]
By Example~\ref{ex:cyclic5} we have $[F]=[xy^3z+x^2yz^2]$. Thus $[F]$ and $[E]$ are two distinct points of the line $\Gamma_Z$, as in Corollary~\ref{cor:fiveE}.
\end{example}

\subsection{The dimension for general points of the conic}
For $d=5$ and $d=7$, Theorems~\ref{thm:E} and~\ref{thm:INT}(ii), together with semicontinuity, give $\dim W-d=n$ for general points of $C$. With computer calculations we obtain the following result.

\begin{proposition}\label{thm:conic}
Let $5\le d\le61$ be odd. If the dual points are $d$ general points of a smooth conic, then
\[
\dim W-d=
\begin{cases}
2,&\text{if }n\text{ is even},\\
3,&\text{if }n\text{ is odd}.
\end{cases}
\]
\end{proposition}

\begin{proof}
The lower bounds follow from Theorem~\ref{thm:E}. Let $M_F$ denote the coefficient matrix of $F(X\times P)$ in the monomial bases.
By upper semicontinuity of $\dim W=N_d-\operatorname{rank}M_F$, and irreducibility of the configuration space, it suffices to exhibit, for each $d$, a configuration attaining the lower bound. Take the $d$ parameters
\[
0,1,\ldots,d-2,d+2.
\]
Let us order the monomials as in the proof of Theorem~\ref{thm:five}. For an integer $c\ge1$ let $T$ be the $N_d\times c$ matrix with entries $T_{sj}=\binom sj$, with $0\le s<N_d$ and $0\le j<c$, and let
\[
\Delta_c=\det\bigl(M_F+TT^t\bigr)\bmod 1009.
\]
The matrix $TT^t$ has rank at most $c$. Thus if $\Delta_c\ne0$, then the rank of $M_F$ modulo $1009$ is at least $N_d-c$. With $c=d+2$ if $n$ is even and $c=d+3$ if $n$ is odd, the values of $\Delta_c$ are the following, and they are all nonzero.
\begin{center}
\begin{tabular}{c|cccccccccc}
\toprule
$d$&5&7&9&11&13&15&17&19&21&23\\
$\Delta_c$&315&589&919&696&949&74&323&241&556&974\\ \midrule
$d$&25&27&29&31&33&35&37&39&41&43\\
$\Delta_c$&1&654&670&56&572&232&630&134&909&555\\ \midrule
$d$&45&47&49&51&53&55&57&59&61&\\
$\Delta_c$&343&50&209&469&631&572&692&1006&261&\\
\bottomrule
\end{tabular}
\end{center}
Since reduction modulo a prime cannot increase the rank
of an integer matrix, we have $\operatorname{rank}M_F\ge N_d-c$ over $\mathbb Q$.
    Together with the lower bounds on $\dim W$, we have the required equalities for the chosen configurations. The result for general configurations follows by semicontinuity.
\end{proof}

Now we will give bounds valid in every odd degree.

\begin{theorem}\label{thm:upper}
Let $d=2n+1\ge5$. If the dual points are $d$ general points of a smooth conic, then
\[
\dim W-d\in
\begin{cases}
\{2,4\},&\text{if }n\text{ is even},\\
\{3,5\},&\text{if }n\text{ is odd}.
\end{cases}
\]
\end{theorem}

\begin{proof}
By Theorem~\ref{thm:parity} we have $\dim W-d\equiv n\pmod2$, and by Theorem~\ref{thm:E} we have the lower bounds. Thus we need to prove that $\dim W-d\le5$ for general points of $C$. The rank of the coefficient matrix of $\Phi$ is lower semicontinuous, and the configurations of $d$ points of $C$ are parametrized by an irreducible variety. So we only need one configuration on $C$ with $\dim W-d\le5$. For $d\le11$ we take the cyclic arrangement, for which $\dim W-d=n\le5$ by Theorem~\ref{thm:INT}(ii). For the other degrees see Proposition~\ref{prop:upper} and, for $d=15$, Remark~\ref{rem:d15} (see also Proposition~\ref{thm:conic}).
\end{proof}

\begin{example}\label{ex:families}
For $d=9$ the space $\Gamma_Z$ is a line for a general arrangement and for nine general points of a smooth conic, and it has dimension three for the cyclic arrangement. For $d=11$ it is a point for a general arrangement and a plane for eleven general points of a smooth conic. For the cyclic arrangement it has dimension four (see Theorem~\ref{thm:INT} and Proposition~\ref{thm:conic}).
\end{example}

\FloatBarrier

\section{The intersection lattice and the logarithmic bundle}\label{sec:special}
In this section we study how $\dim\Gamma_Z$ depends on the intersection lattice and on the logarithmic bundle of the arrangement. First we give a lower bound for $\dim W$ when $k$ of the lines are concurrent, and for seven lines with at least four concurrent lines we prove that $\Gamma_Z$ contains a plane. Then we determine $\dim W$ for the general pencil of $d-1$ lines with a transversal, and we prove the first part of Theorem~\ref{thm:C}. Finally we study the relation between $W$ and the logarithmic bundle of the arrangement, and we prove the second part of Theorem~\ref{thm:C}.

\subsection{Concurrent lines}\label{sec:comp}
Let $3\le k\le d-2$ and $s=d-k$. We assume that $k$ of the lines pass through $O=(0:0:1)$ and that the other $s$ lines do not pass through $O$. Thus
\[
F=B_k(x,y)\prod_{\nu=1}^s\bigl(z+L_\nu(x,y)\bigr),
\]
where $B_k$ is a binary form with $k$ distinct linear factors and $L_1,\ldots,L_s$ are distinct linear forms in $x,y$, one of which can be zero. Let $h=\lfloor(k-1)/2\rfloor$ and
\[
\kappa(d,k)=\Bigl\lfloor\frac{(k-1)^2}4\Bigr\rfloor-\binom s2+\tau,
\]
where $\tau=1$ if $h<s$ and $\tau=0$ otherwise.

\begin{proposition}\label{prop:concurrent}
For every arrangement as above we have $\dim W-d\ge\kappa(d,k)$.
\end{proposition}
\begin{proof}
For $0\le j\le d$ let $\mathcal A_j\subset R_d$ be the space of the forms of degree at most $j$ in $z$. We have $\dim\mathcal A_j=(j+1)(d+1)-\binom{j+1}2$. Let $P=(u,v,w)$, so that $X\times P=(yw-zv,zu-xw,xv-yu)$. In each one of the $k$ linear factors of $B_k(X\times P)$ every monomial contains exactly one of the variables $z,w$. Thus every monomial of $F(X\times P)$ has degree at least $k$ in $z$ and $w$ together (see also Remark~\ref{rem:weights}), and for the alternating form $b_F$ of Definition~\ref{sec2:alternating-definition} we have
\[
b_F(f,g)=0\qquad\text{for }f\in\mathcal A_h\text{ and }g\in\mathcal A_{k-h-1}.
\]
The powers $(z+L_\nu)^d$ are in $W$. So the map $f\mapsto b_F(f,-)$ sends $\mathcal A_h$ into the annihilator of $\mathcal A_{k-h-1}+\spn\{(z+L_\nu)^d\}$. These $s$ powers are linearly independent modulo $\mathcal A_{k-h-1}$, and also modulo $\mathcal A_h$. Indeed, for $0\le j<s$ the coefficient of $z^{d-j}$ in $(z+L_\nu)^d$ is $\binom djL_\nu^j$, we have $d-j\ge k+1$, and at a point where the values of the forms $L_\nu$ are distinct these coefficients give a Vandermonde matrix. Therefore
\[
\dim(W\cap\mathcal A_h)\ge\dim\mathcal A_h+\dim\mathcal A_{k-h-1}+s-N_d=(h+1)(d+1)-\binom{h+1}2-\binom{s+h+2}2+s.
\]
With the $s$ powers we obtain $\dim W-d\ge h(k-1-h)-\binom s2$, and $h(k-1-h)=\lfloor(k-1)^2/4\rfloor$.

If $s>k$ then $\kappa(d,k)\le0$. Let $h<s\le k$. Then $F$ is not in $\mathcal A_h+\spn\{(z+L_\nu)^d\}$. Indeed, assume that $F=g+\sum_\nu c_\nu(z+L_\nu)^d$ with $g\in\mathcal A_h$. The form $F$ has degree $s\le k$ in $z$, thus the coefficients of $z^{d-j}$, with $0\le j<s$, give $c_\nu=0$ for every $\nu$. So $F=g$, which is impossible because $h<s$. We have $F\in W$ by Corollary~\ref{cor:valles}. Therefore in this case we have one more dimension.
\end{proof}

For $(d,k)=(7,4)$ we have $\kappa(7,4)=0$, but the following result holds.

\begin{theorem}\label{thm:n3general}
Let us consider seven distinct lines, not all concurrent, such that at least four of them pass through a point $O$. Then $\dim W\ge10$, that is, $\Gamma_Z$ contains a plane.
\end{theorem}
\begin{proof}
Let us fix the point $O$ and four of the lines through $O$. The other three lines are parametrized by an irreducible variety, and $\dim W\ge10$ is a closed condition on them, because it means that $\rk\Phi\le26$. Thus it is enough to prove the inequality when the other three lines do not pass through $O$ and are not concurrent. In this case the equations $m_1,m_2,m_3$ of these three lines are a basis of $R_1$, and we can multiply them by constants so that they have the same value at a representative of $O$. In the coordinates $z=m_1$, $x=m_2-m_1$ and $y=m_3-m_1$ we have $O=(0:0:1)$, and the three lines are $z$, $x+z$ and $y+z$. Thus $F=B_4(x,y)\,z(x+z)(y+z)$ for a binary quartic $B_4$ with distinct factors. As in the proof of Proposition~\ref{prop:concurrent}, with $h=1$, we have $b_F(f,g)=0$ for $f\in\mathcal A_1$ and $g\in\mathcal A_2$. So in the coefficient matrix of $F(X\times P)$ the rows of the $15$ monomials of degree at most one in $z$ have nonzero entries only in the columns of the $15$ monomials of degree at least three in $w$.

Now we will prove that the rank of this block of size $15$ is at most $10$. We can take $w=1$, because the entries of each row are the coefficients of a form of fixed degree in $u,v,w$. Let $B(x,y)=B_4(y,-x)$, $l=xv-yu$ and
\[
C=l\,(l+y)(l-x)=\sum_{j=0}^3C_j\,x^{3-j}y^j,\qquad C_j\in\CC[u,v].
\]
The form $l$ does not change if we replace $(x,y)$ by $(x-zu,y-zv)$. Thus
\[
F(X\times P)=(BC)(x-zu,y-zv)\equiv BC-z\,(u\partial_x+v\partial_y)(BC)\pmod{z^2}.
\]

Let $\theta$ be the linear map which sends a vector $(a,b,c)\in\CC^{12}$ to the polynomial $\sum_j(a_j+ub_j+vc_j)C_j$. Each one of the $15$ rows is $\theta(a,b,c)$ for some vector $(a,b,c)$. For the rows of degree zero in $z$ we have $b=c=0$. For the row of $x^{6-r}y^rz$ we have $a=0$, and $b_j$ and $c_j$ are the coefficients of $x^{6-r}y^r$ in $-\partial_x(Bx^{3-j}y^j)$ and in $-\partial_y(Bx^{3-j}y^j)$, respectively. Let $\beta_j$ and $\gamma_j$ be the coefficients of $x^{3-j}y^j$ in $B_y$ and in $B_x$, respectively. Then $\sum_j(b_j\beta_j-c_j\gamma_j)$ is the coefficient of $x^{6-r}y^r$ in $-\partial_x(BB_y)+\partial_y(BB_x)=0$. Thus the $15$ vectors lie in the hyperplane $\sum_j(b_j\beta_j-c_j\gamma_j)=0$ of $\CC^{12}$. On the other hand, expanding $C$ we obtain
\[
(3u-1)\,C_0+(v-u)\,C_1+(u-v)\,C_2+(3v-1)\,C_3=0.
\]
That is, the vector with $a=(-1,0,0,-1)$, $b=(3,-1,1,0)$ and $c=(0,1,-1,3)$ is in the kernel of $\theta$. This vector lies in the hyperplane. Indeed, if $B=\sum_iq_ix^{4-i}y^i$, then $\beta_j=(j+1)q_{j+1}$ and $\gamma_j=(4-j)q_j$, and both sums are equal to $3q_1-2q_2+3q_3$. Therefore the image by $\theta$ of the hyperplane has dimension at most $11-1=10$. So the $15$ rows span a space of dimension at most $10$ for every $B_4$, and $\dim(W\cap\mathcal A_1)\ge5$. As in the proof of Proposition~\ref{prop:concurrent}, the three powers of the lines $z$, $x+z$, $y+z$ and the form $F$ are linearly independent modulo $\mathcal A_1$. Therefore $\dim W\ge9$, and $\dim W\ge10$ by Theorem~\ref{thm:parity}.
\end{proof}

\begin{remark}\label{rem:n3}
The equality $\dim W=10$ holds for a general arrangement of seven lines with four of them through a point. In order to prove it we only need one arrangement of this kind with $\rk\Phi\ge26$, because the rank is lower semicontinuous and these arrangements are parametrized by an irreducible variety. Let us consider
\[
F=xyz(x^2-y^2)(z^2-x^2),
\]
where the lines $x$, $y$, $x+y$ and $x-y$ pass through $(0:0:1)$. Let $M$ be the coefficient matrix of $\Phi$, with the order of the monomials of the proof of Theorem~\ref{thm:five}. In every monomial of $F$ the three exponents are odd. Thus by Remark~\ref{rem:weights} an entry of $M$ can be nonzero only if the exponents of the monomial of the row and of the monomial of the column have the same parities. That is, $M$ splits in four blocks, which correspond to the parities $(1,0,0)$, $(0,1,0)$, $(0,0,1)$ and $(1,1,1)$ of the exponents of $(x,y,z)$. In the following table, for three of them we give sets of positions $I$ and $J$ such that the submatrix $M_{I,I}$ is zero.
\[
\begin{array}{c|c|c|c}
\text{parities}& I & J & M_{I,J}\\ \hline
(1,0,0)&2,20,33&29,16,7&\operatorname{diag}(1,3,-3)\\[2pt]
(0,1,0)&1,34,15,17&30,6,8,19&\left(\begin{smallmatrix}-1&0&0&0\\0&1&0&0\\0&0&-5&3\\0&10&6&6\end{smallmatrix}\right)\\[2pt]
(1,1,1)&4,11&22,13&\operatorname{diag}(-4,-8)
\end{array}
\]
The matrix $M$ is alternating, thus the principal minor with rows and columns in $I\cup J$ is $(\det M_{I,J})^2$, and the three determinants are $-9$, $48$ and $32$. The exchange of $y$ and $z$ preserves $F$, and it exchanges the blocks of $(0,1,0)$ and of $(0,0,1)$. Therefore $\rk M\ge6+8+8+4=26$.
\end{remark}

\begin{remark}\label{rem:concgeneric}
By Theorem~\ref{thm:parity} the number $\dim W-d$ is at least one and it has the parity of $n$. Let $\kappa'(d,k)$ be the smallest integer greater than or equal to $\max(1,\kappa(d,k))$ with the parity of $n$. By Proposition~\ref{prop:concurrent} we have $\dim W-d\ge\kappa'(d,k)$ for every arrangement with $k$ lines through a point. For which pairs $(d,k)$ does the equality hold for a general arrangement of this kind? With computer calculations we obtained the equality for $5\le d\le17$ and $3\le k\le d-2$, except for $(d,k)=(7,4)$, where the value is $3$ (see Theorem~\ref{thm:n3general} and Remark~\ref{rem:n3}). For the lines $x+i^3y$, with $1\le i\le k$, and $x+(j^2+1)y+(j^3+2)z$, with $1\le j\le d-k$, the rank of the coefficient matrix modulo $1009$ gives the stated values in all these cases, and a rank modulo a prime is a lower bound for the rank over $\QQ$.
\end{remark}

\begin{example}\label{ex:kappa7}
For $d=7$ and $k=3,4,5$ we have $\kappa(7,k)=-4,0,3$ and $\kappa'(7,k)=1,1,3$. For a general arrangement with $k$ lines through a point the values of $\dim W-d$ are $1$, $3$ and $3$, respectively. That is, $\Gamma_Z$ is a point for $k=3$ and a plane for $k=4$ and $k=5$, and only for $k=4$ the bound $\kappa'(7,k)$ is not attained.
\end{example}

\begin{remark}\label{rem:pencils}
In the cases $3\le k\le d-2$, which include Theorem~\ref{thm:n3general}, an example with five lines and two triple points is given in \cite[Example~5.11]{INT}. Now let $k=d-1$. In this case the arrangement is a pencil of $d-1$ lines with a transversal, that is, $d-1$ lines through a point and a line which does not contain it. In \cite[Theorem~5.1]{INT} the authors described $W$ and proved that $\dim W-d\ge n(n-1)$. In \cite[Theorem~5.2]{INT} they proved that $\dim W-d=1+\binom{d-3}2$ for the cyclic pencil $F=z(x^{d-1}-y^{d-1})$. By \cite[Theorem~5.3]{INT}, for four concurrent lines with equianharmonic cross-ratio and a transversal we have $\dim W=9$.
\end{remark}

\subsection{Pencils with a transversal}\label{sec:pencils}
Let $F=zG(x,y)$, where $G$ is a binary form of degree $d-1=2n$ with distinct linear factors. All these arrangements have the same intersection lattice: they have one point of multiplicity $2n$ and $2n$ double points, on the line $z=0$. Let $\operatorname{AR}(F)$ be the graded module of the triples $(A,B,C)\in R^3$ with $AF_x+BF_y+CF_z=0$. We recall that the arrangement is free if this module is free, and in this case the degrees of its two generators are the exponents of the arrangement. By \cite[Theorem~5.1]{INT} and Theorem~\ref{thm:parity} we have the inequality below (see Remark~\ref{rem:pencils}). We include a proof, because we will use the same blocks for the equality.

\begin{proposition}\label{prop:nearpencil}
Let $d=2n+1\ge5$ and $F=zG(x,y)$, where $G$ is a binary form of degree $2n$ with distinct linear factors. Let $p_n=0$ if $n$ is even and $p_n=1$ if $n$ is odd. Then the arrangement is free with exponents $(1,2n-1)$ and
\[
\dim W-d\ge n(n-1)+p_n.
\]
Moreover, the equality holds for general $G$.
\end{proposition}
\begin{proof}
Let $(A,B,C)\in\operatorname{AR}(F)$. We have $z(AG_x+BG_y)+CG=0$, thus $C=zC'$, and by the Euler identity
\[
(2nA+xC')\,G_x+(2nB+yC')\,G_y=0.
\]
The form $G$ has distinct factors, thus $G_x$ and $G_y$ have no common factor, and $(2nA+xC',2nB+yC')$ is a multiple of $(G_y,-G_x)$. Therefore $(x,y,-2nz)$ and $(G_y,-G_x,0)$ are free generators of $\operatorname{AR}(F)$.

Now we will compute the rank of the coefficient matrix $M$ of $F(X\times P)$ in the monomials of $X$ and of $P=(u,v,w)$. We have
\[
F(X\times P)=(xv-yu)\,G(yw-zv,zu-xw),
\]
and in each monomial the degree in $z$ plus the degree in $w$ is $2n$ (see Remark~\ref{rem:weights}). For $0\le s\le2n$ let $B_s$ be the block of $M$ with the rows of the monomials of degree $s$ in $z$ and the columns of the monomials of degree $2n-s$ in $w$. It has $2n+2-s$ rows and $s+2$ columns. We number the rows by the exponent $i$ of $x$ and the columns by the exponent $j$ of $u$, with $0\le i\le2n+1-s$ and $0\le j\le s+1$. The entries of $M$ outside these blocks are zero. The matrix $M$ is alternating, thus $B_{2n-s}=-B_s^t$, and the square block $B_n$, of size $n+2$, is alternating. Therefore
\[
\rk M=2\sum_{s=0}^{n-1}\rk B_s+\rk B_n\le2\sum_{s=0}^{n-1}(s+2)+n+2-p_n=n^2+4n+2-p_n,
\]
and we have the inequality, because $N_d-d-(n^2+4n+2-p_n)=n(n-1)+p_n$.

The rank is lower semicontinuous, and the forms with distinct factors are a dense open subset of the space of the binary forms of degree $2n$. Thus for the equality we only need, for each $0\le s\le n$, one binary form $G$ for which $B_s$ has rank $s+2$, or rank $n+1$ if $s=n$ is odd. Indeed, for each $s$ this is an open condition on $G$, and finitely many nonempty open subsets of an irreducible variety have a common point. We take $G=x^\alpha y^\beta$ with $\alpha+\beta=2n$ and $\alpha,\beta\ge s$. In the column of $u^jv^{s+1-j}w^{2n-s}$, with $0\le j\le s+1$, the only entry which can be nonzero is in the row of $x^{\beta+1-j}y^{\alpha-s+j}z^s$, that is, in the row $i=\beta+1-j$, and up to the sign it is
\[
c_j=\binom{\alpha}{s-j}\binom{\beta}{j}-\binom{\alpha}{s-j+1}\binom{\beta}{j-1},
\]
where the two terms come from $xv$ and from $-yu$, respectively, and a binomial coefficient $\binom pq$ is zero if $q<0$ or $q>p$. These rows are distinct, so the rank of $B_s$ is the number of the indices $j$ with $c_j\ne0$. We have $c_0\ne0$ and $c_{s+1}\ne0$. For $1\le j\le s$ we have $c_j=0$ if and only if $(s-j+1)(\beta-j+1)=j(\alpha-s+j)$, that is, if and only if
\[
(2n+2)\,j=(s+1)(\beta+1).
\]
If $s$ is even we take $\alpha=\beta=n$, and this equality gives $j=(s+1)/2$, which is not an integer. If $s<n$ is odd we take $\alpha=n+1$ and $\beta=n-1$. Then the equality is $(2n+2)j=(s+1)n$, and it implies that $n+1$ divides $(s+1)n$, and therefore $n+1$ divides $s+1$. This is not possible for $0<s+1\le n$. Finally, if $s=n$ is odd we take $\alpha=\beta=n$, and $c_j=0$ only for $j=(n+1)/2$. Thus $\rk B_n=n+1$.
\end{proof}

For $d=5$ and $d=7$ the cyclic pencil and the general pencil have the same value of $\dim W$. In these degrees we will use other special pencils, and we have the following consequence.

\begin{corollary}\label{cor:free}
For every odd $d\ge5$ there are two free arrangements of $d$ lines with the same intersection lattice and the same exponents and with different values of $\dim W$.
\end{corollary}
\begin{proof}
By Proposition~\ref{prop:nearpencil} all the pencils with a transversal are free with exponents $(1,d-2)$, and they have the same intersection lattice. For general $G$ we have $\dim W-d=n(n-1)+p_n$. For the cyclic pencil $G=x^{2n}-y^{2n}$ we have $\dim W-d=1+\binom{2n-2}2$ by \cite[Theorem~5.2]{INT}. The difference is $(n-2)^2-p_n$, which is positive for $n\ge4$.

For $d=5$ and $d=7$ let us take
\[
G_5=x(x^3+y^3)\qquad\text{and}\qquad G_7=xy(x^4+y^4),
\]
which have distinct linear factors. We use the blocks $B_s$ of the proof of Proposition~\ref{prop:nearpencil}. By Remark~\ref{rem:weights} the monomial $x^{2n-\beta}y^\beta$ of $G$ gives terms in which the sum of the exponents of $x$ and $u$ is $\beta+1$. So it contributes only to the entries $(i,j)$ with $i+j=\beta+1$. Thus above the diagonal of the alternating block $B_n$ the only entries which can be nonzero are $(0,1)$ and $(1,3)$ for $G_5$, and $(0,2)$ and $(2,4)$ for $G_7$. In both cases the two entries have a common index, and therefore $\rk B_n\le2$. For general $G$ this rank is four, and the other blocks have maximal rank. Thus $\rk M$ is smaller than the general value by at least two. That is, $\dim W\ge9$ for $G_5$ and $\dim W\ge16$ for $G_7$, while for general $G$ we have $\dim W=7$ and $\dim W=14$, respectively. In both cases, by a direct computation we have $\rk B_n=2$ and the other blocks have maximal rank. So $\rk M=12$ for $G_5$ and $\rk M=20$ for $G_7$, and the equality holds. For $d=5$ see also \cite[Theorem~5.3]{INT}.
\end{proof}

\begin{example}\label{ex:pencil5}
For $d=5$ the arrangements $zG(x,y)$, where $G$ is a binary quartic with distinct linear factors, have one quadruple point and four double points, and they are free with exponents $(1,3)$. For general $G$ we have $\dim W=7$, and $\Gamma_Z$ is a line. For $G_5=x(x^3+y^3)$ we have $\dim W=9$, and $\Gamma_Z$ has dimension three. The four lines of $G_5$ have equianharmonic cross-ratio (see \cite[Theorem~5.3]{INT}). Indeed, let $\omega$ be a primitive cube root of unity. In the coordinate $-x/y$ the four lines are the points $0$, $1$, $\omega$ and $\omega^2$, and their cross-ratio is $-\omega$ or $-\omega^2$, depending on the order.
\end{example}

\subsection{The splitting type and the conjecture of Terao}
Let $D_0(F)$ be the kernel of the map $\mathcal O_{\PP^2}^3\to\mathcal O_{\PP^2}(d-1)$ given by the partial derivatives of $F$. For a general line $L$ we have $D_0(F)|_L\simeq\mathcal O_L(-a)\oplus\mathcal O_L(-b)$ with $a\le b$ and $a+b=d-1$, and $(a,b)$ is the splitting type of the arrangement (see \cite{CHMN}). In \cite[Proposition~6.7]{CHMN} the authors proved that the splitting type of an arrangement of $d=2n+1$ lines without triple points is $(n,n)$ (see also the next subsection). We give a direct proof for the arrangements of Section~\ref{sec:conic}.

\begin{proposition}\label{prop:split}
Let $d=2n+1$. If the dual points of the arrangement lie on a smooth conic, then its splitting type is $(n,n)$. The same holds for a general arrangement.
\end{proposition}
\begin{proof}
Let $L$ be a general line. After a change of coordinates, which moves the conic, we can assume that $L$ is the line $z=0$. Then $L$ contains none of the points $\ell_i\cap\ell_j$ and $L^\vee=(0:0:1)$ is not on the conic. The sequence $0\to D_0(F)|_L\to\mathcal O_L^3\to\mathcal O_L(d-1)\to0$ is exact, thus $a+b=2n$, and we need to prove that $D_0(F)|_L$ has no nonzero section of degree $n-1$. Such a section is given by forms $A,B,C\in\CC[x,y]$ of degree $n-1$ with $AF_x+BF_y+CF_z=0$ on $L$.

Let us write $\ell_i=a_ix+b_iy+c_iz$. At the point $(b_i,-a_i,0)$ of $L\cap\ell_i$ the gradient of $F$ is a nonzero multiple of $(a_i,b_i,c_i)$, and we obtain
\[
a_iA(b_i,-a_i)+b_iB(b_i,-a_i)+c_iC(b_i,-a_i)=0.
\]
Thus the form $\Psi=aA(b,-a)+bB(b,-a)+cC(b,-a)$, of degree $n$ in $(a,b,c)$, vanishes at the $2n+1$ dual points. These points lie on a smooth conic. Thus the equation of the conic divides $\Psi$. This equation has a nonzero coefficient in $c^2$, because $(0:0:1)$ is not on the conic, and $\Psi$ has degree at most one in $c$. Therefore $\Psi=0$. That is, $C=0$ and $xB=yA$. By the Euler identity we have $x(AF_x+BF_y)=A(xF_x+yF_y)=d\,AF$ on $L$, and $F$ does not vanish identically on $L$. Thus $A=0$, and therefore $B=0$.

The condition that $D_0(F)|_L$ has no nonzero section of degree $n-1$ is open on the arrangement. Thus the general arrangement has the same splitting type.
\end{proof}

\begin{remark}\label{rem:split}
Let $d\ge7$ be odd. The general arrangement and the cyclic arrangement of Theorem~\ref{thm:INT}(ii) have only double points and, by Proposition~\ref{prop:split}, the same splitting type $(n,n)$. But we have $\dim W=d+\epsilon_d$ for the first one and $\dim W=d+n$ for the second one (see Theorem~\ref{thm:INT}). For instance, for $d=7$ both splitting types are $(3,3)$, and $\dim W$ is $8$ and $10$, respectively. Therefore the splitting type, even together with the intersection lattice, does not determine $\dim W$. These two arrangements are not free. Indeed, let $\nu(F)$ be the invariant of \cite{AD}, which is zero if and only if the arrangement is free. In \cite[Theorem~1.1]{AD}, Abe and Dimca proved that $\nu(F)=(d-1)^2-\tau(F)-ab$, where $(a,b)$ is the splitting type and $\tau(F)$ is the global Tjurina number, which for an arrangement is the sum of $(m_p-1)^2$ over the points of multiplicity $m_p$. Here $\tau(F)=\binom d2$ and $(a,b)=(n,n)$, thus $\nu(F)=n(n-1)$ for both arrangements.
\end{remark}

\begin{remark}\label{rem:terao}
The conjecture of Terao states that the freeness of an arrangement is determined by its intersection lattice (see \cite[Conjecture~4.138]{OT}). In \cite[Theorem~1.1]{AAS}, Anghel, Anghel and Stan proved that the lattice does not determine the splitting type. On the other hand, by Corollary~\ref{cor:free} the lattice and the exponents of a free arrangement do not determine $\dim W$.
\end{remark}

\subsection{Logarithmic bundles and the dimension of \texorpdfstring{$\Gamma_Z$}{Gamma Z}}

Let $\mathcal A$ be the arrangement defined by $F$ and let $D_0(F)$ be the sheaf of the previous subsection.

Recall that $D_0(F)\simeq T_{\mathbb P^2}(-\log\mathcal A)(-1)$.
In particular, if $\mathcal A$ has only double points, then
\[
D_0(F)\simeq
\bigl(\Omega^1_{\mathbb P^2}(\log\mathcal A)\bigr)^\vee(-1).
\]

Dolgachev and Kapranov proved that for arrangements of at least five lines with no triple points, the logarithmic bundle is stable \cite[Corollary~3.15]{DolgachevKapranov}. Since stability is preserved by dualization and twisting, $D_0(F)$ is also stable. The Grauert--M\"ulich theorem then gives $b-a\leq1$. As $a+b=2n$, every arrangement of $d=2n+1\geq5$ lines with only double points has splitting type
$(n,n)$.

Moreover, Dolgachev and Kapranov showed that arrangements
with the same number of lines tangent to a fixed smooth
conic have isomorphic logarithmic bundles
\cite[Corollary~6.5]{DolgachevKapranov}.
They also proved that an arrangement of $d\ge7$ lines without triple points is determined by its logarithmic bundle, unless its dual points lie on a smooth conic (for $d\ge5$ see \cite{Val00} and \cite[Corollary~2.13]{FMV}). Thus we have to consider the points of a conic. Applying \cite[Corollary~6.5]{DolgachevKapranov} to the dual conic of the conic $C$ of Section~\ref{sec:conic}, we have the following result.

\begin{proposition}
\label{prop:log-bundle-does-not-determine-W}
For every odd $d=2n+1\geq9$, there exist two arrangements
$\mathcal A_1$ and $\mathcal A_2$ of $d$ distinct lines with
defining equations $F_1$ and $F_2$, respectively, such that
\begin{enumerate}
\item[(i)] $\mathcal A_1$ and $\mathcal A_2$ have isomorphic
intersection lattices;
\item[(ii)] $D_0(F_1)\simeq D_0(F_2)$;
\item[(iii)] $\dim W_1\ne\dim W_2$, where $W_1$ and $W_2$ are the spaces associated with $F_1$ and $F_2$, respectively.
\end{enumerate}
In particular, the isomorphism class of the logarithmic bundle,
even together with the intersection lattice, does not determine
the dimension of $W$.
\end{proposition}

\begin{proof}
Let us fix a smooth conic $C$ in the dual plane. Let $\mathcal A_1$
be defined by $d$ general dual points on $C$ and let
$\mathcal A_2$ be the cyclic arrangement with dual points
on the same conic. Both arrangements have only double points, and thus
their intersection lattices are isomorphic.
Their lines are tangent to the same smooth conic $C^\vee$
in the primal plane. Therefore their logarithmic bundles are isomorphic by \cite[Corollary~6.5]{DolgachevKapranov}, and so are their
bundles $D_0(F_1)$ and $D_0(F_2)$.

By Theorem~\ref{thm:INT}(ii), $\dim W_2-d=n$. For $d\ge13$ we have $n\ge6$, while Theorem~\ref{thm:upper} gives $\dim W_1-d\le5$. For $d=9$ and $d=11$ we have $\dim W_1-d=2$ and $\dim W_1-d=3$, respectively, by Proposition~\ref{thm:conic}.
Thus in every case $\dim W_1<\dim W_2$.
\end{proof}

\begin{figure}[htbp]
\centering
\begin{tikzpicture}[>=stealth, scale=0.82, every node/.style={font=\small}]
\foreach \x/\angles/\lab/\dimv in {
  0/{8, 22, 38, 86, 106, 160, 228, 254, 318}/{General on $C$}/1,
  6.8/{0, 40, 80, 120, 160, 200, 240, 280, 320}/{Cyclic on $C$}/3%
}{
  \begin{scope}[shift={(\x,0)}]
    \draw[gray!75, line width=0.75pt] (0,0) circle (1.55);
    \foreach \a in \angles {
      \fill[blue!65!black] (\a:1.55) circle (2.2pt);
    }
    \node at (0,0) {$C$};

    \draw[<->, gray!60!black, line width=0.6pt] (0,-1.85) -- (0,-2.75)
      node[midway, right=2pt, font=\scriptsize] {duality};

    \begin{scope}[shift={(0,-4.65)}]
      \begin{scope}
        \clip (0,0) circle (1.68);
        \foreach \a in \angles {
          \begin{scope}[rotate=\a]
            \draw[blue!65!black, line width=0.6pt] (1.02,-2.2) -- (1.02,2.2);
          \end{scope}
        }
      \end{scope}
      \draw[gray!75, line width=0.75pt] (0,0) circle (1.02);
      \node at (0,0) {$C^\vee$};
    \end{scope}

    \node at (0,-6.75) {\lab};
    \node[font=\footnotesize] at (0,-7.25) {$\dim\Gamma_Z = \dimv$};
  \end{scope}
}

\node[gray!50!black, font=\scriptsize, align=center] at (-2.75, 0) {Dual\\plane};
\node[gray!50!black, font=\scriptsize, align=center] at (-2.75,-4.65) {Primal\\plane};

\node[font=\footnotesize, gray!40!black] at (3.4,-7.95)
  {Same intersection lattice (no triple points) and isomorphic logarithmic bundles $D_0(F_1)\simeq D_0(F_2)$};
\end{tikzpicture}
\caption{Nine general points of a conic and the nine cyclic points, with the corresponding lines.}
\label{fig:conic}
\end{figure}
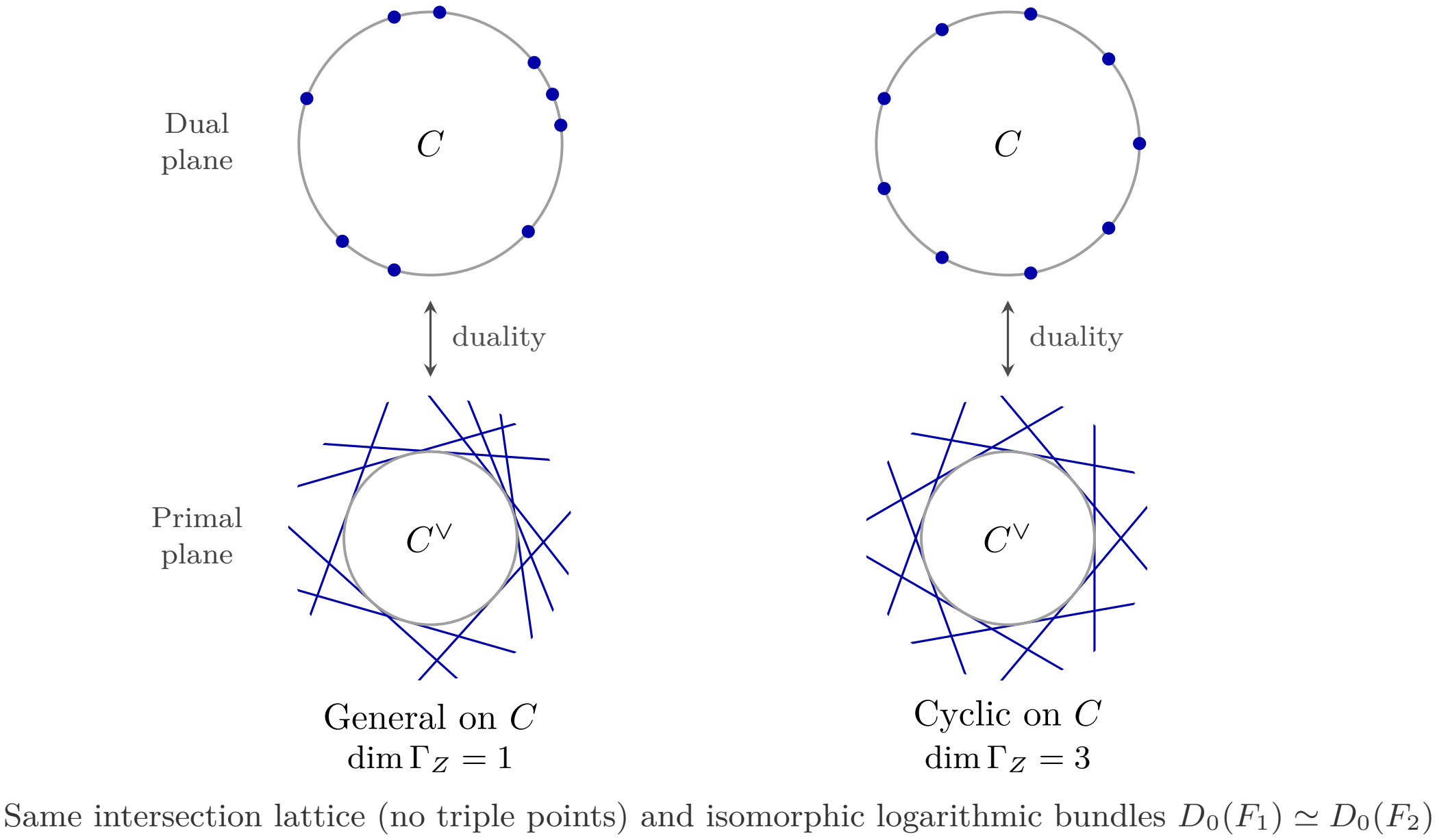

\begin{example}\label{ex:nine}
Let us fix the conic $xz=y^2$ in the dual plane. For nine general points of this conic $\Gamma_Z$ is a line, and for the nine points $(1:t:t^2)$ with $t^9=1$ it has dimension three. Both arrangements have only double points, their lines are tangent to the same conic, and their logarithmic bundles are isomorphic. In Figure~\ref{fig:conic} the nine cyclic points are drawn as the vertices of a regular polygon, to which they are projectively equivalent over $\CC$.
\end{example}

\FloatBarrier

\section{The radical \texorpdfstring{$W(F)$}{W(F)} of an arbitrary form}\label{sec:WF}
In this section we extend the study of the radical of the alternating form $F(X\times P)$ to forms $F$ that are not necessarily products of lines, and we prove Theorem~\ref{thm:D}. We will prove the upper bound of Theorem~\ref{thm:upper} in the next section. Let $d\ge3$ be odd. For a form $F\in R_d$, let $\Phi_F$ and $b_F$ be as in Definition~\ref{sec2:alternating-definition}. By Lemma~\ref{lem:Phi}(a), $b_F(f,g)$ is alternating in the three arguments $F,f,g$. We define
\[
W(F):=\operatorname{rad}(b_F)=\ker J_d(F,-).
\]
Equivalently, $W(F)$ is the space of the forms $f\in R_d$ with $f\circ_X\Phi_F=0$.

If $F$ is a product of $d$ distinct lines, not all concurrent, we have $W(F)=W$.

We begin with some elementary properties of $W(F)$.

\begin{lemma}\label{lem:WFbasic}
Let $F,f\in R_d$. Then:
\begin{enumerate}
\item[(a)] $F\in W(F)$.
\item[(b)] For a nonzero linear form $\ell$ we have $\ell^d\in W(F)$ if and only if $\ell$ divides $F$.
\item[(c)] $\dim W(F)\equiv N_d\pmod 2$.
\item[(d)] $f\in W(F)$ if and only if $F\in W(f)$.
\item[(e)] The function $F\mapsto\dim W(F)$ is upper semicontinuous on $R_d$.
\end{enumerate}
\end{lemma}
\begin{proof}
Items (a) and (d) follow from the fact that $b_F(f,g)$ is alternating in the three arguments $F,f,g$ (see Lemma~\ref{lem:Phi}(a) and Corollary~\ref{cor:valles}).

(b) By (A1) we have
$$\ell^d\circ_X\Phi_F(X,P)=d!\,F(\ell^\vee\times P).$$
The vectors $\ell^\vee\times P$ fill the plane $\ell=0$ of $\CC^3$. Thus this form is zero if and only if $F$ vanishes on the line $\ell=0$, that is, if and only if $\ell$ divides $F$.

(c) and (e) Let $M_F$ be the coefficient matrix of $\Phi_F(X,P)$ with respect to the monomial bases in the variables $X$ and $P$. The matrix $M_F$ is alternating, its entries depend linearly on the coefficients of $F$, and $\dim W(F)=N_d-\operatorname{rank}M_F$. An alternating matrix has even rank, and the rank of a matrix is lower semicontinuous. Thus $\dim W(F)\equiv N_d\pmod 2$ and the function $F\mapsto\dim W(F)$ is upper semicontinuous.

\end{proof}

For $F\ne0$, by Lemma~\ref{lem:WFbasic}(b) the space $\PP(W(F))$ meets the Veronese surface of the $d$-th powers of linear forms exactly at the powers of the linear factors of $F$.

For $0\le m\le d$ with $d-m\ne1$, consider
the family
$$\mathcal F_{d,m}=\left\{
\ell_1\cdots\ell_m Q\in\mathbb P(R_d):
\ell_i\in R_1\setminus\{0\},
\ Q\in R_{d-m}\setminus\{0\}
\right\}.$$
 This is the image of the multiplication morphism $\bigl(\mathbb P(R_1)\bigr)^m
\times\mathbb P(R_{d-m})
\longrightarrow \mathbb P(R_d)$,
and is therefore irreducible. For $m<d$ the general element of $\mathcal F_{d,m}$ has exactly $m$ linear factors, and they are distinct, because the general form of degree $d-m\ge2$ is irreducible. Let $w(d,m)$ be the smallest integer $\ge m+1$ with the parity of $N_d$. With this notation we have the following result.

\begin{proposition}\label{prop:WFprinciple}
For every $F\in\mathcal F_{d,m}$ we have $\dim W(F)\ge w(d,m)$. If the equality holds for one form of $\mathcal F_{d,m}$, then it holds for a general one.
\end{proposition}
\begin{proof}
Let $F=\ell_1\cdots\ell_mQ$. If the forms $F,\ell_1^d,\ldots,\ell_m^d$ are linearly independent, then $\dim W(F)\ge m+1$ by Lemma~\ref{lem:WFbasic}(a) and (b), and therefore $\dim W(F)\ge w(d,m)$ by (c). This condition is open on the parameter space $\bigl(\mathbb P(R_1)\bigr)^m\times\mathbb P(R_{d-m})$, and the parameter space is irreducible. The condition holds for the product of $d$ general lines by Lemma~\ref{lem:Fnotin}. On the other hand, by (e) the inequality $\dim W(F)\ge w(d,m)$ is a closed condition. Thus it holds for every $F\in\mathcal F_{d,m}$. Again by (e), if the equality holds for one form, then $\dim W(F)\le w(d,m)$ on a nonempty open set, and we have the equality for general $F$.
\end{proof}

Let $A\in R_d$ and let $\ell,L,L'$ be linear forms with coefficient vectors $p,q,q'$. As in the proof of Lemma~\ref{lem:Phi}(a), by (A1) we have
\[
b_A(\ell^d,L^d)=A(p\times q)\qquad\text{and}\qquad b_{L'^d}(\ell^d,L^d)=\det(q',p,q)^d.
\]

In order to apply Proposition~\ref{prop:WFprinciple}, we will deform a general arrangement of $d$ lines while preserving a prescribed number of its linear factors. We first recall the following result on deformations of alternating bilinear forms.

\begin{lemma}\label{lem:first}
Let $B_0$ and $B_1$ be alternating bilinear forms on a complex vector space of finite dimension, and let $K$ be the radical of $B_0$. If the restriction of $B_1$ to $K$ has rank $s$, then, for general $t$, $$\rk(B_0+tB_1)\ge\rk B_0+s.$$
\end{lemma}
\begin{proof}
Let $E$ be a complement of $K$ and let $D\subset K$ be a subspace of dimension $s$ where $B_1$ is nondegenerate. In a basis of $E\oplus D$ the matrix of $B_0+tB_1$ is
\[
\begin{pmatrix} B+tB'&tC\\ -tC^T&tD'\end{pmatrix},\qquad\det B\ne0,\quad\det D'\ne0.
\]
Its determinant is $t^s$ times the determinant of the matrix with the last $s$ rows divided by $t$, and at $t=0$ this second determinant is $\det B\det D'$. Thus the block is nonsingular for general $t$.
\end{proof}

Let $F=\ell_1\cdots\ell_d$ define a general arrangement of $d$ lines. In particular, no three of these lines are concurrent. We write
$$u_i=\ell_i^d,\qquad U=\operatorname{span}\{u_1,\ldots,u_d\},\qquad K=W(F).$$
For each $i$, let $p_i\in\mathbb C^3$ be the
coefficient vector of $\ell_i$, representing
the dual point $\ell_i^\vee\in\mathbb P^2$.
For $i\neq j$, set $q_{ij}=p_i\times p_j$.
Thus $q_{ij}$ represents the intersection point of the lines defined by $\ell_i$ and $\ell_j$, and $q_{ji}=-q_{ij}$. All evaluations at $q_{ij}$ below are taken
at these fixed vector representatives. By Theorem~\ref{thm:INT}(i) and Lemma~\ref{lem:Fnotin}, we have
\[
K=
\begin{cases}
U\oplus\mathbb C F,
& \text{if }n\text{ is odd},\\[2mm]
U\oplus\mathbb C F\oplus\mathbb C e,
& \text{if }n\text{ is even},
\end{cases}
\]
where, in the second case,
$e\in K\setminus(U+\mathbb C F)$.

We will need the following description of the pairings involving this additional generator.

\begin{lemma}\label{lem:extra}
Suppose that $n$ is even and let $e\in K\setminus(U+\CC F)$. For each $i$ there are unique constants $c_{ij}$, with $j\ne i$, such that for every $H\in R_d$
\begin{equation}\label{eq:cij}
b_H(u_i,e)=\sum_{j\ne i}c_{ij}\,H(q_{ij}).
\end{equation}
Moreover, there are distinct indices $i,j,k$ such that $c_{ij}\ne c_{kj}$.
\end{lemma}
\begin{proof}
Fix an index $i$ and set $F_i=F/\ell_i$. The points $q_{ij}$, with $j\ne i$, are $d-1$ distinct points on the line $\ell_i$. Thus the map $R_d\to\CC^{d-1}$ given by $H\mapsto(H(q_{ij}))_{j\ne i}$ is surjective. If $H$ is in its kernel, then the restriction of $H$ to $\ell_i$ is a binary form of degree $d$ that vanishes at these $d-1$ points, and therefore it is the restriction of $F_iL$ for some linear form $L$. So the kernel is $\ell_iR_{d-1}+F_iR_1$.

Now we will prove that the functional $H\mapsto b_H(u_i,e)$ vanishes on this kernel. If $\ell_i$ divides $H$, then $u_i\in W(H)$ by Lemma~\ref{lem:WFbasic}(b), and $b_H(u_i,e)=0$. Let $L$ be a linear form. For every $t$ the form $F+tF_iL=F_i(\ell_i+tL)$ is divisible by $\ell_i+tL$, and for the same reason
\[
b_{F+tF_iL}\bigl((\ell_i+tL)^d,e\bigr)=0.
\]
The derivative at $t=0$ is $b_{F_iL}(u_i,e)+d\,b_F(\ell_i^{d-1}L,e)$, and the second term is zero because $e\in K$. Thus $b_{F_iL}(u_i,e)=0$ and we have \eqref{eq:cij}. The constants are unique because the evaluation map is surjective.

Assume that $c_{ij}=a_j$ does not depend on $i$, and let $e'=e-\sum_ja_ju_j$. We have $b_H(u_i,u_j)=H(q_{ij})$ and $b_H(u_i,u_i)=0$. Thus by \eqref{eq:cij} we have $b_H(u_i,e')=0$ for every $H$ and every $i$. The form $b$ is alternating in its three arguments. So $b_{e'}(u_i,H)=0$ for every $H$, that is, $u_i\in W(e')$. Thus every $\ell_i$ divides $e'$, by Lemma~\ref{lem:WFbasic}(b). Therefore $e'\in\CC F$ and $e\in U+\CC F$, which is a contradiction.
\end{proof}

Now we can determine $\dim W(A)$ for a general form with $m$ linear factors.

\begin{theorem}\label{thm:WF}
For every odd $d\ge3$ and every $0\le m\le d$ with $d-m\ne1$, a general form $A\in\mathcal F_{d,m}$ satisfies
$$\dim W(A)=w(d,m).$$
More explicitly,
$$\dim W(A)=\begin{cases}m+1, & \text{if }m+1\equiv N_d\pmod{2},\\m+2, & \text{otherwise}.\end{cases}$$
In particular, if $m+1\equiv N_d\pmod{2}$,
then $W(A)=\operatorname{span}\{A,\ell_1^d,\ldots,\ell_m^d\}.$
Otherwise, $W(A)$ has exactly one additional
independent generator.

\end{theorem}
\begin{proof}
Let $r=d-m$. For $r=0$ this is Theorem~\ref{thm:INT}(i). Let $r\ge2$ and let $F=\ell_1\cdots\ell_d$ be a general arrangement, as above. We choose a set of indices $I$ with $r$ elements and we write $\Lambda=\prod_{h\notin I}\ell_h$. For $a,b\in I$, with $a\ne b$, and for a general linear form $L$, the form
\[
H_{ab}=L^2\prod_{h\ne a,b}\ell_h
\]
is divisible by $\Lambda$, it is nonzero at $q_{ab}$ and it vanishes at all the points $q_{ij}$ with $\{i,j\}\ne\{a,b\}$. Let $H=\sum_{a,b\in I,\ a<b}\lambda_{ab}H_{ab}$. For every $t$,
\[
F+tH=\Lambda\Bigl(\prod_{i\in I}\ell_i+t\,H/\Lambda\Bigr)\in\mathcal F_{d,m}.
\] Moreover, $b_H(u_i,u_j)=H(q_{ij})$ is a nonzero multiple of $\lambda_{ij}$ if $i,j\in I$ and $i<j$, with the reversed value determined by skew-symmetry. It is zero when either index is outside $I$. So we can prescribe the values $b_H(u_i,u_j)$ for $i,j\in I$. If $h\notin I$ then $\ell_h$ divides $H$, and $b_H(u_h,v)=0$ for every $v$. Finally, $b_H(F,v)=-b_F(H,v)=0$ for every $v\in K$. Therefore the rank of the restriction of $b_H$ to $K$ is the rank of its restriction to the span of the powers $u_i$ with $i\in I$ and, if $n$ is even, of $e$.

Suppose that $n$ is odd, or that $r$ is even. We choose $\lfloor r/2\rfloor$ disjoint pairs in $I$, with $\lambda_{ab}\ne0$ for these pairs and $\lambda_{ab}=0$ for the other pairs. The restriction of $b_H$ to the span of the powers $u_i$, with $i\in I$, has rank $2\lfloor r/2\rfloor$. Thus for general $t$, by Lemma~\ref{lem:first},
\[
\dim W(F+tH)\le\dim K-2\lfloor r/2\rfloor.
\]
If $n$ is odd, then $\dim K=d+1$ and $N_d$ is even, and this number is $m+1$ if $m$ is odd and $m+2$ if $m$ is even. If $n$ and $r$ are even, then $\dim K=d+2$, $N_d$ is odd and $m$ is odd, and this number is $m+2$. In both cases it is $w(d,m)$.

Now suppose that $n$ is even and $r$ is odd. Then $\dim K=d+2$, $N_d$ is odd and $r\ge3$. Let $i,j,k$ be the indices of Lemma~\ref{lem:extra}, and let us choose $I$ containing them. We prescribe $b_H(u_i,u_j)=b_H(u_k,u_j)=1$, with $(r-3)/2$ disjoint pairs among the other indices of $I$ as before and the other values equal to zero. On the span of the powers $u_a$, with $a\in I$, the form $b_H$ has rank $r-1$ and its radical is spanned by $u_i-u_k$. By \eqref{eq:cij} we have
\[
b_H(u_i-u_k,e)=c_{ij}-c_{kj}\ne0.
\]
Thus the restriction of $b_H$ to the span of these powers and of $e$ is nondegenerate. Indeed, if $v$ is in its radical, the pairing with $u_i-u_k$ shows that the coefficient of $e$ in $v$ is zero. Then $v$ is a multiple of $u_i-u_k$, and the pairing with $e$ shows that $v=0$. By Lemma~\ref{lem:first} we have $\dim W(F+tH)\le d+2-(r+1)=m+1=w(d,m)$ for general $t$.

Therefore in every case we have $\dim W(F+tH)=w(d,m)$ for general $t$, by Proposition~\ref{prop:WFprinciple}, and the equality holds for a general form of $\mathcal F_{d,m}$. For such a form $A=\ell_1\cdots\ell_mQ$ the forms $A,\ell_1^d,\ldots,\ell_m^d$ are linearly independent, by the proof of the same proposition, and we have the last assertions.
\end{proof}

\begin{remark}
For $m=0$ and a general ternary form $F$ of odd degree $d$, by Theorem~\ref{thm:WF} we have $W(F)=\CC F$ if $d\equiv1\pmod4$, and $\dim W(F)=2$ if $d\equiv3\pmod4$. In the notation of \cite{PT}, this is the kernel of the map $J_d(F,-)$ for a general form $F$ of odd degree. For $d=5$ and $m=1$, for general $\ell$ and $Q$ we have $W(\ell Q)=\spn(\ell Q,\ell^5,e)$ with one extra generator $e$.
\end{remark}

\begin{example}\label{ex:hesse}
Let $d=3$ and $m=0$, and let $A=x^3+y^3+z^3+3\lambda xyz$. The coefficient matrix of $\Phi_A$ splits in blocks, by Remark~\ref{rem:weights}. The block of the monomials $x^3,y^3,z^3$ has rank two, and the row of $xyz$ is zero. The other entries which can be nonzero are in the block with the rows of $yz^2,x^2z,xy^2$ and the columns of $y^2z,xz^2,x^2y$, and in its transpose. For this block we have
\[
3\begin{pmatrix}1&0&\lambda\\ \lambda&1&0\\ 0&\lambda&1\end{pmatrix},
\]
and its determinant is $27\,(1+\lambda^3)$. Thus for $\lambda^3\ne-1$ we have $\dim W(A)=2=w(3,0)$ and
\[
W(A)=\spn\{x^3+y^3+z^3,\,xyz\}.
\]
That is, $\PP(W(A))$ is the Hesse pencil of $A$. If $\lambda^3=-1$, then the block has rank two and $\dim W(A)=4$. In this case the cubic $A$ is the product of three lines, as in Example~\ref{ex:three}.
\end{example}

\begin{remark}\label{rem:pairs}
In degree five we have $f\in W(F)$ for the pairs $(F,f)=(zxy(x^2-y^2),\,z(x^2+y^2)^2)$ and $(z(x^4+y^4+z^4),\,zx^2y^2)$. For the second pair this follows from Remark~\ref{rem:weights}, because the product of $f$ and of each monomial of $F$ is divisible by $x^6$, $y^6$ or $z^6$. The first pair is the one of J.~Martins and R.~M.~Miró-Roig mentioned in the Introduction.
\end{remark}

\section{Proof of the upper bound for general points of a conic}\label{sec:upper}
The purpose of this section is to prove the following result, which we used in the proof of Theorem~\ref{thm:upper}. We use the notation of Section~\ref{sec:conic}.

\begin{proposition}\label{prop:upper}
Let $d=2n+1\ge13$, with $d\ne15$, and let
\[
\pi_\varepsilon(t)=t^d-1+\varepsilon\,(t^2+t^3+t^{d-5}).
\]
For all but finitely many $\varepsilon\in\CC$ the roots of $\pi_\varepsilon$ are distinct and, for the arrangement of the lines $\ell_t$ with $\pi_\varepsilon(t)=0$, the coefficient matrix of $\Phi$ has rank at least $N_d-d-5$.
\end{proposition}

For $\varepsilon=0$ this is the cyclic arrangement of Theorem~\ref{thm:INT}(ii), up to the scaling of the lines. In this case the rank is $N_d-d-n$, and we need to prove that it increases by at least $n-5$ for general $\varepsilon$. We follow the strategy of \cite[Section~6]{INT}. There the authors deform the cyclic arrangement, and they use the term of order two of the Schur complement of a block of the coefficient matrix, in a basis given by Jacobi polynomials. Here the deformation stays inside the conic, the terms of order one and two vanish, and we will compute one diagonal of the term of order three.

\subsection{The family}
Let $\alpha,\beta$ be the roots of $T^2+yT+xz$ and let $\tau_k=\alpha^k+\beta^k\in\CC[x,y,z]$. We have $\tau_0=2$, $\tau_1=-y$ and $\tau_k=-y\tau_{k-1}-xz\tau_{k-2}$ for $k\ge2$. We have $x+ty+t^2z=z(t-\alpha/z)(t-\beta/z)$, and therefore, for a monic polynomial $\pi$ of degree $d$ with roots $t_1,\ldots,t_d$,
\[
\prod_{i=1}^d\ell_{t_i}=z^d\,\pi(\alpha/z)\,\pi(\beta/z).
\]
Let $F_\varepsilon$ be the product of the lines $\ell_t$ with $\pi_\varepsilon(t)=0$. By $\alpha\beta=xz$ we have $F_\varepsilon=F_0+\varepsilon F_1+\varepsilon^2F_2$, where
\begin{align*}
F_0&=x^d+z^d-\tau_d,\\
F_1&=x^2\tau_{d-2}+x^3\tau_{d-3}+x^{d-5}\tau_5-z^{d-2}\tau_2-z^{d-3}\tau_3-z^5\tau_{d-5},\\
F_2&=x^2z^{d-2}+x^3z^{d-3}+x^{d-5}z^5+x^2z^{d-3}\tau_1+x^2z^5\tau_{d-7}+x^3z^5\tau_{d-8}.
\end{align*}
The discriminant of $\pi_\varepsilon$ is a polynomial in $\varepsilon$ which is nonzero at $\varepsilon=0$. Thus the roots of $\pi_\varepsilon$ are distinct for all but finitely many $\varepsilon$. We write $P=(x',y',z')$ and
\[
\xi=yz'-zy',\qquad\eta=zx'-xz',\qquad\zeta=xy'-yx',
\]
so that $X\times P=(\xi,\eta,\zeta)$. Let $M_k$ be the coefficient matrix of $F_k(X\times P)$, for $k=0,1,2$. Then $M_\varepsilon=M_0+\varepsilon M_1+\varepsilon^2M_2$ is the coefficient matrix of $\Phi$ for the arrangement defined by $\pi_\varepsilon$. Its rank does not depend on the bases of $R_d$ chosen for the variables $X$ and $P$.

\subsection{A basis given by Jacobi polynomials}
For $m\ge0$ let $I_m$ be the set of pairs $(u,v)$ of nonnegative integers with $u+v\le m$. For integers $u,v\ge0$ let $A_0(u,v)=1$ and
\[
A_k(u,v)=\binom uk\binom vk\binom{u+v-1}k^{-1}\qquad\text{for }1\le k\le\min(u,v).
\]
For $(u,v)\in I_m$ let
\[
p^{(m)}_{uv}=\sum_{k=0}^{\min(u,v)}(-1)^kA_k(u,v)\,x^{u-k}z^{v-k}y^{m-u-v+2k}\in R_m.
\]
This is $x^uz^vy^{m-u-v}$ plus a combination of the monomials $x^{u-i}z^{v-i}y^{m-u-v+2i}$ with $1\le i\le\min(u,v)$. Thus the forms $p^{(m)}_{uv}$, with $(u,v)\in I_m$, are a basis of $R_m$. We have $y\,p^{(m)}_{uv}=p^{(m+1)}_{uv}$, and we will write $p_{uv}$ when the degree is clear. We put $p_{uv}=0$ if $u<0$ or $v<0$.

Let $j=\min(u,v)$, $e=|u-v|$ and $\varphi^e_j(t)=\sum_{k=0}^j(-1)^kA_k(e+j,j)\,t^{j-k}$. Then $p^{(m)}_{uv}=x^{u-j}z^{v-j}y^{m-e}\,\varphi^e_j(xz/y^2)$. Expanding the Rodrigues formula of \cite[Section~6.1]{INT} we have, for $j\ge1$,
\[
\varphi^e_j(t)=\binom{2j+e-1}{j-1}^{-1}(t-1)\,P^{(1,e)}_{j-1}(2t-1),
\]
where $P^{(a,b)}_k$ is the Jacobi polynomial. That is, up to the normalization, this is the basis used in \cite[Section~6.1]{INT}. For integers $u,v\ge0$ let
\[
\lambda(u,v)=\frac{v(v-1)}{(u+v)(u+v-1)}\quad\text{if }u+v\ge2,\qquad\lambda(0,1)=1,\qquad\lambda(0,0)=\lambda(1,0)=0.
\]
First we will need the following lemma.

\begin{lemma}\label{lem:mult}
For $(u,v)\in I_m$ we have, in $R_{m+1}$,
\[
x\,p_{uv}=p_{u+1,v}+\lambda(u,v)\,p_{u,v-1}\qquad\text{and}\qquad z\,p_{uv}=p_{u,v+1}+\lambda(v,u)\,p_{u-1,v}.
\]
\end{lemma}
\begin{proof}
The substitution $x\leftrightarrow z$ sends $p_{uv}$ to $p_{vu}$, thus we only need to prove the first equality. If $v=0$, then $x\,p_{u0}=p_{u+1,0}$ by definition. If $(u,v)=(0,1)$, then the equality is $xz=(xz-y^2)+y^2$, multiplied by $y^{m-1}$. Now let $v\ge1$ and $u+v\ge2$. We compare the coefficients of $x^{u+1-k}z^{v-k}y^{m-u-v+2k}$, and the equality is equivalent to
\[
A_k(u+1,v)-A_k(u,v)=\lambda(u,v)\,A_{k-1}(u,v-1)\qquad\text{for }1\le k\le\min(u+1,v),
\]
where $A_k(u,v)=0$ if $k=u+1$. From the definition we have
\[
\frac{A_k(u,v)}{A_k(u+1,v)}=\frac{(u+1-k)(u+v)}{(u+1)(u+v-k)}\qquad\text{and}\qquad\frac{A_k(u+1,v)}{A_{k-1}(u,v-1)}=\frac{(u+1)\,v\,(u+v-k)}{k\,(u+v)(u+v-1)}.
\]
The left-hand side is $A_k(u+1,v)$ times $k(v-1)/((u+1)(u+v-k))$ by the first equality, and this product is $\lambda(u,v)\,A_{k-1}(u,v-1)$ by the second one.
\end{proof}

We will also need the following result of \cite{INT}. For integers $u,v\ge1$ let
\[
\omega(u,v)=\frac{u+v}{uv}\binom{u+v}{u}^{-2}.
\]

\begin{lemma}[{\cite[Lemmas~6.1 and~6.2]{INT}}]\label{lem:INTdiag}
For every $m\ge1$ there are rational numbers $r_m(u,v)$, with $(u,v)\in I_m$, such that
\[
\tau_m(X\times P)=\sum_{(u,v)\in I_m}r_m(u,v)\,p_{uv}(X)\,p_{vu}(P).
\]
We have $r_m(v,u)=(-1)^mr_m(u,v)$. If $m$ is odd, then $r_m(u,v)=0$ if and only if $u=v$. Moreover, for $u\ge v\ge1$, with $e=u-v$ and $h=m-e$, we have
\begin{equation}\label{eq:cm}
\omega(u,v)\,r_m(u,v)=(-1)^{m-u}\,\frac{m\,e!\,(v-1)!}{u!}\sum_{l}\frac{(e+l-1)!\,(e+l)!}{(h-2l)!\,(e-h+2l)!\,(l-v)!\,(l+u)!},
\end{equation}
where the sum is over the integers $l$ for which $h-2l$, $e-h+2l$ and $l-v$ are nonnegative.
\end{lemma}
\begin{proof}
In the chart of \cite[Section~6.1]{INT} the polynomial $\varphi^e_j(t)$ corresponds to $p_{e+j,j}(X)$ and $\varphi^e_j(s)$ corresponds to $p_{j,e+j}(P)$. Thus for $u\ge v$ the first assertion is \cite[Lemma~6.1]{INT}, and the vanishing and \eqref{eq:cm} are \cite[Lemma~6.2]{INT}, written in our normalization. Indeed, for $j\ge1$ our polynomial $\varphi^e_j$ is the one of \cite{INT} divided by $b_j=\binom{2j+e-1}{j-1}$. Thus $r_m(u,v)$ is their coefficient multiplied by $b_j^2$, and for $u\ge v=j$ we have $\omega(u,v)\,b_j^2=j/((2j+e)(j+e))$. The substitution $x\leftrightarrow z$, $x'\leftrightarrow z'$ sends $(\xi,\eta,\zeta)$ to $(-\zeta,-\eta,-\xi)$. Therefore it multiplies $\tau_m(X\times P)$ by $(-1)^m$, and it sends $p_{uv}(X)p_{vu}(P)$ to $p_{vu}(X)p_{uv}(P)$. Thus we have the case $u<v$ and the symmetry.
\end{proof}

For $u,v\ge1$ we write $c_m(u,v)=\omega(u,v)\,r_m(u,v)$ if $u+v\le m$ and $c_m(u,v)=0$ if $u+v>m$. Now we will describe the coefficient matrices in this basis. Let $a,b,m\ge0$ with $a+b+m=d$. The form $x^az^b\tau_m$ evaluated at $X\times P$ is $\xi^a\zeta^b\,\tau_m(X\times P)$. We write it in the basis $p_{uv}(X)\,p_{v'u'}(P)$, with $(u,v),(u',v')\in I_d$, and we call the coefficient of $p_{uv}(X)\,p_{v'u'}(P)$ the entry $[(u,v),(u',v')]$ of $x^az^b\tau_m$. We call $(u,v)$ the row index and $(u',v')$ the column index. With this convention, by the antisymmetry of $\Phi$ the entry $[(u,v),(u',v')]$ is the opposite of the entry $[(v',u'),(v,u)]$. In this notation the matrix of $\tau_d$ is diagonal, by Lemma~\ref{lem:INTdiag}.

\begin{lemma}\label{lem:entries}
Let $a,b,m\ge0$ with $a+b+m=d$.
\begin{enumerate}
\item[(i)] If the entry $[(u,v),(u',v')]$ of $x^az^b\tau_m$ is nonzero, then $(u'-u,v'-v)=(k-l,\,(b-l)-(a-k))$ for some $0\le k\le a$ and $0\le l\le b$. In particular $(u'-v')-(u-v)=a-b$ and $(u'+v')-(u+v)\le a+b$, with equality if and only if $(u',v')=(u+a,v+b)$.
\item[(ii)] If the entry $[(u,v),(u',v')]$ of $x^az^b\tau_m$ is nonzero, then $u+v'\le m+b$ and $v+u'\le m+a$.
\item[(iii)] If $u,v\ge1$ and $(u+a,v+b)\in I_d$, then the entry $[(u,v),(u+a,v+b)]$ of $x^az^b\tau_m$ is $T^m_{a,b}(u,v)/\omega(u,v)$, where
\[
T^m_{a,b}(u,v)=\sum_{l=0}^a\sum_{k=0}^b(-1)^{l+b-k}\binom al\binom bk\,c_m(u+l,v+k).
\]
\end{enumerate}
\end{lemma}
\begin{proof}
By Lemma~\ref{lem:mult}, the product of $\xi=yz'-zy'$ and $p_{uv}(X)\,p_{v'u'}(P)$ is
\[
p_{uv}(X)\bigl(p_{v',u'+1}(P)+\lambda(u',v')\,p_{v'-1,u'}(P)\bigr)-\bigl(p_{u,v+1}(X)+\lambda(v,u)\,p_{u-1,v}(X)\bigr)p_{v'u'}(P).
\]
That is, the multiplication by $\xi$ adds $(1,0)$ or $(0,-1)$ to the column index, with coefficients $1$ and $\lambda(u',v')$, or it adds $(0,1)$ or $(-1,0)$ to the row index, with coefficients $-1$ and $-\lambda(v,u)$. Similarly, the multiplication by $\zeta=xy'-yx'$ adds $(1,0)$ or $(0,-1)$ to the row index, with coefficients $1$ and $\lambda(u,v)$, or it adds $(0,1)$ or $(-1,0)$ to the column index, with coefficients $-1$ and $-\lambda(v',u')$. By Lemma~\ref{lem:INTdiag} we start from the entries $[(u_0,v_0),(u_0,v_0)]$ of $\tau_m$, with $(u_0,v_0)\in I_m$. For $m=0$ we have $\tau_0=2$, and we put $r_0(0,0)=2$.

(i) Each factor $\xi$ adds $(1,0)$ or $(0,-1)$ to the difference between the column index and the row index, and each factor $\zeta$ adds $(-1,0)$ or $(0,1)$.

(ii) At the beginning, the sum of the first coordinate of the row index and the second coordinate of the column index is at most $m$. A factor $\xi$ does not increase this sum, and a factor $\zeta$ increases it by at most one. The proof of the second inequality is similar.

(iii) The difference between the column index and the row index is $(a,b)$ only if each factor $\xi$ adds $(1,0)$ to the column index or $(-1,0)$ to the row index, and each factor $\zeta$ adds $(0,1)$ to the column index or $(0,-1)$ to the row index. If $l$ factors $\xi$ and $k$ factors $\zeta$ act on the row index, then we start from $(u_0,v_0)=(u+l,v+k)$, and the row index goes from $(u+l,v+k)$ to $(u,v)$. We have
\[
\lambda(v,u+1)=\frac{\omega(u+1,v)}{\omega(u,v)}\qquad\text{and}\qquad\lambda(u,v+1)=\frac{\omega(u,v+1)}{\omega(u,v)},
\]
thus the product of the coefficients $\lambda$ along the path of the row index is $\omega(u+l,v+k)/\omega(u,v)$, for every order of the steps. The factors $\xi$ which act on the row index give the sign $(-1)^l$, the factors $\zeta$ which act on the column index give the sign $(-1)^{b-k}$, and the binomial coefficients count the choices of the factors which act on the row index.
\end{proof}

\subsection{The Schur complement}
Let $\Delta=\{(i,i):1\le i\le n\}$ and
\[
J=\{(u,v)\in I_d:u,v\ge1,\ u\ne v\}\cup\{(k,0),(0,k):1\le k\le n\}\cup\{(d,0),(0,d)\}.
\]
We have $|J|=N_d-d-n$. For a matrix $M$ in the basis above and for subsets $A,A'$ of $I_d$, let $M[A,A']$ be the submatrix of the entries with row index in $A$ and column index in $A'$. We have the following result.

\begin{lemma}\label{lem:M0}
The matrix $M_0[\Delta\cup J,\Delta\cup J]$ is diagonal, with entries $-r_d(u,v)$. These entries are zero for $(u,v)\in\Delta$ and nonzero for $(u,v)\in J$.
\end{lemma}
\begin{proof}
We have $F_0(X\times P)=\xi^d+\zeta^d-\tau_d(X\times P)$. The monomials of $\xi^d=(yz'-zy')^d$ are multiples of $p_{0,k}(X)\,p_{0,d-k}(P)$, with $0\le k\le d$, that is, they are in the entries $[(0,k),(d-k,0)]$. If $(0,k)\in J$, then $1\le k\le n$ or $k=d$, and in both cases $(d-k,0)\notin\Delta\cup J$. The same holds for $\zeta^d$. Now the assertion follows from Lemma~\ref{lem:INTdiag}.
\end{proof}

Let $\Theta$ be the inverse of the diagonal matrix $M_0[J,J]$. By Lemma~\ref{lem:M0}, the blocks $M_0[\Delta,\Delta]$, $M_0[\Delta,J]$ and $M_0[J,\Delta]$ are zero and the matrix $M_\varepsilon[J,J]$ is invertible over $\CC[[\varepsilon]]$. Thus the Schur complement of this block in $M_\varepsilon[\Delta\cup J,\Delta\cup J]$ is $\varepsilon S_1+\varepsilon^2S_2+\varepsilon^3S_3+\cdots$, where
\begin{align*}
S_1&=M_1[\Delta,\Delta],\qquad S_2=M_2[\Delta,\Delta]-M_1[\Delta,J]\,\Theta\,M_1[J,\Delta],\\
S_3&=-M_1[\Delta,J]\,\Theta\,M_2[J,\Delta]-M_2[\Delta,J]\,\Theta\,M_1[J,\Delta]+M_1[\Delta,J]\,\Theta\,M_1[J,J]\,\Theta\,M_1[J,\Delta].
\end{align*}
By Lemma~\ref{lem:entries}(i), the entries of a term $x^az^b\tau_m$ go from a row index $(u,v)$ to column indices $(u',v')$ with $u'-v'=u-v+a-b$. We call $a-b$ the weight of the term. For the six terms of $F_1$, in the order above, the weights are
\[
2,\quad3,\quad d-5,\quad-(d-2),\quad-(d-3),\quad-5,
\]
and for the six terms of $F_2$ they are
\[
4-d,\quad6-d,\quad d-10,\quad5-d,\quad-3,\quad-2.
\]
For the indices in $\Delta$ we have $u-v=0$, and $\Theta$ is diagonal. Therefore, in the entries of $S_1$, $S_2$ and $S_3$, only the products of terms whose weights add up to zero contribute. As $d\ge13$ is odd, no weight is zero and no two weights of $F_1$ add up to zero. Thus $S_1=0$, $M_2[\Delta,\Delta]=0$ and $S_2=0$. For $S_3$ we need a term of $F_1$ and a term of $F_2$, or three terms of $F_1$. Modulo $d$ the weights of $F_1$ are $2$, $3$ and $-5$, and each weight of $F_2$ is the sum of two of them. The sum of three of the numbers $2$, $3$ and $-5$ is between $-15$ and $9$, and it is a multiple of $d$ only for $2+3-5=0$ and, when $d=15$, for $-5-5-5=-15$. Thus for $d\ne15$ the three residues are $2$, $3$ and $-5$, and the weights add up to zero exactly in the following cases:
\begin{enumerate}
\item[(a)] the terms $x^2\tau_{d-2}$, $x^3\tau_{d-3}$ and $z^5\tau_{d-5}$ of $F_1$, in any order;
\item[(b)] $x^2\tau_{d-2}$ and $x^3z^5\tau_{d-8}$, or $x^3\tau_{d-3}$ and $x^2z^5\tau_{d-7}$, in any order;
\item[(c)] $x^{d-5}\tau_5$, $z^{d-2}\tau_2$ and $x^3\tau_{d-3}$, or $x^{d-5}\tau_5$, $z^{d-3}\tau_3$ and $x^2\tau_{d-2}$, or $x^{d-5}\tau_5$ and $x^2z^{d-3}\tau_1$, in any order.
\end{enumerate}

Here we use the hypothesis $d\ne15$. Indeed, for $d=15$ we also have
\[
(d-5)-5-5=0\qquad\text{and}\qquad-5+(d-10)=0,
\]
and we would have one more product of three terms of $F_1$ and one more product of a term of $F_1$ and a term of $F_2$.

\begin{lemma}\label{lem:corner}
The products in \emph{(c)} contribute to the entry $[(i,i),(i',i')]$ of $S_3$ only if $i'\le4$.
\end{lemma}
\begin{proof}
An index $(k,0)$ is in $J$ only if $k\le n$ or $k=d$. Thus for an index $(u,v)\in J$ we have $v\ge1$ if $u-v\in\{d-5,d-3,d-2\}$ and $u\ge1$ if $v-u\in\{d-5,d-3,d-2\}$. Let us take a look at the last term of the product, whose entry has column index $(i',i')$ and row index $(u,v)\in J$. If the last term is $x^{d-5}\tau_5$, then $v-u=d-5$ and, by Lemma~\ref{lem:entries}(ii), $u+i'\le5$. Thus $i'\le4$. If it is $z^{d-2}\tau_2$, $z^{d-3}\tau_3$ or $x^2z^{d-3}\tau_1$, then $u-v$ is $d-2$, $d-3$ or $d-5$, respectively, and by Lemma~\ref{lem:entries}(ii) we have $v+i'\le3$. Thus $i'\le2$.

Now assume that the last term is $x^3\tau_{d-3}$ or $x^2\tau_{d-2}$, so that $u-v$ is $-3$ or $-2$, respectively. By Lemma~\ref{lem:entries}(i) we have $u\le i'\le v$, with $i'\le u+3$ in the first case and $i'\le u+2$ in the second one. Let $(u_1,v_1)\in J$ be the row index of the entry of the previous term, whose column index is $(u,v)$. If the previous term is $x^{d-5}\tau_5$, then $v_1-u_1$ is $d-2$ or $d-3$, and $u_1+v\le5$ by Lemma~\ref{lem:entries}(ii). Thus $i'\le v\le4$. Otherwise the first term is $x^{d-5}\tau_5$, thus $u_1-v_1=d-5$, and the previous term is $z^{d-2}\tau_2$ in the first case and $z^{d-3}\tau_3$ in the second one. By Lemma~\ref{lem:entries}(ii) we have $v_1+u\le2$ and $v_1+u\le3$, respectively. Therefore $u\le1$ and $i'\le4$ in the first case, and $u\le2$ and $i'\le4$ in the second one.
\end{proof}

In each of the cases (a) and (b) the numbers $a+b$ of the terms add up to $10$. By Lemma~\ref{lem:entries}(i) and Lemma~\ref{lem:corner}, the entry $[(i,i),(i',i')]$ of $S_3$ is zero if $i'-i\ge6$, and if $i'=i+5$ only the entries of the form $[(u,v),(u+a,v+b)]$ of the terms in (a) and (b) contribute. Now we will compute these entries of $S_3$. Let $s_1=(2,0)$, $s_2=(3,0)$ and $s_3=(0,5)$, and let $s_{13}=s_1+s_3$ and $s_{23}=s_2+s_3$. For a step $t=(a,b)$ and $q=(u,v)$ we write $T_t(q)=T^{d-a-b}_{a,b}(u,v)$. Let $1\le i\le n-5$ and let $S_3(i,i')$ be the entry $[(i,i),(i',i')]$ of $S_3$. For steps $t_1,\ldots,t_r$ with $t_1+\cdots+t_r=(5,5)$ let $q_0=(i,i)$ and $q_k=q_{k-1}+t_k$. In the cases below the indices $q_1,\ldots,q_{r-1}$ are in $J$ and they have positive coordinates, and we set
\[
\Pi_i(t_1,\ldots,t_r)=\frac{\prod_{k=1}^rT_{t_k}(q_{k-1})}{\prod_{k=1}^{r-1}c_d(q_k)}.
\]
By Lemma~\ref{lem:M0} the entry of $\Theta$ at $q_k$ is $-\omega(q_k)/c_d(q_k)$, and the term $z^5\tau_{d-5}$ has coefficient $-1$ in $F_1$. Thus by Lemma~\ref{lem:entries}(iii) we have
\begin{equation}\label{eq:paths}
\omega(i,i)\,S_3(i,i+5)=-\sum_{\rho}\Pi_i(\rho)+\Pi_i(s_1,s_{23})+\Pi_i(s_{23},s_1)+\Pi_i(s_2,s_{13})+\Pi_i(s_{13},s_2),
\end{equation}
where $\rho$ runs over the six orderings of $(s_1,s_2,s_3)$.

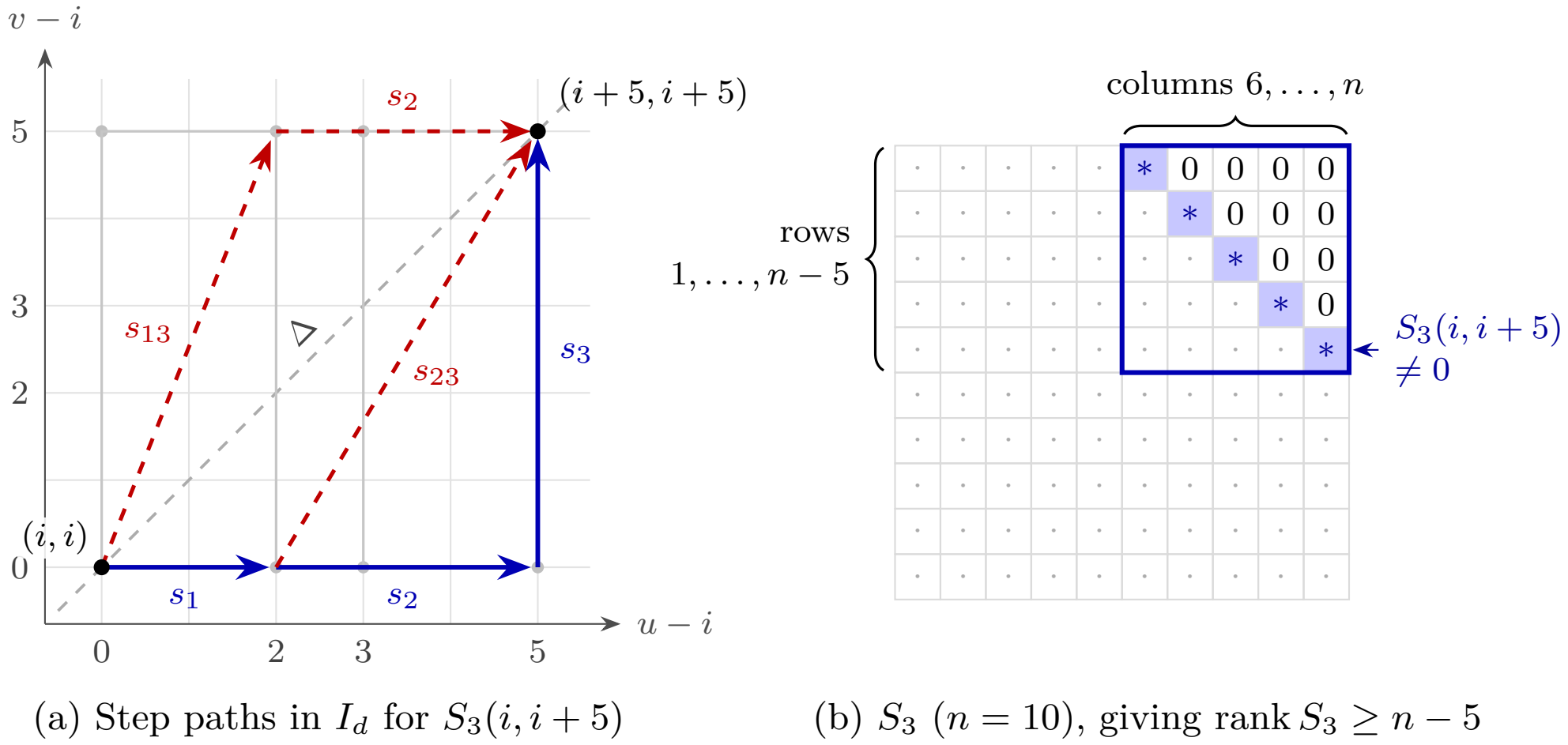
\begin{figure}[htbp]
\centering
\begin{tikzpicture}[>=Stealth, every node/.style={font=\scriptsize}]
\begin{scope}[shift={(0,0)}, scale=0.73]
  \draw[gray!22, step=1] (-0.65,-0.65) grid (5.6,5.6);
  \draw[gray!65, dashed, line width=0.7pt] (-0.5,-0.5) -- (5.5,5.5);
  \node[gray!55!black, rotate=45, above] at (2.5,2.5) {$\Delta$};

  \draw[->, gray!60!black] (-0.65,-0.65) -- (5.95,-0.65) node[right] {$u-i$};
  \draw[->, gray!60!black] (-0.65,-0.65) -- (-0.65,5.95) node[above] {$v-i$};
  \foreach \k in {0,2,3,5}{
    \node[below, gray!50!black] at (\k,-0.65) {$\k$};
    \node[left, gray!50!black] at (-0.65,\k) {$\k$};
  }

  \foreach \x/\y in {2/0, 3/0, 5/0, 0/5, 2/5, 3/5}{
    \fill[gray!50] (\x,\y) circle (2pt);
  }

  \draw[gray!45, line width=0.6pt] (0,0) -- (0,5) -- (5,5);
  \draw[gray!45, line width=0.6pt] (2,0) -- (2,5);
  \draw[gray!45, line width=0.6pt] (3,0) -- (3,5);

  \draw[->, blue!70!black, line width=1.1pt] (0,0) -- (1.92,0) node[midway, below=1pt] {$s_1$};
  \draw[->, blue!70!black, line width=1.1pt] (2,0) -- (4.92,0) node[midway, below=1pt] {$s_2$};
  \draw[->, blue!70!black, line width=1.1pt] (5,0) -- (5,4.92) node[midway, right=1pt] {$s_3$};

  \draw[->, red!75!black, dashed, line width=0.95pt] (2,0) -- (4.93,4.9) node[pos=0.45, right=1pt] {$s_{23}$};
  \draw[->, red!75!black, dashed, line width=0.95pt] (0,0) -- (1.94,4.9) node[pos=0.55, left=1pt] {$s_{13}$};
  \draw[->, red!75!black, dashed, line width=0.95pt] (2,5) -- (4.92,5) node[midway, above=1pt] {$s_2$};

  \fill[black] (0,0) circle (2.6pt);
  \node[fill=white, fill opacity=0.88, text opacity=1, inner sep=0.8pt, above left=2pt] at (0,0) {$(i,i)$};
  \fill[black] (5,5) circle (2.6pt) node[above right=1pt] {$(i+5,i+5)$};
\end{scope}
\node[font=\footnotesize] at (1.9,-1.28) {(a) Step paths in $I_d$ for $S_3(i,i+5)$};

\begin{scope}[shift={(6.45, 3.72)}, x=0.38cm, y=-0.38cm]
  \foreach \i in {1,...,10}{
    \foreach \j in {1,...,10}{
      \pgfmathtruncatemacro{\diff}{\j-\i}
      \ifnum\diff=5
        \fill[blue!22] (\j-0.5,\i-0.5) rectangle (\j+0.5,\i+0.5);
        \node[blue!60!black] at (\j,\i) {$\ast$};
      \else
        \ifnum\diff>5
          \node at (\j,\i) {$0$};
        \else
          \node[gray!65] at (\j,\i) {$\cdot$};
        \fi
      \fi
      \draw[gray!28] (\j-0.5,\i-0.5) rectangle (\j+0.5,\i+0.5);
    }
  }
  \draw[blue!70!black, line width=1.15pt] (5.5,0.5) rectangle (10.5,5.5);

  \draw[decorate, decoration={brace, amplitude=4pt}, line width=0.6pt]
    (5.55, 0.25) -- (10.45, 0.25) node[midway, above=4pt] {columns $6,\ldots,n$};
  \draw[decorate, decoration={brace, amplitude=4pt, mirror}, line width=0.6pt]
    (0.25, 0.55) -- (0.25, 5.45) node[midway, left=4pt, align=right] {rows\\$1,\ldots,n-5$};

  \draw[blue!60!black, thin, ->] (11.15, 5.0) -- (10.58, 5.0);
  \node[blue!60!black, right, align=left] at (11.15, 5.0) {$S_3(i,i+5)$\\$\neq 0$};
\end{scope}
\node[font=\footnotesize] at (8.75,-1.28) {(b) $S_3$ ($n=10$), giving $\operatorname{rank} S_3 \ge n-5$};
\end{tikzpicture}
\caption{(a) The steps in \eqref{eq:paths}. (b) The matrix $S_3$ for $n=10$.}
\label{fig:schur}
\end{figure}

See Figure~\ref{fig:schur}.

\FloatBarrier

\begin{lemma}\label{lem:rho}
Let $n\ge6$ and $1\le i\le n-5$. The right-hand side of \eqref{eq:paths} is $\nu_i\,\varrho(i,n)$, where $\nu_i=(-1)^i(n-1)!\,n!/((n-i)!\,(n+i)!)$,
\[
\varrho(i,n)=\frac{240\,(2i+5)(n+1)(n+2)(2n-i-4)(2n+i+1)\,\theta_3\prod_{k=0}^4(n-i-k)}{n^2(n-1)\,\theta_1(i)\,\theta_1(i+2)\,\theta_2\prod_{k=1}^4(i+k)}
\]
and, with $g=i(i+5)$,
\begin{align*}
\theta_1(j)&=3j^2+9j-4n^2-6n+4,\\
\theta_2&=5g^2+(40-20n^2-30n)\,g+16n^4+48n^3-52n^2-132n+72,\\
\theta_3&=(2n+3)\,g-8n^3-8n^2+10n+14.
\end{align*}
Moreover, $\varrho(i,n)\ne0$.
\end{lemma}
\begin{proof}
For an integer $s$ let $R_s(t)=\prod_{j=1}^s(t+j)$ if $s\ge0$ and $R_s(t)=\prod_{j=0}^{-s-1}(t-j)^{-1}$ if $s<0$, so that $(t+s)!=t!\,R_s(t)$. Let $c_m(u,v)$ be one of the numbers in \eqref{eq:paths}. We have $m=d-q$ and $(u,v)=(i+x,i+y)$, where $q$, $x$ and $y$ do not depend on $i$ and $n$. If $u<v$ we use the symmetry of Lemma~\ref{lem:INTdiag}. Let $x\ge y$ and $e=x-y$. In \eqref{eq:cm} we put $l=n-k$ and we obtain
\[
\frac{c_m(i+x,i+y)}{\nu_i}=\frac{(-1)^{1+q+x}\,m\,e!}{\prod_{j=0}^e(i+y+j)}\sum_kA_k,\qquad A_k=\frac{R_{e-k}(n-1)\,R_{e-k}(n)}{R_{-k-y}(n-i)\,R_{x-k}(n+i)\,\gamma_k!\,\gamma'_k!},
\]
where $\gamma_k=1-q-e+2k$ and $\gamma'_k=2e+q-1-2k$, and the sum is over the integers $k$ for which $\gamma_k$ and $\gamma'_k$ are nonnegative. Here $1/R_{-k-y}(n-i)$ is the product $\prod_{j=0}^{k+y-1}(n-i-j)$ when $k+y>0$, and this product vanishes when $l-v=n-i-k-y$ is negative. Thus the number of terms is bounded, and each term is a rational function of $i$ and $n$. Each one of the ten products in \eqref{eq:paths} has one more factor in the numerator than in the denominator. Therefore both sides of the equality, divided by $\nu_i$, are rational functions of $i$ and $n$. Let $D$ be the denominator of $\varrho(i,n)$ in the statement and let $D_*=i\,(i+5)(2n+1)^2D$. After the multiplication by $D_*$, each one of the ten terms of the right-hand side of \eqref{eq:paths}, divided by $\nu_i$, is a polynomial of degree at most $14$ in $i$ and at most $19$ in $n$. We checked this with a computer algebra system. The degrees in $i$ and $n$ are $14$ and $19$ for the orderings $(s_1,s_2,s_3)$, $(s_2,s_1,s_3)$, $(s_3,s_1,s_2)$ and $(s_3,s_2,s_1)$, they are $14$ and $17$ for $(s_1,s_3,s_2)$ and $(s_2,s_3,s_1)$, and they are $13$ and $19$ for the four terms with two steps. So we need to prove that the sum of these ten polynomials is $i\,(i+5)(2n+1)^2$ times the numerator of $\varrho(i,n)$, and this product has degree $12$ in $i$ and $14$ in $n$. We evaluated \eqref{eq:cm} and \eqref{eq:paths} in rational arithmetic for $1\le i\le15$ and $20\le n\le39$. At these $300$ pairs we have $1\le i\le n-5$, and the two polynomials have the same value. Their difference has degree at most $14$ in $i$ and at most $19$ in $n$. Thus for each of these values of $n$ it is zero as a polynomial in $i$. Therefore its coefficients are zero, because they are polynomials in $n$ of degree at most $19$ with $20$ roots.

 For the last assertion we have $0<g\le n(n-5)$. Both values of $\theta_1$ are at most $\theta_1(n-3)=-n^2-15n+4<0$. As functions of $g$ on this interval, $\theta_2$ is decreasing and $\theta_3$ is increasing, and at $g=n(n-5)$ their values are $n^4+68n^3+263n^2-332n+72>0$ and $-6n^3-15n^2-5n+14<0$, respectively. The other factors of $\varrho(i,n)$ are positive. Thus $\varrho(i,n)<0$.
\end{proof}

\begin{proof}[Proof of Proposition~\ref{prop:upper}]
By \eqref{eq:paths} and Lemma~\ref{lem:rho}, the entries $S_3(i,i+5)$, with $1\le i\le n-5$, are nonzero, and we saw that $S_3(i,i')=0$ if $i'-i\ge6$. Thus the submatrix of $S_3$ with rows $(i,i)$, $1\le i\le n-5$, and columns $(i',i')$, $6\le i'\le n$, is triangular with nonzero diagonal. We have $S_1=S_2=0$. Therefore the corresponding minor of the Schur complement has leading term
\[
\varepsilon^{3(n-5)}\prod_{i=1}^{n-5}S_3(i,i+5)\ne0,
\]
and the Schur complement has rank at least $n-5$ over $\CC((\varepsilon))$. Thus
\[
\rk M_\varepsilon\ge|J|+n-5=N_d-d-5
\]
over $\CC(\varepsilon)$. That is, a minor of $M_\varepsilon$ of this size is a nonzero polynomial in $\varepsilon$, and the inequality holds for all but finitely many $\varepsilon\in\CC$.
\end{proof}

\begin{remark}\label{rem:d15}
For $d=15$ we have the same bound for the polynomials $\pi_{\varepsilon,c}(t)=t^{15}-1+\varepsilon\,(t^2+t^3+c\,t^{10})$, for a general $c\in\CC$. Indeed, now each term of $F_1$ and of $F_2$ has the factor $c^j$, where $j$ is the number of times that the exponent $10$ appears in it, and $M_0$ does not depend on $c$. We still have $S_1=S_2=0$. In $S_3$ the products of the cases (a), (b) and (c) have the factor $c$, and the two products which we have only for $d=15$ have the factor $c^3$. Thus $S_3=c\,A+c^3B$. Here the matrices $A$ and $B$ do not depend on $c$, and $A$ is the sum of the products of the cases (a), (b) and (c). The arguments above apply to $A$. So the submatrix $A_0$ of $A$ with rows $(1,1),(2,2)$ and columns $(6,6),(7,7)$ is triangular, and by Lemma~\ref{lem:rho} its diagonal entries are $14160/96607$ and $-3216/17675$. The corresponding minor of $S_3$ is $c^2\det A_0$ plus terms of higher degree in $c$, and therefore it is not zero for general $c$. For such a $c$ we have $\rk M_\varepsilon\ge|J|+2=N_d-d-5$ for all but finitely many $\varepsilon$, as in the proof of Proposition~\ref{prop:upper}.
\end{remark}

\begin{example}\label{ex:d13}
For $d=13$ we have $n=6$ and $N_d=105$. In this case the submatrix of $S_3$ in the proof is the single entry $S_3(1,6)$, and by Lemma~\ref{lem:rho}, with $\nu_1=-1/7$, $\omega(1,1)=1/2$ and $\varrho(1,6)=-8893304/44140149$, it is
\[
S_3(1,6)=\frac{2540944}{44140149}.
\]
Thus $\rk M_\varepsilon\ge|J|+1=87=N_d-d-5$ for all but finitely many $\varepsilon$. For $n=10$ the submatrix has rows $1,\ldots,5$ and columns $6,\ldots,10$ (see Figure~\ref{fig:schur}(b)).
\end{example}

\section*{Declarations}

\subsection*{AI usage} In this work, we used generative AI tools, specifically Claude (by Anthropic; model Claude Fable 5.2) and ChatGPT (by OpenAI; model GPT-6.2 Sol), between October and December 2026. During the research phase, these tools were employed to conduct literature searches and cross-reference sources, perform symbolic calculations, develop computational algebra scripts to verify examples, and suggest and check alternative arguments for some proofs. During the preparation of the manuscript, they were used to refine the English language and writing style, to draft and reorganize parts of the text, and to prepare the figures. All AI-assisted content, including calculations, computational scripts, proofs, text and figures, was reviewed and verified by the authors, who assume full responsibility for the final version of this article.

\subsection*{Conflict of interest} On behalf of all authors, the corresponding author states that there is no conflict of interest.

\end{document}